\documentclass[11pt]{amsart}
\usepackage[margin=1.1in]{geometry}
\usepackage{amsmath,amssymb,amsthm,mathtools}
\usepackage{enumitem}
\usepackage{booktabs,longtable,array}
\allowdisplaybreaks
\usepackage{xcolor}
\usepackage{tikz}
\usetikzlibrary{arrows.meta,positioning}
\usepackage[colorlinks=true,linkcolor=blue!50!black,citecolor=green!40!black,urlcolor=blue!50!black]{hyperref}

\DeclareRobustCommand{\draft}[1]{#1}

\newcommand{\NumWeights}{41}
\newcommand{\NumStrata}{136}
\newcommand{\NumStrataRankOne}{1}
\newcommand{\NumStrataRankTwo}{6}
\newcommand{\NumStrataRankThree}{41}
\newcommand{\NumStrataRankFour}{88}
\newcommand{\NumStrataComplete}{114}
\newcommand{\NumStrataU}{3}
\newcommand{\NumStrataE}{19}
\newcommand{\NumCompsB}{1517}
\newcommand{\NumCompsFinal}{1527}
\newcommand{\NumCandComps}{462}
\newcommand{\NumFamilies}{437}
\newcommand{\NumFamiliesGal}{308}
\newcommand{\NumFamiliesCert}{387}
\newcommand{\NumFamiliesCertGal}{271}

\newcommand{\NumCertified}{426}

\newcommand{\NumMaximal}{91}
\newcommand{\NumMaximalGal}{67}
\newcommand{\NumMaximalTwist}{60}
\newcommand{\NumMaximalCert}{89}
\newcommand{\NumMaximalUncert}{2}
\newcommand{\NumMaximalKnown}{19}
\newcommand{\NumMaxThm}{83}
\newcommand{\NumMaxThmGal}{61}
\newcommand{\NumMaxThmReg}{81}
\newcommand{\NumClosureExact}{304}
\newcommand{\NumMaximalDomain}{80}
\newcommand{\NumClosureLinks}{345}
\newcommand{\NumMaximalSkewPoly}{38}

\usepackage{aliascnt}
\newtheorem{theorem}{Theorem}
\makeatletter
\@addtoreset{theorem}{section}
\@addtoreset{theorem}{subsection}
\makeatother
\renewcommand{\thetheorem}{\ifnum\value{subsection}=0 \thesection\else\thesubsection\fi.\arabic{theorem}}
\newcommand{\sharedtheorem}[2]{\newaliascnt{#1}{theorem}\newtheorem{#1}[#1]{#2}\aliascntresetthe{#1}}
\newtheorem{mainthm}{Theorem}

\newtheorem{mainconj}[mainthm]{Conjecture}
\sharedtheorem{proposition}{Proposition}
\sharedtheorem{lemma}{Lemma}
\sharedtheorem{corollary}{Corollary}
\newtheorem{maincor}[mainthm]{Corollary}
\theoremstyle{definition}
\sharedtheorem{definition}{Definition}
\sharedtheorem{example}{Example}
\sharedtheorem{question}{Question}
\sharedtheorem{convention}{Convention}
\theoremstyle{remark}
\sharedtheorem{remark}{Remark}

\newcommand{\kk}{\Bbbk}
\newcommand{\Q}{\mathbb{Q}}
\newcommand{\Z}{\mathbb{Z}}
\newcommand{\Gm}{\mathbb{G}_m}
\newcommand{\GL}{\mathrm{GL}}

\newcommand{\Gr}{\operatorname{Gr}}
\newcommand{\Aut}{\operatorname{Aut}}
\newcommand{\cont}{\operatorname{cont}}
\newcommand{\rk}{\operatorname{rank}}
\newcommand{\hdet}{\operatorname{hdet}}
\newcommand{\HH}{\operatorname{HH}}

\newcommand{\GKdim}{\operatorname{GKdim}}

\newcommand{\Weights}{\mathcal{W}}
\newcommand{\Orb}{\mathcal{O}}
\newcommand{\wt}{\kappa}      
\newcommand{\at}{\alpha}      

\title[Koszul AS-regular algebras with distinct Nakayama eigenvalues]{A classification of four-dimensional Koszul Artin--Schelter regular algebras whose Nakayama automorphism has distinct eigenvalues}

\author{Colin Ingalls}
\address{School of Mathematics and Statistics, Carleton University, Ottawa, ON, Canada}
\email{ColinIngalls@cunet.carleton.ca}

\date{3 December 2026}

\begin{document}

\begin{abstract}
We classify the Koszul Artin--Schelter regular algebras of global dimension four with four generators that are domains, outside an explicit finite list of Nakayama strata. By theorems of Artin--Tate--Van den Bergh and Lu--Palmieri--Wu--Zhang, this covers all noetherian Koszul AS-regular algebras of this dimension whose Nakayama automorphism lies outside these strata. After a unipotent Zhang twist the Nakayama automorphism $\eta$ is diagonal, and the algebras with a given $\eta$ are derivation-quotient algebras of twisted superpotentials. The possible $\eta$ fall into \NumStrata{} strata, and on each stratum the problem becomes a rank condition on a $16\times16$ matrix, which we solve exactly by computer algebra. The excluded strata include those with scalar $\eta$, which contain the polynomial ring and the Sklyanin algebras. Every excluded stratum has a repeated eigenvalue, so the classification is complete for the algebras whose Nakayama automorphism has four distinct eigenvalues. We find \NumMaximal{} maximal families (\NumMaximalGal{} up to Galois conjugation), each dense in an irreducible component of the scheme of relation spaces with $\dim A_3\ge20$, and prove that the generic member of \NumMaximalCert{} of them is regular and that the general member of \NumMaximalDomain{} of them is a noetherian domain. We also show that the Nakayama automorphism can be twisted to finite order divisible only by primes dividing the global dimension, and in dimension four to order $1$, $2$, $4$ or $8$ for the general member of every family on a finished stratum.
\end{abstract}

\maketitle
\setcounter{tocdepth}{1}
\tableofcontents

\section{Introduction}\label{sec:intro}

\subsection{Background}
Artin--Schelter regular algebras are the noncommutative analogues of polynomial rings \cite{AS87}. Those of global dimension three were classified by Artin--Schelter and Artin--Tate--Van den Bergh \cite{AS87,ATV90,ATV91} using the geometry of point modules. In global dimension four no classification is known, but there is a large literature of families:
\begin{itemize}
\item Sklyanin algebras \cite{SS92};
\item the algebras of Lu--Palmieri--Wu--Zhang \cite{LPWZ07};
\item double Ore extensions \cite{ZZ08,ZZ09};
\item graded Clifford algebras and their generalizations \cite{CV10};
\item central and normal extensions of regular algebras of dimension three \cite{LBSV96,Cas99};
\item the algebras in the thesis of Caines \cite{Caines}.
\end{itemize}
The known Koszul examples were collected in \cite{BILN}, which lists $45$ families of them, each dense in an irreducible component of the moduli stack, without deciding whether these components are distinct; \cite{BI} compares them by discrete invariants. See also the theses \cite{BhatoyThesis,NookalaThesis}.

\subsection{Main results}
Throughout, $\kk$ is an algebraically closed field of characteristic zero. Two statements assume moreover that $\kk$ is uncountable: the statement about very general members in Theorem~\ref{thm:families-detail}, item~\ref{it:cert}, and the density of the regular members of the certified maximal families in Section~\ref{sec:maximal} (after Corollary~\ref{cor:KS-W}). For $n\ge1$ we write $\mu_n\subset \kk^\times$ for the group of $n$-th roots of unity. Throughout, $A$ is a Koszul AS-regular algebra of global dimension four generated by four elements of degree one. We write $A=\kk\langle x_1,\dots,x_4\rangle/I=\kk\langle V\rangle/I$, where $V=A_1$ is the span of $x_1,\dots,x_4$ and $\kk\langle V\rangle=T(V)$ is the tensor algebra. Then $A$ has six quadratic relations and $H_A(t)=(1-t)^{-4}$ (Proposition~\ref{prop:type}). By \cite{DV07,BSW10,MS16}, the algebra $A$ is the derivation-quotient algebra $D(\omega)=T(V)/(\partial^2\omega)$ of a twisted superpotential $\omega$. Here an element $\omega\in V^{\otimes4}$ is \emph{twisted} by $\eta\in\GL(V)$ if it is fixed by the twisted rotation $v_1\otimes v_2\otimes v_3\otimes v_4\mapsto\eta(v_4)\otimes v_1\otimes v_2\otimes v_3$, and $\partial^2\omega\subseteq V\otimes V$ is the span of the contractions of $\omega$ in its two outer tensor factors (Section~\ref{sec:prelim}). We call the twist $\eta=\eta_A$ the \emph{Nakayama automorphism} of $A$ (Convention~\ref{conv:eta}). For a graded automorphism $\sigma$ of $A$, the \emph{Zhang twist} $A^\sigma$ is $A$ with the product $a*b=a\,\sigma^{|a|}(b)$ for homogeneous $a$. Let $\eta=\eta_s\eta_u$ be its Jordan decomposition. There is a canonical unipotent graded automorphism $\sigma$ of $A$ with $\eta_{A^\sigma}=\eta_s$ (Proposition~\ref{prop:unipotent}). In a basis of eigenvectors of $\eta_s$ the twist $\eta(A^\sigma)\in\Gm^4$ is diagonal, well defined up to $S_4$. Its entries are the eigenvalues of $\eta_A$, counted with multiplicity; we call this the \emph{eigenvalue tuple} of $\eta_A$. The strata are subsets of the diagonal torus, so a statement that $\eta_A$ lies in a stratum always refers to its eigenvalue tuple, up to permutation. The matrix $\eta_A$ itself need not be semisimple: for example, a Zhang twist of $\kk[x_1,\dots,x_4]$ by a unipotent automorphism $\sigma\ne1$ has $\eta=-\sigma^4$.

The words of degree four in $x_1,\dots,x_4$ fall into orbits under cyclic rotation. The \emph{weight} $a\in\Z^4$ of an orbit counts how often each variable occurs in the shortest block whose repetition gives the words of the orbit; for example $a=(1,1,0,0)$ for $x_1x_2x_1x_2$. For diagonal $\eta=(\eta_1,\dots,\eta_4)$, an orbit can occur in an $\eta$-twisted superpotential exactly when $\eta^a=\prod_i\eta_i^{a_i}=1$ (Section~\ref{sec:strata}). Let $\Weights$ be the set of weights, and call a subset $T\subseteq\Weights$ \emph{closed} if $T=\Z T\cap\Weights$. The \emph{stratum} of a closed set $T$ is the set of diagonal $\eta$ with $\{a\in\Weights:\eta^a=1\}=T$. It lies in finitely many cosets $\eta_0H_T^0$ of a subtorus $H_T^0$ of the torus $\Gm^4$, the \emph{branches} of the stratum. Up to permutation, \NumStrata{} strata survive elementary necessary conditions. On each stratum, the relation matrix of $D(\omega)$ splits into blocks, and every algebra $D(\omega)$ that can be a regular domain has a \emph{rank combination} $\underline r=(r_1,\dots,r_m)$, the vector of ranks of these blocks, with $\sum_ir_i=6$ (Section~\ref{sec:fibres}). Let $\mathcal{E}$ (for \emph{excluded}) be the set of \NumStrataE{} strata on which some rank combination has not been decomposed, and $\mathcal{U}$ (for \emph{unverified}) the set of \NumStrataU{} strata whose decomposition consists of exact primes but whose completeness was checked only modulo primes (Table~\ref{tab:excluded}). We call the other \NumStrataComplete{} strata \emph{completed}. On each stratum we decompose the generic fibre of the space of superpotentials, for each rank combination, into irreducible components. A \emph{candidate component} is one that survives the necessary conditions for a regular domain (Section~\ref{sec:necessary}) and whose generic member has the Hilbert series of a regular algebra through degree $8$; a \emph{candidate family} is a candidate component up to permutation of the variables. The set $\mathcal{E}$ includes the three strata with scalar $\eta$. Let $G_T^0$ be the torus of Theorem~\ref{thm:homog}.

\begin{mainthm}[Classification]\label{thm:main}
Let $A$ be a Koszul AS-regular algebra of global dimension four generated by four elements of degree one, and suppose $A$ is a domain. If the eigenvalue tuple of $\eta_A$ lies, up to permutation, in none of the excluded strata $\mathcal{E}$ and the unverified strata $\mathcal{U}$, then
\[
A\;\cong\;\bigl(D(\omega)^{t}\bigr)^{\sigma^{-1}},
\]
where $\sigma$ is the canonical unipotent automorphism of Proposition~\ref{prop:unipotent}, the element $t\in G_T^0$ is a diagonal automorphism, and, after a permutation of the variables and a Galois conjugation, $(\eta,\omega)$ lies in the closure of one of the \NumFamiliesCert{} candidate families over the \NumStrataComplete{} completed strata (\NumFamiliesCertGal{} up to Galois conjugation).
\end{mainthm}
Every stratum of $\mathcal E\cup\mathcal U$ has a repeated eigenvalue for all values of its parameters (Table~\ref{tab:excluded}). So Theorem~\ref{thm:main} applies to every $A$ whose Nakayama automorphism has four distinct eigenvalues.

Among these families, \NumMaxThm{} are \emph{maximal} (\NumMaxThmGal{} up to Galois), that is, maximal under inclusion: not contained in the closure of the $\GL_4$-orbit of a twist of another candidate family; the generic member of \NumMaxThmReg{} of these is certified regular. All \NumClosureExact{} others lie in the closure of a maximal family, by exact computations at their generic points (Section~\ref{sec:nonmaximal}).

\begin{mainconj}\label{conj:main}
The conclusion of Theorem~\ref{thm:main} holds whenever the eigenvalue tuple of $\eta_A$ lies in no stratum of $\mathcal{E}$, with $D(\omega)$ in the closure of one of the \NumMaximal{} maximal families $F_1,\dots,F_{\NumMaximal}$ of Table~\ref{tab:maximal} (\NumMaximalGal{} up to Galois), or on the exceptional family \texttt{st120\_222\_6} (Section~\ref{sec:nonmaximal}). The generic member of every maximal family is AS-regular.
\end{mainconj}
What the conjecture adds to the theorem: the three unverified strata of $\mathcal{U}$, whose decomposition is known to be complete only modulo primes, and the regularity of the \NumMaximalUncert{} uncertified maximal families $F_{71}$ and $F_{72}$, which is supported by the Hilbert series through degree $8$ (Section~\ref{sec:results}). All \NumClosureLinks{} closure links between families are exact (Section~\ref{sec:nonmaximal}). The family \texttt{st120\_222\_6} is certified regular and lies in the closure of no other candidate family that was computed; the evidence that its unipotent twists fill a component of $\mathcal D_3$ was obtained at two random points only, so it is listed in the conjecture separately. Kodaira--Spencer ranks at random points are used only as a cross-check, in neither statement.

\begin{maincor}\label{cor:noetherian}
Let $A$ be a noetherian Koszul AS-regular algebra of global dimension four. Then $A$ is a domain generated by four elements of degree one, so Theorem~\ref{thm:main} applies to $A$: if the eigenvalue tuple of $\eta_A$ lies in none of the strata of $\mathcal{E}\cup\mathcal{U}$, then $A$ is a twist of an algebra in the closure of one of the listed families.
\end{maincor}
\begin{proof}
A Koszul algebra is generated in degree one. By \cite[Cor.~1.5]{LPWZ07}, a noetherian AS-regular algebra of global dimension four generated in degree one is a domain of Gelfand--Kirillov dimension four; the proof combines \cite[Lemma~1.2, Prop.~1.4]{LPWZ07} with \cite[Thm.~3.9]{ATV91}, which states that a regular noetherian algebra of global dimension and Gelfand--Kirillov dimension $d\le4$ is a domain. By \cite[Prop.~1.4]{LPWZ07}, the algebra $A$ is then generated by two, three or four elements, and with two or three generators it has relations of degree three. Since $A$ is Koszul, its relations are quadratic, so it has four generators.
\end{proof}

Theorem~\ref{thm:main} depends only on the enumeration of strata, the fibre computations and the necessary conditions of Section~\ref{sec:necessary}, together with Theorem~\ref{thm:homog}. The next theorem describes the families and depends on further computations (Section~\ref{sec:results}).

\begin{mainthm}[The families]\label{thm:families}
\begin{enumerate}[label=(\alph*)]
\item There are \NumMaximal{} maximal families (Table~\ref{tab:maximal}): \NumMaxThm{} over the completed strata, $7$ over strata of $\mathcal U$ and one, $F_{84}$, in a computed part of a stratum of $\mathcal E$. For each maximal family $F$, the orbit $\GL_4\cdot F$ is dense in an irreducible component of the scheme $\mathcal D_3$ of relation spaces with $\dim A_3\ge20$. The maximal families are pairwise non-isomorphic at their generic points.
\item Over the completed strata, every other candidate family lies in the closure of a maximal one.
\item The generic member of \NumMaximalCert{} of the maximal families is Koszul and AS-regular, and the general member of \NumMaximalDomain{} of them is a noetherian domain.
\item Every known Koszul algebra of \cite{BILN,BI} whose $\eta$ lies in a completed stratum lies on one of the families (Table~\ref{tab:known}).
\end{enumerate}
\end{mainthm}
More precise statements, with the open and dense loci involved and the counts behind them, are in Theorem~\ref{thm:families-detail} and Table~\ref{tab:thmD}.

Two structural results make the computation finite and exact. They also make the dead verdicts valid on whole strata.

\begin{mainthm}[Twist homogeneity]\label{thm:homog}
Let $T$ be a closed set of weights, and $\eta_0H_T^0$ a branch of its stratum. The torus $G_T^0$ of diagonal automorphisms common to all $T$-supported superpotentials acts by Zhang twists on the family of $T$-supported algebras over $\eta_0H_T^0$, and it acts transitively on the base. Consequently every irreducible component of the fibre over any point of the branch is a Zhang twist of a component of the generic fibre.
\end{mainthm}

\begin{mainthm}[Propagation of Koszulity]\label{thm:propagation}
Let $Y$ be an irreducible family of quadratic algebras on four generators with six relations such that $H_{A^!}=(1+t)^4$ at the generic point of $Y$. Suppose some point $p$ in the closure of $Y$ in $\Gr(6,16)$ satisfies $H_{A_p^!}=(1+t)^4$, and $A_p$ is Koszul. Then the generic point of $Y$ is Koszul. In particular regularity propagates upwards along closures of families.
\end{mainthm}

The Nakayama automorphism itself can be changed by Zhang twists. Section~\ref{sec:nakayama} studies how small its order can be made.

\begin{mainthm}[The Nakayama automorphism up to twist]\label{thm:nak}
\begin{enumerate}[label=(\alph*)]
\item Let $A$ be a Koszul AS-regular algebra of global dimension $d$ with $n$ generators. Then $A$ has a Zhang twist whose Nakayama automorphism is diagonal of order $\prod_{p\mid d}p^{k_p}$, where $p^{k_p}$ divides the exponent of the torsion subgroup of $\Z^n/\Z S$, where $S$ is the set of weights of the orbits occurring in the superpotential. In particular $p^{k_p}\le(d^2-2d+2)^{n/2}$ (Theorems~\ref{thm:primes} and~\ref{thm:bound}).
\item Assume the computations of Section~\ref{sec:results}. Let $A$ be a Koszul AS-regular domain of global dimension four with four generators, and let $(\eta_1,\dots,\eta_4)$ be the eigenvalues of $\eta_A$, counted with multiplicity. After a permutation, $\eta^a=\prod_i\eta_i^{a_i}=1$ for all $a$ in one of the four sets
\[
\begin{gathered}\{(1,1,1,1)\},\qquad \{(2,0,1,1),(0,2,1,1)\},\\ \{(0,1,1,2),(1,2,1,0),(2,0,1,1)\},\qquad \{(0,1,1,2),(1,2,1,0),(3,0,1,0)\}\end{gathered}
\]
(Theorem~\ref{thm:four-sets}). The last two are the two cases of Caines \cite{Caines}.
\item In (b), some twist has Nakayama automorphism of order $2^k$ with $k\le5$, and $k=5$ occurs for one stratum. If $A$ is a general member of a family of a completed stratum, the minimal order over all twists is $1$, $2$, $4$ or $8$. For orders $4$ and $8$ there are exactly seven possible values, each realized by a rigid algebra (Corollaries~\ref{cor:2power} and~\ref{cor:2power-min}).
\end{enumerate}
\end{mainthm}

\subsection{Strategy}
\begin{figure}[ht]
\centering
\begin{tikzpicture}[node distance=5mm and 8mm, every node/.style={font=\small},
  box/.style={draw,rounded corners,align=center,minimum width=33mm,minimum height=7mm},
  dead/.style={box,draw=red!60,text=red!60!black}]
\node[box] (A) {Stage A: orbits, weights, strata\\ (\NumStrata{} strata)};
\node[box,below=of A] (B) {Stage B: generic fibre,\\ rank combinations};
\node[box,below=of B] (Cc) {collect\,/\,Stage C: \\ generic point, Hilbert};
\node[box,below=of Cc] (K) {Stages K, R: \\ certify regularity};
\node[box,below=of K] (KS) {Stages KS, U: \\ maximality};
\node[box,below=of KS] (I) {Stages I, T, N: \\ identification};
\node[dead,right=of A] (dA) {empty strata\\ (monomial elimination, vertex degree)};
\node[dead,right=of B] (dB) {no component /\\ timeout $\to\mathcal{E}$};
\node[dead,right=of Cc] (dC) {dead: domain, \\ growth, Hilbert};
\foreach \x/\y in {A/B,B/Cc,Cc/K,K/KS,KS/I} \draw[-{Latex}] (\x)--(\y);
\foreach \x/\y in {A/dA,B/dB,Cc/dC} \draw[-{Latex},red!60] (\x)--(\y);
\end{tikzpicture}
\caption{The computation. Red boxes are final verdicts; by Theorem~\ref{thm:homog} the dead verdicts hold on whole components, special fibres included.}\label{fig:pipeline}
\end{figure}
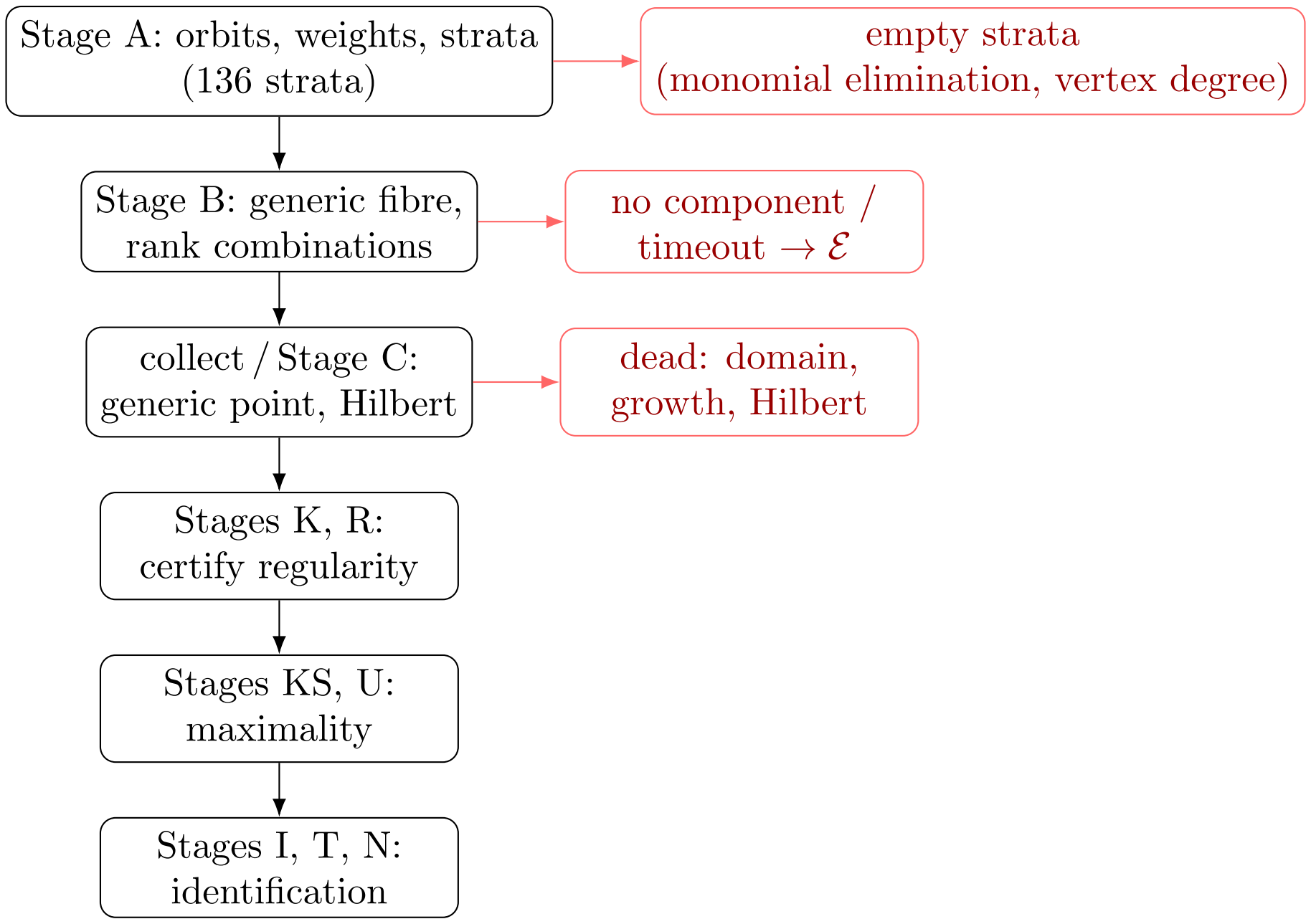

\draft{Figure~\ref{fig:pipeline} summarizes the computation. After a unipotent Zhang twist the Nakayama automorphism is diagonal (Proposition~\ref{prop:unipotent}), and $A=D(\omega)$ for a superpotential $\omega$ supported on the orbits allowed by $\eta$. The weights of these orbits divide the possible $\eta$ into \NumStrata{} strata (Proposition~\ref{prop:strata}). On each stratum the coordinates $c_O$ are fixed, and the problem becomes the rank condition $\rk M(\eta,c)=6$ on a block-diagonal $16\times16$ matrix (Section~\ref{sec:relmatrix}). Necessary conditions coming from the domain property and from polynomial growth remove strata and rank combinations before any decomposition (Section~\ref{sec:necessary}). For each remaining rank combination we decompose the generic fibre over a branch of the stratum exactly into prime components (Section~\ref{sec:fibres}); by twist homogeneity this covers every fibre of the branch (Section~\ref{sec:homog}). Components that fail the support tests or the Hilbert series through degree $8$ are discarded, and the others are the candidates. Regularity of a candidate is certified at one point by one of several methods and propagated to the generic member (Section~\ref{sec:certify}). Maximality is decided by a Kodaira--Spencer test (Section~\ref{sec:maximal}), non-maximal families are placed in the closures of maximal ones by exact tests (Section~\ref{sec:nonmaximal}), and families are identified up to isomorphism and Galois conjugation (Section~\ref{sec:iso}). The strata of $\mathcal E$ are those where the decomposition did not finish, and those of $\mathcal U$ are those where it finished but its completeness was checked only modulo primes.}

\subsection{Relation to previous work}
\draft{Caines \cite[Chapter~4]{Caines} was the first, following Artin and Schelter \cite{AS87}, to organize the problem by the diagonal Nakayama matrix; in his convention the diagonal matrix $Q$ is $\eta^{-1}$, which lies in the same stratum as $\eta$. Like us, he assumes that $A$ is noetherian, hence a domain. He restricts the support of the superpotential by excluding monomial relations and exponential growth \cite[Lemma~4.0.7, Corollary~4.0.8]{Caines}; these are the first step of our monomial elimination (Lemma~\ref{lem:cascade}) and a special case of Lemma~\ref{lem:caines}. He obtains a list of possible $Q$, which he describes as possibly too large: ten isolated values and five families with one to three parameters \cite[Proposition~4.0.10]{Caines}, after excluding five further isolated values by hand. He shows that the five families occur, using normal extensions of algebras of dimension three. Our results refine his list as follows.
\begin{itemize}
\item His five exclusions are confirmed: each of these values lies in a completed stratum with no candidate component.
\item Every stratum carrying a candidate family lies, up to permutation and Galois conjugation, in one of his fifteen cases, so his list is complete.
\item Of his ten isolated values, only $(\zeta_6,\zeta_6^3,\zeta_6^3,\zeta_6^5)$ carries a Koszul AS-regular domain; it gives the stratum st120 of $\mathcal U$, with the six maximal families $F_{85}$--$F_{90}$. Eight of the others lie in completed strata with no candidate component, and the ninth, $(\zeta_6^2,\zeta_6^2,\zeta_6^3,\zeta_6^3)$, lies in no stratum at all, since all its orbits are removed by Proposition~\ref{prop:strata}.
\end{itemize}}

\draft{The known Koszul examples were collected in \cite{BILN}, as $45$ families each dense in an irreducible component of the moduli stack, without deciding whether the components are distinct, and they were compared by discrete invariants in \cite{BI}. The known algebras with $\eta$ in a completed stratum lie in \NumMaximalKnown{} of our maximal families (Table~\ref{tab:known}), which decides which of their components coincide; Section~\ref{sec:known} answers the four questions of \cite[\S6]{BI}, two of them for generic values of the parameters.}

\draft{Huang, Nguyen, Vashaw, Veerapen and Wang characterize the Koszul AS-regular superpotential algebras by the nonvanishing of a bi-Galois object \cite{HNVVW}. When a Gr\"obner basis of that object contains $1$, this proves that an algebra is not regular. We use it as a test on the families whose regularity is undetermined (Section~\ref{sec:GL}); it never produced $1$.}

\paragraph{Companion papers.} Two loci excluded here, or met only at special points, are treated separately: the components through the graded Clifford algebras \cite{IP} and the components through the quantum polynomial rings $\kk_Q[x_1,\dots,x_4]$ \cite{IN}. The classification up to twisting, by automorphisms and by twisting systems, is the subject of \cite{II}, which identifies twisting-system equivalence with isomorphism of Beilinson algebras and computes their Hochschild cohomology, building on \cite{Iyer}. In the present paper Zhang twists appear only as a tool: to make the Nakayama automorphism semisimple (Proposition~\ref{prop:unipotent}) and to move along a stratum (Theorem~\ref{thm:homog}).

\subsection{Data and software}
All components, with relations, generic points, certificates and identifications, are in \cite{repo}. Computations used Magma and Macaulay2. All verdicts used in Theorems~\ref{thm:main}, \ref{thm:families} and~\ref{thm:nak} are exact computations over number fields or function fields, and every certificate is recomputable (Appendix~\ref{app:software}). The exceptions, which enter only the conjectural statements, are the completeness of the decomposition in the three strata of $\mathcal U$, which is checked modulo primes; the regularity of the two uncertified maximal families $F_{71}$ and $F_{72}$; the status of \texttt{st120\_222\_6}; and Kodaira--Spencer ranks at random points, which are used only as a cross-check.

\section{Preliminaries}\label{sec:prelim}

\subsection{AS-regular and Koszul algebras}
A connected graded algebra $A$ is \emph{AS-regular} of dimension $d$ if:
\begin{itemize}
\item the global dimension of $A$ is $d$;
\item the GK-dimension of $A$ is finite;
\item the algebra is AS-Gorenstein, that is, $\operatorname{Ext}^i_A(\kk,A)=\delta_{i,d}\,\kk(l)$ for some $l$.
\end{itemize}
\draft{For Koszul algebras we refer to \cite{Priddy70,BGS96,PP05}. Let $A=T(V)/(R)$ be a quadratic algebra, with $R\subseteq V\otimes V$. Its \emph{quadratic dual} is $A^!=T(V^*)/(R^\perp)$, where $R^\perp\subseteq V^*\otimes V^*$ is the annihilator of $R$. The dual of its degree-$i$ part is
\[
(A^!_i)^*=\bigcap_{a+b=i-2}V^{\otimes a}\otimes R\otimes V^{\otimes b}\subseteq V^{\otimes i}\qquad(i\ge2),
\]
with $(A^!_0)^*=\kk$ and $(A^!_1)^*=V$. The \emph{Koszul complex} of $A$ is
\[
\cdots\to A\otimes(A^!_i)^*\to A\otimes(A^!_{i-1})^*\to\cdots\to A\otimes V\to A\to \kk\to0,
\]
whose differential sends $a\otimes v_1\cdots v_i$ to $av_1\otimes v_2\cdots v_i$; it is well defined because $(A^!_i)^*\subseteq V\otimes(A^!_{i-1})^*$. The algebra $A$ is \emph{Koszul} if this complex is exact. Then it is the minimal free resolution of $\kk$, and $H_A(t)\,H_{A^!}(-t)=1$.}

\begin{theorem}[\cite{Smith96}]\label{thm:smith}
A Koszul algebra $A$ is AS-Gorenstein of finite global dimension if and only if $A^!$ is Frobenius.
\end{theorem}
For Koszul $A$ we have $H_A(t)H_{A^!}(-t)=1$. So $H_{A^!}=(1+t)^4$ gives $H_A=(1-t)^{-4}$ and $\GKdim A=4$.

\subsection{Twisted superpotentials}
Let $V$ be a vector space of dimension $4$ with basis $x_1,\dots,x_4$, and let $\eta\in\GL(V)$. Let the permutation $(4,1,2,3)$ act on $V^{\otimes4}$ by rotating the tensor factors, $w_1\otimes w_2\otimes w_3\otimes w_4\mapsto w_4\otimes w_1\otimes w_2\otimes w_3$, and put
\[
\Phi_\eta=(\eta\otimes1\otimes1\otimes1)\circ(4,1,2,3).
\]
Thus $\eta$ acts on one tensor factor only; this is the convention of \cite[Def.~2.5]{MS16}, and the one used in the code. A \emph{twisted superpotential} is an element $\omega\in V^{\otimes 4}$ with $\Phi_\eta\omega=\omega$. Let $\partial^2\omega\subset V^{\otimes2}$ be the span of the contractions of $\omega$ in the two outer positions. The derivation-quotient algebra of $\omega$ is $D(\omega)=T(V)/(\partial^2\omega)$.

\begin{theorem}[{\cite[Thm.~11]{DV07}, \cite{BSW10}, \cite[Thm.~1.9]{MS16}}]\label{thm:superpotential}
If $A$ is Koszul AS-regular of global dimension $4$ with four generators, then $A\cong D(\omega)$ for a twisted superpotential $\omega$ with $\dim\partial^2\omega=6$; the twist is determined by the Nakayama automorphism. Conversely, $D(\omega)$ is Koszul AS-regular if $\omega$ is nondegenerate and the Koszul complex of $D(\omega)$ is exact.
\end{theorem}
Here $\omega\in V^{\otimes4}$ is \emph{nondegenerate} if for $\nu\in V^*$ the contraction $(\nu\otimes\mathrm{id}^{\otimes3})(\omega)$ vanishes only for $\nu=0$. A twisted superpotential that is nondegenerate is what Dubois-Violette calls \emph{preregular} \cite{DV07}. Nondegeneracy is a condition on the $4\times64$ matrix of contractions of $\omega$; it is different from the condition that the $16\times16$ relation matrix $M$ of Section~\ref{sec:strata} has rank $6$, which says that $D(\omega)$ has six independent relations.
The first statement is \cite[Thm.~1.9]{MS16}, after Dubois-Violette; the converse is \cite{DV07}, and is not in \cite{MS16}.

\begin{convention}\label{conv:eta}
We write $\eta=\eta_A=\eta(A)$ for the twist of the superpotential, and call it the \emph{Nakayama automorphism} of $A$. Our $\Phi_\eta$ is the twist of \cite[Def.~2.5]{MS16}. By \cite[Thm.~4.4]{MS16}, the superpotential $\omega$ is $(-1)^{d+1}\nu_A$-twisted, where $\operatorname{Ext}^d_{A^e}(A,A^e)\cong{}^1A^{\nu_A}(d)$ for an algebra of global dimension $d$. So for $d=4$ we have $\eta=-\nu_A$. In particular $\kk[x_1,\dots,x_4]$ and the Sklyanin algebras have $\eta=-1$, and $A$ is Calabi--Yau if and only if $\eta=-1$ \cite[Cor.~4.5]{MS16}. Some authors use $\nu_A^{-1}$, and in the convention of \cite{BSW10} the sign is built into the rotation. We use only $\eta$.
\end{convention}

\subsection{Zhang twists}
The Zhang twist of $A$ by a graded automorphism $\sigma$ is $A^\sigma$, with multiplication $a*b=a\,\sigma^{|a|}(b)$ for homogeneous $a$ \cite{Zhang96}. Zhang twists preserve Koszulity and AS-regularity. Twists by automorphisms preserve the domain property. The relation space of $A^\sigma$ is $(1\otimes\sigma)^{-1}R$, and its Nakayama automorphism is \cite[Thm.~5.5]{MS16}, \cite{RRZ14}
\[
\eta_{A^\sigma}=\hdet(\sigma)^{-1}\,\sigma^4\,\eta_A .
\]
Here $\hdet$ is the homological determinant, a character of the graded automorphism group, with $\sigma^{\otimes4}\omega=\hdet(\sigma)\,\omega$. Since $-1$ is central with $\hdet(-1)=1$, the formula is the same for $\eta_A$ and $\nu_A$.

\section{Reductions}\label{sec:reductions}

\subsection{Resolution type}
\begin{proposition}\label{prop:type}
Let $A$ be Koszul AS-regular of global dimension $4$ with four generators. Then $A$ has $6$ relations and $H_A=(1-t)^{-4}$.
\end{proposition}
\begin{proof}
Since $A$ is Koszul, the minimal resolution of $\kk$ is linear: $P_i=A(-i)^{b_i}$. Gorenstein symmetry gives $(b_0,\dots,b_4)=(1,4,r,4,1)$, so
\[
H_A(t)^{-1}=p(t)=1-4t+rt^2-4t^3+t^4 .
\]
Since $\GKdim A<\infty$, the coefficients of $H_A$ grow polynomially. So $H_A$ converges on $|t|<1$, and every root of $p$ has $|t|\ge1$. The polynomial $p$ is palindromic, so its roots come in pairs $t,t^{-1}$, and hence all lie on $|t|=1$. Put $u=t+t^{-1}$. Then $t^{-2}p(t)=u^2-4u+(r-2)$, and its roots $u_1,u_2$ are real numbers in $[-2,2]$ with $u_1+u_2=4$. Hence $u_1=u_2=2$, so $r=6$ and $p=(1-t)^4$.
\end{proof}

\begin{remark}
With $n$ generators the same argument allows other values. For example, $n=3$ together with $\{u_1,u_2\}=\{2,1\}$ gives $p=(1-t)^2(1-t+t^2)$, which has GK-dimension~$2$. This is why the number of generators is a hypothesis. It is automatic for noetherian $A$ by \cite{LPWZ07}.
\end{remark}

\subsection{Semisimple Nakayama automorphism}
\begin{proposition}\label{prop:unipotent}
Let $\eta_A=\eta_s\eta_u$ be the Jordan decomposition of the Nakayama automorphism on $V=A_1$. Then $\sigma=\exp(-\tfrac14\log\eta_u)$ is a graded automorphism of $A$ with $\hdet\sigma=\det\sigma=1$, it commutes with $\eta_A$, and $\eta_{A^\sigma}=\eta_s$.
\end{proposition}
\begin{proof}
The graded automorphism group $G=\Aut_{\mathrm{gr}}(A)$ is the stabilizer of the relation space $R$ in $\GL(V)$, a Zariski-closed subgroup.
\begin{enumerate}
\item By the Jordan decomposition in linear algebraic groups, $\eta_s,\eta_u\in G$.
\item In characteristic zero the Zariski closure of $\{\eta_u^n\}$ is the one-parameter unipotent subgroup $\{\exp(\lambda\log\eta_u)\}$, so $\sigma\in G$.
\item The automorphism $\sigma$ is a polynomial in $\eta_u$, which is a polynomial in $\eta_A$, so $\sigma$ commutes with $\eta_A$.
\item Both $\hdet$ and $\det$ are characters of $G$, and characters are trivial on unipotent elements. So $\hdet\sigma=\det\sigma=1$.
\item By the formula of Section~\ref{sec:prelim}, the Nakayama automorphism $\eta_{A^\sigma}$ is $\hdet(\sigma)^{-1}\sigma^4\eta_A=\eta_u^{-1}\eta_s\eta_u=\eta_s$.\qedhere
\end{enumerate}
\end{proof}

Zhang twists by automorphisms preserve AS-regularity, Koszulity and the domain property. So it suffices to classify the algebras with semisimple, hence diagonalizable, Nakayama automorphism. We fix a basis in which $\eta=\operatorname{diag}(\eta_1,\dots,\eta_4)$.

\begin{lemma}\label{lem:eta-invariant}
The multiset $\{\eta_1,\dots,\eta_4\}$ is an isomorphism invariant of $A$.
\end{lemma}
\begin{proof}
The Nakayama automorphism is unique, and graded isomorphisms conjugate Nakayama automorphisms.
\end{proof}

\section{Orbits, weights and the stratification of the Nakayama torus}\label{sec:strata}

\subsection{Cyclic orbits, their weights and contents}
A \emph{word} of degree four is a monomial $w=x_{w_1}x_{w_2}x_{w_3}x_{w_4}$ in $T(V)$; we identify it with the sequence $w_1w_2w_3w_4\in\{1,2,3,4\}^4$. The \emph{content} of a word is the vector $\cont(w)\in\Z_{\ge0}^4$ whose $i$-th entry is the number of occurrences of $x_i$ in $w$; for example $\cont(x_1x_3x_1x_4)=(2,0,1,1)$. Content is defined in the same way for words of any length, and $|\cont(w)|$ is the length of $w$.

The cyclic group $C_4$ acts on words of degree four by rotation, $w_1w_2w_3w_4\mapsto w_4w_1w_2w_3$; let $\Orb$ be the set of orbits. The \emph{period} of a word is the size $p\in\{1,2,4\}$ of its orbit. A word of period $p$ is the $(4/p)$-th power of its first $p$ letters, $w=u^{4/p}$, and $u$ is the shortest such block: we call $u$ the \emph{root} of $w$. Thus most words are their own root ($p=4$); the exceptions are $(x_ix_j)^2=x_ix_jx_ix_j$ with $i\neq j$ ($p=2$, root $x_ix_j$) and $x_i^4$ ($p=1$, root $x_i$). All words in an orbit have the same period, and their roots are rotations of each other, so they have the same content.

\begin{definition}
For $O\in\Orb$ with period $p$ and root $u$ of a word in $O$:
\begin{itemize}
\item the \emph{weight} of $O$ is $\at(O)=\cont(u)\in\Z_{\ge0}^4$, the content of the root, with $|\at(O)|=p$;
\item the \emph{content} of $O$ is $\wt(O)=\cont(w)$ for any $w\in O$, the content of the words themselves, with $|\wt(O)|=4$.
\end{itemize}
Thus $\wt(O)=\frac{4}{|\at(O)|}\,\at(O)$, and we write $\wt(a)=\frac{4}{|a|}a$ for a weight $a$. Let $\Weights=\{\at(O):O\in\Orb\}$ be the set of weights. We regard a weight $a$ as the character $\eta\mapsto\eta^a$ of the torus $\Gm^4$ of diagonal twists; Lemma~\ref{lem:orbit-sum} shows that the orbits allowed by $\eta$ are those whose weight is trivial at $\eta$.
\end{definition}

The symmetric group $S_4$ permutes the variables, and hence the orbits and the weights. Table~\ref{tab:weights} lists the six $S_4$-types of weights and everything attached to them.

\begin{table}[ht]
\centering\footnotesize
\setlength{\tabcolsep}{4pt}
\renewcommand{\arraystretch}{1.25}
\begin{tabular}{@{}c c c l c c l c@{}}
\toprule
weight $a$ & period & weights & orbits with weight $a$ & words & content & condition & orbits\\
(type) & $p=|a|$ & of type & (one word from each) & per orbit & $\wt(a)$ & $\eta^a=1$ & of type\\
\midrule
$(1,1,1,1)$ & 4 & 1 & $6$: $x_1x_2x_3x_4,\ x_1x_2x_4x_3,\ x_1x_3x_2x_4,$ & 4 & $(1,1,1,1)$ & $\eta_1\eta_2\eta_3\eta_4=1$ & 6\\
 & & & \phantom{$6$: }$x_1x_3x_4x_2,\ x_1x_4x_2x_3,\ x_1x_4x_3x_2$ & & & & \\
$(2,0,1,1)$ & 4 & 12 & $3$: $x_1x_1x_3x_4,\ x_1x_1x_4x_3,\ x_1x_3x_1x_4$ & 4 & $(2,0,1,1)$ & $\eta_1^2\eta_3\eta_4=1$ & 36\\
$(3,0,0,1)$ & 4 & 12 & $1$: $x_1x_1x_1x_4$ & 4 & $(3,0,0,1)$ & $\eta_1^3\eta_4=1$ & 12\\
$(2,2,0,0)$ & 4 & 6 & $1$: $x_1x_1x_2x_2$ & 4 & $(2,2,0,0)$ & $(\eta_1\eta_2)^2=1$ & 6\\
$(1,1,0,0)$ & 2 & 6 & $1$: $x_1x_2x_1x_2=(x_1x_2)^2$ & 2 & $(2,2,0,0)$ & $\eta_1\eta_2=1$ & 6\\
$(1,0,0,0)$ & 1 & 4 & $1$: $x_1x_1x_1x_1=x_1^4$ & 1 & $(4,0,0,0)$ & $\eta_1=1$ & 4\\
\midrule
total & & 41 & & & & & 70\\
\bottomrule
\end{tabular}
\caption{The weights up to $S_4$. For each type: a representative weight $a$; its period; the number of weights in its $S_4$-orbit; the cyclic orbits of words whose weight is $a$, with one word from each; the number of words in each such orbit; the content $\wt(a)$, i.e.\ the content of those words; the condition on a diagonal $\eta$ under which these orbits support a twisted superpotential (Lemma~\ref{lem:orbit-sum}); and the total number of orbits of this type. The $70$ orbits contain all $4\cdot6+4\cdot36+4\cdot12+4\cdot6+2\cdot6+1\cdot4=256$ words. The rows $(2,2,0,0)$ and $(1,1,0,0)$ have the same content $(2,2,0,0)$ but different weights and different conditions. For the scalar values $\eta=1$, $-1$ and $i$, the allowed orbits are, respectively, all $70$ orbits, those with $|a|$ even ($66$), and those with $|a|=4$ ($60$); so the three scalar strata have, respectively, $70$, $66$ and $60$ coordinates $c_O$ (Example~\ref{ex:coords}).}\label{tab:weights}
\end{table}

\begin{lemma}\label{lem:weights}
Up to $S_4$ the weights are the six types of Table~\ref{tab:weights}; there are $|\Weights|=\NumWeights$ weights and $70$ cyclic orbits of words of degree four.
\end{lemma}
\begin{proof}
A word of period $4$ can have any content of size $4$ except $4e_i$; there are $35-4=31$ such contents, and they fall into the first four types. The words of period $2$ and $1$ are $(x_ix_j)^2$ and $x_i^4$. The counts of orbits follow by dividing the number of words of each content by the orbit size.
\end{proof}

\begin{remark}\label{rem:weights-contents}
Neither map $O\mapsto\at(O)$ nor $a\mapsto\wt(a)$ is injective.
\begin{itemize}
\item Several orbits can have the same weight. For example, $(2,1,1,0)$ is the weight of the three orbits of $x_1x_1x_2x_3$, of $x_1x_1x_3x_2$ and of $x_1x_2x_1x_3$.
\item Different weights can have the same content. The weight $e_1+e_2$ (orbit $\{x_1x_2x_1x_2,x_2x_1x_2x_1\}$) and the weight $2e_1+2e_2$ (orbit of $x_1x_1x_2x_2$) both have content $(2,2,0,0)$. Their orbits are different, and they impose different conditions, $\eta_1\eta_2=1$ and $(\eta_1\eta_2)^2=1$ (Lemma~\ref{lem:orbit-sum}).
\end{itemize}
For this reason the coordinates $c_O$ of the problem (Example~\ref{ex:coords}) are indexed by orbits, not by weights or contents. The weight of an orbit governs which $\eta$ allow it; its content governs how the diagonal torus acts on it.
\end{remark}

\begin{lemma}\label{lem:orbit-sum}
Let $\eta$ be diagonal and $O\in\Orb$. The span of $O$ contains a nonzero $\Phi_\eta$-fixed vector if and only if $\eta^{\at(O)}=1$, and then this vector $b_O$ is unique up to scalar. If $t\in\Gm^4$ acts diagonally on $V$, then $t\cdot b_O=t^{\wt(O)}\,b_O$.
\end{lemma}
\begin{proof}
If $w\in O$ has period $p$ with root $u$, then $\Phi_\eta^p(w)=\eta^{\cont(u)}w$, and $\Phi_\eta^{j}(w)$ for $0\le j<p$ are scalar multiples of the $p$ distinct words of $O$. The second statement holds because all words of $O$ have content $\wt(O)$.
\end{proof}

For $\eta$ diagonal put $S(\eta)=\{a\in\Weights:\eta^a=1\}$ and $\Orb(\eta)=\{O:\at(O)\in S(\eta)\}$. The twisted superpotentials with twist $\eta$ are exactly
\[
\omega=\sum_{O\in\Orb(\eta)}c_O\,b_O .
\]
In coordinates: write $\omega=\sum_w\omega[w]\,w$. Since $\Phi_\eta(x_{w_1}x_{w_2}x_{w_3}x_{w_4})=\eta_{w_4}\,x_{w_4}x_{w_1}x_{w_2}x_{w_3}$ for diagonal $\eta$, comparing coefficients in $\Phi_\eta\omega=\omega$ shows that $\omega$ has twist $\eta$ if and only if
\begin{equation}\label{eq:TW}
\omega[u_1u_2u_3u_4]=\eta_{u_1}\,\omega[u_2u_3u_4u_1]\qquad\text{for all words }u .
\end{equation}
So for a fixed diagonal $\eta$, the twisted superpotentials with twist $\eta$ form the affine space with \emph{coordinates} $c_O$, one for each orbit $O\in\Orb(\eta)$. We normalize $b_O=\sum_{0\le j<p}\Phi_\eta^j(w_O)$, where $w_O$ is the lexicographically least word of $O$ and $p$ its period. The number of coordinates is $|\Orb(\eta)|$; for the generic $\eta$ of a stratum it is the column \#coeff of Table~\ref{tab:maximal}. The relations $\partial^2\omega$ of $D(\omega)$ are the rows of a $16\times16$ matrix $M(\eta,c)$ whose entries are linear in the $c_O$ (Section~\ref{sec:relmatrix}), and the conditions of the classification become polynomial conditions on the coordinates.

\begin{example}\label{ex:coords}
Let $\eta=(\lambda,\lambda^{-1},\mu,\mu^{-1})$ with $\lambda$, $\mu$ generic. A weight $a$ satisfies $\eta^a=\lambda^{a_1-a_2}\mu^{a_3-a_4}=1$ exactly when $a_1=a_2$ and $a_3=a_4$. By Table~\ref{tab:weights}, the weights of this form are $(1,1,1,1)$, with its $6$ orbits, and $(2,2,0,0)$, $(0,0,2,2)$, $(1,1,0,0)$ and $(0,0,1,1)$, with one orbit each. So there are $10$ coordinates. For instance:
\begin{itemize}
\item the orbit of $x_1x_2x_1x_2$ has period $2$ and $b_O=x_1x_2x_1x_2+\eta_2\,x_2x_1x_2x_1=x_1x_2x_1x_2+\lambda^{-1}x_2x_1x_2x_1$;
\item the orbit of $x_1x_2x_3x_4$ has period $4$ and
\[
b_O=x_1x_2x_3x_4+\mu^{-1}x_4x_1x_2x_3+x_3x_4x_1x_2+\lambda^{-1}x_2x_3x_4x_1 ,
\]
the coefficients being $1$, $\eta_4$, $\eta_4\eta_3$ and $\eta_4\eta_3\eta_2$.
\end{itemize}
A twisted superpotential with this twist is $\omega=\sum_Oc_Ob_O$ with $10$ free coefficients $c_O$.
\end{example}

\subsection{Closed weight sets and strata}
\begin{definition}
A set $T\subseteq\Weights$ is \emph{closed} if $T=\Z T\cap\Weights$, and its \emph{rank} is $\rk\Z T$. Let
\[
H_T=\{\eta\in\Gm^4:\eta^a=1\ \text{for all }a\in T\},
\]
a closed subgroup of $\Gm^4$, and let $H_T^0$ be its identity component, a torus of dimension $4-\rk\Z T$. The connected components of $H_T$ are the cosets $\eta_0H_T^0$; we call them the \emph{branches} of $T$. The \emph{stratum} of $T$ is $\{\eta: S(\eta)=T\}$; it is an open subset of a finite union of branches.
\end{definition}
For example, if $e_1+e_2\in T$ then $2e_1+2e_2\in T$, but not conversely.

\begin{proposition}\label{prop:strata}
Consider the strata that admit a nonzero superpotential surviving Lemmas~\ref{lem:cascade} and~\ref{lem:caines}. Up to $S_4\times\operatorname{Gal}$ there are \NumStrata{} of them: \NumStrataRankOne, \NumStrataRankTwo, \NumStrataRankThree{} and \NumStrataRankFour{} with $\rk\Z T$ equal to $1$, $2$, $3$ and $4$, respectively. Every other diagonal $\eta$ admits no superpotential that can define a regular domain.
\end{proposition}
\begin{proof}
We describe the computation (\texttt{classify/strata.py}, exact integer arithmetic) and why it is complete.

\emph{Closed sets.} For diagonal $\eta$ the set $S(\eta)=\{a\in\Weights:\eta^a=1\}$ is closed, since the condition $\eta^a=1$ is preserved by integer combinations. Membership of a weight in $\Z T$ is decided by the Hermite normal form of the matrix of $T$. For a set $C$ of weights write $\overline C=\Z C\cap\Weights$ for its closure. We enumerate the closed sets by a breadth-first search. Start from the closures $\overline{\{a\}}=\Z a\cap\Weights$, and from a closed set $C$ pass to $\overline{C\cup\{a\}}$ for each $a\in\Weights\setminus C$. Every nonempty closed set $T$ is reached: choose $a_1,\dots,a_k\in T$ with $\Z T=\Z\{a_1,\dots,a_k\}$; then
\[
\overline{\{a_1\}}\subseteq\overline{\{a_1,a_2\}}\subseteq\dots\subseteq\overline{\{a_1,\dots,a_k\}}=T,
\]
after dropping repetitions. Closure commutes with permutations of the variables, since $\overline{\sigma C\cup\{\sigma a\}}=\sigma\,\overline{C\cup\{a\}}$. So it suffices to keep one representative of each $S_4$-orbit at every step. There are $652$ closed sets up to $S_4$ ($10598$ in all). The empty set carries no superpotential.

\emph{Filtering.} Run the monomial elimination on the full set $\Orb(T)$, and build the graph of Lemma~\ref{lem:caines} from the surviving orbits. If $\omega$ is supported on $\Orb(T)$ and $D(\omega)$ is a regular domain, Lemma~\ref{lem:support-monotone} applies with $S=\Orb(T)$. So if the elimination kills every orbit, or the graph of the survivors has a vertex of degree at most $1$, no $\eta$ with $S(\eta)=T$ supports a regular domain. This removes $271$ closed sets by the elimination and $210$ more by the vertex-degree condition, leaving $171$.

\emph{Branches.} Let $A_T$ be the matrix whose rows are the weights of $T$, so that $r=\rk A_T=\rk\Z T$. Let $UA_TV=D$ be its Smith normal form, with invariant factors $d_1,\dots,d_r$, and $N=\operatorname{lcm}(d_j)$. The last $4-r$ columns $P_j$ of $V$ span the saturated kernel of $A_T$, so
\[
H_T^0=\Bigl\{\prod_js_j^{P_j}:s_j\in\Gm\Bigr\}.
\] The points $\eta_0=\zeta_N^{e}$ with
\[
e=\sum_{j\le r}m_j\,(N/d_j)\,V_{\cdot j},\qquad 0\le m_j<d_j,
\]
lie in $H_T$ and represent the component group $H_T/H_T^0\cong\bigoplus_j\mu_{d_j}$. On the branch $\eta_0H_T^0$ the generic point has
\[
S=\{a\in\Weights:\ a\cdot P_j=0\ \text{for all }j,\ a\cdot e\equiv0\bmod N\}\supseteq T .
\]
The stratum of $T$ meets the branch exactly when $S=T$, and we keep those branches. Every diagonal $\eta$ lies on a kept branch of $T=S(\eta)$, since the generic point of its branch has $T\subseteq S\subseteq S(\eta)=T$.

\emph{Identification.} Galois conjugation $\zeta_N\mapsto\zeta_N^k$ maps $\eta_0H_T^0$ to $\eta_0^kH_T^0$, and a permutation stabilizing $T$ permutes the branches of $T$. Permutations not stabilizing $T$ were already used to choose the representative of $T$. A branch is determined by its $N$-torsion points $\{\zeta_N^{e+Pt}\}$, because $s\mapsto s^P$ is a split embedding of tori. Comparing these finite sets identifies the branches. The $448$ kept branches of the $171$ surviving closed sets fall into \NumStrata{} classes, $1$, $6$, $41$ and $88$ of them with $\rk\Z T$ equal to $1$, $2$, $3$ and $4$, respectively. They are listed with $(T,N,e,P)$ in \cite{repo}, file \texttt{classify/strata.json}.
\end{proof}

\subsection{The relation matrix}\label{sec:relmatrix}
Fix a stratum and write $\omega=\sum_{O\in\Orb(T)}c_Ob_O$, where $\Orb(T)=\{O:\at(O)\in T\}$. The relation space $R=\partial^2\omega$ is the row space of the $16\times16$ matrix $M(\eta,c)$. Its rows are indexed by the outer letters $(w_1,w_4)$ and its columns by the middle monomials $w_2w_3$, and the entry in row $(w_1,w_4)$ and column $w_2w_3$ is the coefficient of the word $w=w_1w_2w_3w_4$ in $\omega$.

\begin{lemma}\label{lem:single-term}
Each entry of $M$ is a single term: the entry indexed by the word $w$ equals $c_O\,\eta^{e}$, where $O$ is the unique orbit containing $w$ and $\eta^e$ is a monomial in $\eta$ depending only on $w$. In particular the entry vanishes at a point exactly when $c_O$ does.
\end{lemma}
\begin{proof}
The map $w\mapsto\bigl((w_1,w_4),w_2w_3\bigr)$ is a bijection from the $256$ words onto the $16\times16$ entries, and every word lies in exactly one orbit. So the entry indexed by $w$ is $c_O$ times the coefficient of $w$ in $b_O$. Let $p$ be the period of $O$, and let the base word $w_O$ be the lexicographically least word of $O$. We normalize $b_O=\sum_{j=0}^{p-1}\Phi_\eta^j(w_O)$, so that the coefficient of $w_O$ in $b_O$ is $1$ for every $\eta$. Then the vectors $\Phi_\eta^j(w_O)$ are nonzero monomials in $\eta$ times the $p$ distinct words of $O$, and each word of $O$ occurs exactly once. This includes the orbits of period $1$ and $2$, whose sum runs over $j<p$ only. So the coefficient of $w$ in $b_O$ is a monomial in $\eta$.
\end{proof}
Since the support of $\omega$ is a union of orbits, it is closed under cyclic rotation of words. Every cyclically consecutive pair of letters of a word is the middle pair of one of its rotations. Hence, by Lemma~\ref{lem:single-term}, the monomial $x_ax_b$ occurs in some relation at a point $q\in\operatorname{Spec}\kk[c_O:O\in\Orb(T)]$, for fixed $\eta$, if and only if $x_a$ and $x_b$ are cyclically consecutive letters of a word whose coefficient is nonzero at $q$. In particular the graph $\Gamma$ of Lemma~\ref{lem:caines} at $q$ is determined by the support of $\omega$ at $q$. The algebra $D(\omega)$ can be regular only if $\rk M=6$.

\begin{lemma}[Blocks]\label{lem:blocks}
The matrix $M$ is block diagonal, the blocks being the connected components of its row/column incidence graph, and $\rk M=\sum_i\rk B_i$.
\end{lemma}

\begin{proposition}[Duality]\label{prop:duality}
Let $J(x,y)=(y,x)$ on ordered pairs of letters, let $P_J$ be its permutation matrix, and let $D=\operatorname{diag}(\eta_y^{-1})_{(x,y)}$. Then
\[
M=D\,P_J\,M^{\mathsf T}P_J\,D
\]
for every diagonal $\eta$, every superpotential with twist $\eta$ and every value of the coefficients. Consequently each block $B$ is either self-dual or has a partner $B'$ with $B'=D_1B^{\mathsf T}D_2$, where the rows of $B'$ are ordered as the images under $J$ of the columns of $B$, its columns as the images of the rows of $B$, and $D_1,D_2$ are restrictions of $D$. In particular paired blocks have equal rank at every point.
\end{proposition}
\begin{proof}
Applying~\eqref{eq:TW} twice gives $\omega[abcd]=\eta_a\eta_b\,\omega[cdab]$. Since the entry of $M$ in row $(a,d)$ and column $bc$ is $\omega[abcd]$, this says
\[
M_{(c,b),(d,a)}=\eta_b^{-1}\,\eta_a^{-1}\,M_{(a,d),(b,c)}\qquad\text{for all }a,b,c,d .
\]
The factor $\eta_b^{-1}$ depends only on the second letter of the row index $(c,b)$, and $\eta_a^{-1}$ only on the second letter of the column index $(d,a)$, which gives the matrix identity. No condition on orbits or periods is needed. So $J$, which sends the row $(a,d)$ to the column $(d,a)$ and the column $(b,c)$ to the row $(c,b)$, is an involution of the row/column incidence graph of $M$ that exchanges rows and columns. It therefore maps each block $B$ to a block $B'$, either $B$ itself or another block, and with the stated orderings $B'=D_1B^{\mathsf T}D_2$. Since $D_1,D_2$ are invertible, $\rk B'=\rk B$.
\end{proof}

Stage~B imposes equal ranks on paired blocks, pairing the entry of a word with the entry of that word rotated twice, which is exactly $J$.

\section{Necessary conditions from the domain property and growth}\label{sec:necessary}

Throughout this section $A=D(\omega)$ is an AS-regular domain.

\begin{lemma}[Monomial elimination]\label{lem:cascade}
If a row of $M$ has a single nonzero entry $c_O\eta^e$, then $c_O=0$. Setting such coefficients to zero and repeating, we reach a support on which no row has a single nonzero entry; we call this process \emph{monomial elimination}.
\end{lemma}
\begin{proof}
Otherwise $R$ contains a monomial $x_ix_j$, and $A$ is not a domain.
\end{proof}

\begin{lemma}[Two-generator lemma]\label{lem:twogen}
For subspaces $U$ and $U'$ of $V$ we have $\dim R\cap(U\otimes U')\le(\dim U-1)(\dim U'-1)$. In particular, for each pair $a\neq b$, the relations supported on the four monomials $x_a^2$, $x_ax_b$, $x_bx_a$ and $x_b^2$ span a space of dimension at most $1$.
\end{lemma}
\begin{proof}
The Segre variety $\mathbb{P}(U)\times\mathbb{P}(U')\subset\mathbb{P}(U\otimes U')$ has codimension $(\dim U-1)(\dim U'-1)$. A larger linear subspace meets it, so $R$ would contain a product $uv$ with $u,v\neq0$, contradicting the domain property.
\end{proof}

\begin{lemma}[Column cap]\label{lem:colcap}
No block has full column rank.
\end{lemma}
\begin{proof}
Otherwise every monomial indexing a column of that block lies in $R$.
\end{proof}

\begin{lemma}[Vertex-degree condition; generalizing {\cite[Lemma 4.0.7]{Caines}}]\label{lem:caines}
Let $\Gamma$ be the graph on $\{1,\dots,4\}$ with an edge $i - j$, for $i\neq j$, whenever $x_ix_j$ or $x_jx_i$ occurs with nonzero coefficient in some relation. If $A$ has polynomial growth (for example, if $A$ is AS-regular), then every vertex of $\Gamma$ has degree at least $2$.
\end{lemma}
\begin{proof}
Let $J\subseteq T(V)$ be the ideal generated by the monomials $x_ax_b$ that occur with nonzero coefficient in some element of $R$. Every element of $R$ is a combination of such monomials, so $(R)\subseteq J$, and there is a graded surjection $A=T(V)/(R)\twoheadrightarrow T(V)/J$. Hence $\dim A_d\ge\dim(T(V)/J)_d$. The words containing no adjacent pair $x_ax_b\in J$ form a basis of $T(V)/J$.

Suppose some vertex $i$ has degree at most $1$ in $\Gamma$. Then $i$ has two distinct non-neighbours $j\neq k$, so none of $x_ix_j$, $x_jx_i$, $x_ix_k$ and $x_kx_i$ lies in $J$. The $2^m$ words
\[
x_ix_{c_1}x_ix_{c_2}\cdots x_ix_{c_m},\qquad c_1,\dots,c_m\in\{j,k\},
\]
are distinct and contain no pair from $J$. So $\dim A_{2m}\ge2^m$, and $A$ has exponential growth.
\end{proof}
Loops $x_i^2$ play no role.

\begin{remark}
Lemma~\ref{lem:caines} is a special case of the following. Consider the digraph on $\{1,\dots,4\}$, loops allowed, with an arrow $a\to b$ whenever $x_ax_b\notin J$. If it has a strongly connected component that is not a single cycle, then $A$ has exponential growth. We do not use this stronger form. On our data it would remove $26$ further strata, none of which carries a candidate component.
\end{remark}

The \emph{term rank} of a set of entries of a matrix is the largest number of these entries no two of which lie in the same row or column. It is the largest rank of a matrix whose nonzero entries lie in the given set, and so bounds the rank of any such matrix.
\begin{lemma}[Term rank]\label{lem:termrank}
If $\rk B_i=r_i$ on a component, then the term rank of the support of $B_i$ is at least $r_i$.
\end{lemma}

The three tests above depend only on supports, and they are monotone. For a set $S$ of orbits, let $S'\subseteq S$ be the set of orbits that survive the monomial elimination of Lemma~\ref{lem:cascade} run on $S$, and let $\Gamma(S')$ be the graph of Lemma~\ref{lem:caines} built from the words of the orbits in $S'$.

\begin{lemma}[Support filters are monotone]\label{lem:support-monotone}
Let $\omega=\sum_Oc_Ob_O$ with $c_O=0$ for $O\notin S$, and suppose $A=D(\omega)$ is a domain. Then:
\begin{enumerate}
\item $c_O=0$ for every $O\notin S'$;
\item the graph $\Gamma$ of $A$ is a subgraph of $\Gamma(S')$;
\item for each block $B_i$, the term rank of the support of $B_i(\omega)$ is at most its term rank on $S'$.
\end{enumerate}
In particular, if $S'$ is empty, or $\Gamma(S')$ has a vertex of degree at most $1$, then $A$ is not an AS-regular domain.
\end{lemma}
\begin{proof}
By Lemma~\ref{lem:single-term} the support of $M$ is the set of words whose orbit coefficient is nonzero, with no cancellation. We show by induction along the elimination that every coefficient it forces to vanish is zero for $\omega$. At each step the row in question has, for $\omega$, at most the single nonzero entry that it has on the current support. If that entry were nonzero, then $R$ would contain a monomial, which contradicts Lemma~\ref{lem:cascade}. This proves~(1). By the paragraph after Lemma~\ref{lem:single-term}, the graph $\Gamma$ is determined by the support of $\omega$, which lies in $S'$; this gives~(2), and~(3) holds because term rank can only drop when the support shrinks. If $S'$ is empty then $\omega=0$. If $\Gamma(S')$ has a vertex of degree at most $1$, so does $\Gamma$, and Lemma~\ref{lem:caines} applies, since an AS-regular algebra has polynomial growth.
\end{proof}

\begin{remark}[Other dimensions]\label{rem:higher-dim}
\draft{The results of this section do not depend on the dimension. Let $A=D(\omega)=T(V)/(\partial^{d-2}\omega)$ be the derivation-quotient algebra of a twisted superpotential $\omega\in V^{\otimes d}$, with $\dim V=n$, and let $M$ be the matrix whose rows are indexed by the outer $d-2$ letters and whose columns by the middle two letters of a word. Then Lemmas~\ref{lem:cascade}, \ref{lem:twogen}, \ref{lem:colcap} and~\ref{lem:termrank} hold for any quadratic domain, with the same proofs, and Lemmas~\ref{lem:single-term} and~\ref{lem:support-monotone} hold because each entry of $M$ is still the coefficient of a single word. Lemma~\ref{lem:caines} becomes: if $A$ has polynomial growth, then every vertex of $\Gamma$ has degree at least $n-2$. The proof is the same: a vertex of degree at most $n-3$ has two distinct non-neighbours. No lower bound on $n$ is needed, since for $n\le2$ the statement is empty. Section~\ref{sec:nakayama} uses monomial elimination in dimension five.}
\end{remark}

\section{Twist homogeneity}\label{sec:homog}

Fix a closed weight set $T$ of rank $r$ and a branch $\eta_0H_T^0$. Let
\[
G_T=\{t\in\Gm^4: t^{\wt(a)-\wt(a')}=1\text{ for all }a,a'\in T\}.
\]
For $t\in G_T$ the value $\chi(t)=t^{\wt(a)}$ does not depend on $a\in T$. By Lemma~\ref{lem:orbit-sum}, the element $t$ acts on every $b_O$ with $O\in\Orb(T)$ by the same scalar $\chi(t)$.

\begin{lemma}\label{lem:GT-aut}
Let $\eta\in\eta_0H_T^0$, let $\omega=\sum_Oc_Ob_O$ be a superpotential supported on $\Orb(T)$, and let $t\in G_T$. Then $\operatorname{diag}(t)$ is a graded automorphism of $D(\omega)$, with $\hdet t=\chi(t)$. The Zhang twist $D(\omega)^t$ equals $D(\omega^t)$, where $\omega^t$ is the superpotential with
\[
\omega^t[w]=\omega[w]\,t_{w_2}^{-1}t_{w_3}^{-2}t_{w_4}^{-3}\qquad\text{for each word }w=w_1w_2w_3w_4 .
\]
It is supported on the same orbits and has twist $\eta\cdot\pi(t)$, where
\[
\pi(t)=t^4\chi(t)^{-1}.
\]
Its coordinates are $c^t_O=c_O\,t_{w_2}^{-1}t_{w_3}^{-2}t_{w_4}^{-3}$, where $w=w_O$ is the lexicographically least word of $O$. So $t$ acts on the coordinates $c$ by a diagonal character, and
\[
M(\eta\pi(t),c^t)=D_{\mathrm{row}}\,M(\eta,c)\,D_{\mathrm{col}},\qquad D_{\mathrm{row}}=\operatorname{diag}\bigl(t_{w_4}^{-3}\bigr)_{(w_1,w_4)},\quad D_{\mathrm{col}}=\operatorname{diag}\bigl(t_{w_2}^{-1}t_{w_3}^{-2}\bigr)_{w_2w_3}.
\]
\end{lemma}
\begin{proof}
Write $\omega=\sum_w\omega[w]\,w$; by~\eqref{eq:TW}, the element $\omega$ has twist $\eta$ if and only if $\omega[u_1u_2u_3u_4]=\eta_{u_1}\omega[u_2u_3u_4u_1]$ for all words $u$. Since $t$ multiplies each $b_O$ with $O\in\Orb(T)$ by $\chi(t)$ (Lemma~\ref{lem:orbit-sum}), we have $t^{\otimes4}\omega=\chi(t)\,\omega$, that is,
\begin{equation}\label{eq:CHI}
t_{w_1}t_{w_2}t_{w_3}t_{w_4}=\chi(t)\qquad\text{whenever }\omega[w]\neq0 .
\end{equation}
In particular $(t\otimes t)\partial^2\omega=\partial^2\omega$, so $t$ is a graded automorphism of $D(\omega)$, and $\hdet t=\chi(t)$.

By definition of $\omega^t$ and~\eqref{eq:CHI},
\[
\frac{\omega^t[u_1u_2u_3u_4]}{\omega^t[u_2u_3u_4u_1]}=\eta_{u_1}\,t_{u_1}^{3}t_{u_2}^{-1}t_{u_3}^{-1}t_{u_4}^{-1}=\eta_{u_1}\,t_{u_1}^4\chi(t)^{-1},
\]
so $\omega^t$ satisfies~\eqref{eq:TW} with $\eta\pi(t)$ in place of $\eta$. It is supported on the same orbits, so by the uniqueness in Lemma~\ref{lem:orbit-sum} it is $\sum_Oc^t_Ob_O$, where $b_O$ is now taken for $\eta\pi(t)$. Comparing coefficients of the base word $w_O$, which is $1$ in $b_O$ for every twist, gives the formula for $c^t_O$.

In $D(\omega)^t$ we have $x_a*x_b=t_b\,x_ax_b$, so its relation space is $(1\otimes t^{-1})R$: the column $w_2w_3$ of $M$ is multiplied by $t_{w_3}^{-1}$. The matrix of $\omega^t$ is $M$ with row $(w_1,w_4)$ multiplied by $t_{w_4}^{-3}$ and column $w_2w_3$ multiplied by $t_{w_2}^{-1}t_{w_3}^{-2}$; this is the displayed identity. The two column scalings differ by $(t_{w_2}t_{w_3})^{-1}$, which on the support equals $\chi(t)^{-1}t_{w_1}t_{w_4}$ by~\eqref{eq:CHI}, a row scaling. So the two matrices have the same row space, and $D(\omega^t)=D(\omega)^t$.

The exponents are forced. If $\omega^t[w]=\omega[w]\,t_{w_1}^{a_1}t_{w_2}^{a_2}t_{w_3}^{a_3}t_{w_4}^{a_4}$ satisfies~\eqref{eq:TW} for $\eta\pi(t)$, then, modulo adding a constant to all $a_i$ (a factor $\chi(t)^k$), we need $a_1-a_4=3+k$ and $a_{i+1}-a_i=-1+k$ for $i=1,2,3$. Summing gives $k=0$, so $(a_1,\dots,a_4)=(0,-1,-2,-3)$ up to a common shift. This also rederives the formula $\eta_{A^\sigma}=\hdet(\sigma)^{-1}\sigma^4\eta_A$ of Section~\ref{sec:prelim} for diagonal $\sigma$.

The argument is word by word and does not use the period. As a check, consider an orbit of period $2$, say $\{abab,baba\}$. The formula gives $\omega^t[abab]=\omega[abab]\,t_a^{-2}t_b^{-4}$ and $\omega^t[baba]=\omega[baba]\,t_a^{-4}t_b^{-2}$, with ratio $\eta_a\,t_a^2t_b^{-2}=\eta_a\,\pi(t)_a$, since $\chi(t)=t_a^2t_b^2$. For the orbit $\{x_a^4\}$ both sides of~\eqref{eq:TW} force $\eta_a=1$, and $\pi(t)_a=t_a^4/t_a^4=1$.
\end{proof}

\begin{remark}
The pipeline does not use the closed formula of Lemma~\ref{lem:GT-aut}: it solves for the row and column scalings on each stratum (Remark~\ref{rem:eta0}(1)), which checks the form $D_{\mathrm{row}}MD_{\mathrm{col}}$ independently.
\end{remark}

\begin{proposition}\label{prop:transitive}
The homomorphism $\pi\colon G_T^0\to H_T^0$ is surjective, and its kernel is finite modulo scalars.
\end{proposition}
\begin{proof}
It suffices to treat $\pi(t)=t^4\chi(t)^{-1}$.
\begin{enumerate}
\item The image of $\pi$ lies in $H_T^0$. For $a\in T$ we have $4a=|a|\wt(a)$, so
\[
\pi(t)^a=t^{4a}\chi(t)^{-|a|}=\bigl(t^{\wt(a)}\bigr)^{|a|}\chi(t)^{-|a|}=1 .
\]
So $\pi(G_T^0)\subseteq H_T$, and in fact $\subseteq H_T^0$ because $G_T^0$ is connected.
\item Dimensions. The contents $\wt(a)$ of the weights $a\in T$ are positive multiples of these weights, so they span a lattice of rank $r$. They lie on the affine hyperplane $\sum_i x_i=4$, which misses the origin, so their differences span a lattice of rank $r-1$. Hence $\dim G_T^0=5-r$. The scalars lie in $G_T^0$ and map to $1$, so modulo scalars the source has dimension $4-r=\dim H_T^0$.
\item The kernel. If $\pi(t)=1$ then $t_i^4=\chi(t)$ for all $i$, so $t$ is a scalar times an element of a finite group.
\end{enumerate}
A homomorphism of tori of equal dimension with finite kernel is surjective.
\end{proof}
\draft{In terms of cocharacter lattices, $G_T^0$ has cocharacter lattice $\{\lambda\in\Z^4:\lambda\cdot(\wt(a)-\wt(a'))=0\text{ for all }a,a'\in T\}$, and $H_T^0$ has $\{\mu\in\Z^4:\mu\cdot a=0\text{ for all }a\in T\}$. The map $\pi$ induces
\[
\lambda\longmapsto4\lambda-(\lambda\cdot\wt(a_0))\,(1,1,1,1),
\]
for any $a_0\in T$; its image is orthogonal to $T$ because $4a=|a|\wt(a)$. Its kernel is $\Z(1,1,1,1)$, the cocharacters of the scalars, and both lattices modulo this have rank $4-r$. So the map has finite cokernel, which is the statement of Proposition~\ref{prop:transitive}.}

\begin{theorem}[Theorem~\ref{thm:homog}]\label{thm:homog-body}
Let $X$ be the locus of pairs $(\eta,c)$ with $\eta\in\eta_0H_T^0$ and $c$ a coefficient vector on $\Orb(T)$, satisfying a fixed vector of block ranks, the vanishing of the coefficients in rank-$0$ blocks, and the following closed consequence of Lemma~\ref{lem:twogen}: for each pair $a\neq b$, the rows of $M$ whose support lies in the four monomials $x_a^2$, $x_ax_b$, $x_bx_a$ and $x_b^2$ for all $c$ span a space of dimension at most $1$. Then:
\begin{enumerate}
\item $G_T^0$ acts on $X$ by $t\cdot(\eta,c)=(\eta\pi(t),c^t)$;
\item every irreducible component $C$ of $X$ is $G_T^0$-stable and dominates $\eta_0H_T^0$;
\item for every $\eta$ in the branch, each irreducible component $Y$ of the fibre $X_\eta$ is contained in the closure, in $X$, of the generic fibre of the component $G_T^0\cdot Y$ of $X$;
\item for each such $Y$ there are a geometric component $Y'$ of the generic fibre and an element $t\in G_T^0$, defined over an algebraic closure of the function field of the branch, with $Y=t^{-1}\cdot Y'$. In particular the algebras on $Y$ are Zhang twists of algebras on $Y'$.
\end{enumerate}
\end{theorem}

The locus $X$ is locally closed: the conditions $\rk B_i\ge r_i$ are open, and the conditions $\rk B_i\le r_i$, the vanishing conditions and the two-generator conditions are closed. So $X$ is open in its closure $\overline X$. Components of $X$ are taken in $X$; since $X$ is open in $\overline X$, the map $C\mapsto\overline C$ is a bijection onto the components of $\overline X$, with $C=\overline C\cap X$. Points of $\overline X\setminus X$ have smaller block ranks and belong to the locus $X$ of another vector of block ranks. Theorem~\ref{thm:homog-body} and Corollary~\ref{cor:dead-global} are statements about points of $X$.

\begin{proof}
\begin{enumerate}
\item By Lemma~\ref{lem:GT-aut}, the map $(\eta,c)\mapsto(\eta\pi(t),c^t)$ is an algebraic action of $G_T^0$ on the space of pairs, and $M(\eta\pi(t),c^t)=D_{\mathrm{row}}M(\eta,c)D_{\mathrm{col}}$ with invertible diagonal matrices. So the block structure, the block ranks, the zero coefficients and, up to units, the two-generator minors are preserved. Hence $G_T^0$ preserves $X$ and $\overline X$, covering the action of Proposition~\ref{prop:transitive} on the base.
\item A connected algebraic group acting on $X$ fixes each of its finitely many irreducible components. The image of a component $C$ in $\eta_0H_T^0$ is nonempty and $G_T^0$-stable. Since $\pi$ is surjective (Proposition~\ref{prop:transitive}), the image is the whole branch.
\item Fix $\eta$ in the branch, and let $K=\ker\pi$, which is the scalars times a finite group. The map $G_T^0\times X_\eta\to X$, $(t,x)\mapsto t\cdot x$, is surjective: given $(\eta',c')\in X$, choose $t$ with $\pi(t)=\eta'\eta^{-1}$; then $t^{-1}\cdot(\eta',c')\in X_\eta$. Its fibres are $K$-orbits. Since $G_T^0$ is connected, the components of $G_T^0\times X_\eta$ are the products $G_T^0\times Y$ for components $Y$ of $X_\eta$. So every component of $X$ has the form $C=G_T^0\cdot Y$, and $C\cap X_\eta$ is the finite union of the translates $k\cdot Y$ for $k\in K$. The scalars fix each $Y$.
\item Let $Y$ be a component of $X_\eta$ and $C=G_T^0\cdot Y$. Then $C$ is irreducible and dominates the branch, so its generic point lies over the generic point of the branch, and $C$ is the closure in $X$ of its generic fibre. Hence $Y$ is contained in the closure, in $X$, of the generic fibre of $C$.
\item Over an algebraic closure of the function field of the branch, choose $t$ with $\pi(t)=\eta_{\mathrm{gen}}\eta^{-1}$; this needs roots of the coordinates $s$, as in Remark~\ref{rem:eta0}(1). Then $Y'=t\cdot Y$ is a geometric component of the generic fibre, and $Y=t^{-1}\cdot Y'$. By Lemma~\ref{lem:GT-aut}, the algebra at $t^{-1}\cdot y'$ is the Zhang twist of the algebra at $y'$ by $t^{-1}$. A component of the generic fibre over the function field may split geometrically into several translates of $Y'$ (Remark~\ref{rem:eta0}(2)).\qedhere
\end{enumerate}
\end{proof}

Every Koszul AS-regular domain $A=D(\omega)$ with $\eta$ in the branch lies in the locus $X$ of Theorem~\ref{thm:homog-body} for its own vector of block ranks: the ranks sum to $6$, the coefficients in rank-$0$ blocks vanish, and the closed two-generator conditions hold by Lemma~\ref{lem:twogen}. So it lies on some irreducible component of some such $X$. The next result shows that the verdicts computed at generic points of these components are valid at every point. The key is that each test is applied only in the direction preserved under specialization.

\begin{corollary}\label{cor:dead-global}
Let $C$ be an irreducible component of $X$, for a vector of block ranks $(r_i)$ with $\sum_ir_i=6$. Let $S\subseteq\Orb(T)$ be the set of orbits whose coefficient does not vanish identically on $C$, the \emph{support} of $C$. Suppose that one of the following holds.
\begin{enumerate}
\item The monomial elimination of Lemma~\ref{lem:cascade}, run on $S$, forces every coefficient to vanish.
\item After the elimination, the graph $\Gamma$ of Lemma~\ref{lem:caines} built from the remaining support has a vertex of degree at most $1$.
\item After the elimination, some block $B_i$ has term rank less than $r_i$ on the remaining support.
\item At the generic point of $C$ we have $\dim A_d>\binom{d+3}{3}$ for some $d$.
\item For some pair $a\neq b$, at the generic point of $C$ the relation space contains two independent relations in $\kk\langle x_a,x_b\rangle_2$. Since $\rk M=6$ on $X$, this is equivalent to the $5\times5$ minors of the submatrix of $M$ on the $12$ columns other than the four monomials $x_a^2$, $x_ax_b$, $x_bx_a$ and $x_b^2$, lying in the prime ideal of $C$.
\end{enumerate}
Then no point of $C$, in any fibre, is an AS-regular domain.
\end{corollary}

\begin{remark}
No rank condition is needed: $C$ lies in $X$, so the blocks have ranks exactly $r_i$ and $\rk M=6$ at every point of $C$. Stage~C recomputes $\rk M$ at the certified generic point only as a consistency check, and it was always $6$.

Conversely, these are the only situations in which the pipeline declares a component dead. In particular, a generic value $\dim A_d<\binom{d+3}{3}$ is never used to exclude a component; it would be recorded separately as ``too small'', and it did not occur.
\end{remark}

\begin{proof}
\begin{enumerate}
\item \emph{Supports only shrink.} By Lemma~\ref{lem:single-term} no cancellation occurs in $M$: the support of the relations at a point is exactly the set of words whose coefficient is nonzero there. The coefficients outside $S$ vanish on $C$, so every point $p$ of $C$ has support contained in $S$. In particular each row and each block of $M(p)$ has support contained in the corresponding support at the generic point.
\item \emph{The support tests are monotone.} Let $p\in C$ be a point at which $A$ is an AS-regular domain. Its support is contained in $S$, so Lemma~\ref{lem:support-monotone} applies with this $S$.
\begin{itemize}
\item In case~(1) the support $S'$ is empty, so $\omega(p)=0$, which is impossible.
\item In case~(2), $\Gamma(S')$ has a vertex of degree at most $1$, which is impossible by the same lemma.
\item The rank of a matrix is at most the term rank of its support. Since $p\in X$, the block $B_i(p)$ has rank exactly $r_i$, so by part~(3) of the lemma $r_i$ is at most the term rank of $B_i$ on $S'$. Case~(3) says the opposite.
\end{itemize}
\item \emph{Hilbert series.} On $C$ the relation space $R(p)$ has constant dimension $6$, so it is a vector bundle on $C$. For each $d$, the space $I_d(p)=\sum_{a+b=d-2}V^{\otimes a}\otimes R(p)\otimes V^{\otimes b}$ is the image of a map of vector bundles. Its dimension is therefore lower semicontinuous, and $\dim A_d(p)=4^d-\dim I_d(p)$ is upper semicontinuous: it can only increase under specialization. In case~(4) every point of $C$ has $\dim A_d>\binom{d+3}{3}$, so no point has the Hilbert series $(1-t)^{-4}$. A generic value below $\binom{d+3}{3}$ would give no information, because it could rise to the expected value at special points. That is why only the inequality $>$ is used.
\item \emph{Two-generator condition.} Let $M'$ be the submatrix of $M$ on the $12$ columns other than the four monomials $x_a^2$, $x_ax_b$, $x_bx_a$ and $x_b^2$. A relation lies in $\kk\langle x_a,x_b\rangle_2$ exactly when the corresponding combination of rows vanishes on these columns, so
\[
\dim\bigl(R\cap \kk\langle x_a,x_b\rangle_2\bigr)=\rk M-\rk M'=6-\rk M'
\]
on $C$. The rank of $M'$ can only drop under specialization, so this dimension can only increase. In case~(5) it is at least $2$ at every point of $C$, contradicting Lemma~\ref{lem:twogen}. Note that this condition is \emph{open} (it says $\rk M'\ge5$), so unlike the narrow version built into $X$ it cannot be imposed as equations; it is applied as a filter.
\item \emph{Where the verdicts are computed.} The support $S$ is read off from the prime ideal of $C$. Cases~(4) and~(5) are evaluated exactly, at a certified generic point of $C$ over a function field (Section~\ref{sec:results}). For the seven components of case~(5) without a certified generic point, the minors were checked to lie in the prime ideal of $C$. By Theorem~\ref{thm:homog-body}, the generic point of $C$ is the generic point of a component of the generic fibre of the stratum, where stage~B computed it. Steps~1--4 extend each verdict from the generic point to every point of $C$, in every fibre of the branch.\qedhere
\end{enumerate}
\end{proof}

\begin{corollary}\label{cor:onepoint}
For a stratum of rank $r<4$, each geometric component of the generic fibre is a Zhang twist, by an element of the torus $G_T^0$, of a component of the $\Orb(T)$-supported fibre over the torsion point $\eta_0$. In particular the generic fibre may be computed over $\Q(\zeta_N)$ at $\eta_0$ instead of over $\Q(\zeta_N)(s_1,\dots,s_{4-r})$.
\end{corollary}

\begin{remark}\label{rem:eta0}
\begin{enumerate}
\item In practice the twist is made explicit as follows. \draft{Write the branch as $\eta(s)=\eta_0\prod_js_j^{P_j}$ with $s\in\Gm^{4-r}$, as in the proof of Proposition~\ref{prop:strata}. By Lemma~\ref{lem:single-term}, the entry of $M$ in the row $(w_1,w_4)$ and the column $w_2w_3$ is $c_O\,\eta^{\varepsilon(w)}$ for an exponent vector $\varepsilon(w)\in\Z^4$, so along the branch it is $c_O\,\eta_0^{\varepsilon(w)}s^{P^{\mathsf T}\varepsilon(w)}$. We look for vectors $\gamma_O\in\Z^{4-r}$ for the orbits, $\alpha_{(w_1,w_4)}$ for the rows and $\beta_{w_2w_3}$ for the columns, and the smallest integer $L\ge1$, with
\[
\gamma_O+L\,P^{\mathsf T}\varepsilon(w)=\alpha_{(w_1,w_4)}+\beta_{w_2w_3}\qquad\text{for every word }w\in O .
\]
This is a linear system over $\Z$. Putting $s=u^L$ with $u\in\Gm^{4-r}$, we get $M(\eta(u^L),u^{\gamma}c)=\operatorname{diag}(u^{\alpha})\,M(\eta_0,c)\,\operatorname{diag}(u^{\beta})$, where $u^\gamma c$ has coordinates $u^{\gamma_O}c_O$. So a prime $Q_0$ at $\eta_0$ gives the generic component $\langle g(u^{-\gamma}c):g\in Q_0\rangle\cap F[c]$.}
\item Components over $\Q(\zeta_N)(s)$ correspond to orbits of $\eta_0$-components under the finite kernel of $\pi$. So counts over $\kk$ agree with those at $\eta_0$, but counts over $\Q(\zeta_N)(s)$ need not.
\item The computation at $\eta_0$ reproduces the components found over $\Q(\zeta_N)(s)$ in every case where both were computed (Appendix~\ref{app:software}).
\item Up to twist, every Nakayama automorphism may be taken to have finite order, in fact of order $2^k$ with $k\le5$ (Corollary~\ref{cor:2power}).
\end{enumerate}
\end{remark}

\section{Computing the generic fibres}\label{sec:fibres}

\subsection{Rank combinations}\label{sec:rankcomb}
For each stratum we branch over vectors $\underline r=(r_i)$ with:
\begin{itemize}
\item the entries sum to $6$;
\item each entry $r_i$ is at most $\min(\text{generic rank of }B_i,\ \#\text{cols}(B_i)-1)$;
\item dual blocks have equal entries, that is, $r_B=r_{B'}$.
\end{itemize}
The ideal of a combination is generated by the $(r_i+1)$-minors of each block, by $c_O=0$ for the orbits in blocks with $r_i=0$, and by the minors of Lemma~\ref{lem:twogen}.

Its radical is decomposed in one of two ways:
\begin{itemize}
\item over $F=\Q(\zeta_N)(s)$ in Magma;
\item by minimal primes over $\Q$ in Macaulay2, either with $s$ as a variable or at the torsion point (Corollary~\ref{cor:onepoint}), followed by re-decomposition over $F$.
\end{itemize}
Here the $r_i$ are the ranks at the generic point of the combination over $\Q(\zeta_N)(s)$. We keep the primes on which every block has rank exactly $r_i$; a prime is discarded when its generic point drops a rank, so for the kept primes the fibre is the locus of the combination.

At the generic point of each branch, the vector $\underline r$ does not depend on the choice of eigenbasis of $\eta$, up to the evident permutation of blocks. Indeed, two eigenbases differ by an element of the centralizer $C_\eta$ and a permutation stabilizing $\eta$; the generic centralizer preserves the row and column spaces of each block by Lemma~\ref{lem:centralizer-stable}, and a permutation stabilizing $\eta$ maps blocks to blocks. At special points, where further eigenvalues coincide and the centralizer is larger, we do not claim that the individual block ranks are invariants of a superpotential without a chosen basis.

The scope of stage~B is the following. It decomposes only the generic fibre of each branch, over $\Q(\zeta_N)(s)$, and only in the fixed eigenbasis of $\eta$ chosen by the pipeline. The other fibres over the branch are covered by twist homogeneity (Theorem~\ref{thm:homog-body}); the completeness argument uses only the fixed eigenbasis and twist homogeneity, not the invariance of $\underline r$ at special points. Nothing else is enumerated.

\subsection{Generic points and the Hilbert test}
For each stage-B prime $Q$ we write down a generic point over a field $F_t$, using the first of the following methods that works:
\begin{enumerate}[label=(\alph*)]
\item a rational coordinate projection, when $Q$ has degree $1$ over $F(U)$ for a set $U$ of free coordinates;
\item for a pure binomial prime, the Smith form of its exponent lattice, adjoining roots $s_j=u_j^L$;
\item a toric solve followed by linear elimination;
\item birational elimination in the coordinates $c$, completing squares and adjoining square roots where needed.
\end{enumerate}
The field $F_t$ is a rational function field over $\Q(\zeta_N)$ or $\Q(\zeta_N)(s)$, or a finite extension of these (the roots $r$ and $a$ of Appendix~\ref{app:relations}). The point is certified: all generators of $Q$ vanish at it, the Jacobian with respect to the free parameters has rank $\dim Q$, so it is a generic point and not a special one, and the relation matrix has rank exactly $6$ over $F_t$.

The Hilbert test computes a noncommutative Gr\"obner basis of the generic algebra over $F_t$ up to degree $8$, and compares $\dim A_d$, the number of standard words, with $\binom{d+3}{3}$ for $d=3,\dots,8$, stopping at the first mismatch. In all $371$ components excluded by this test, the generic dimension exceeds the expected one; the first mismatch is in degree $3$ for $271$ of them (including \texttt{st096\_2211\_22}, with $\dim A_3=22$), $4$ for $55$, $5$ for $41$, $6$ for $1$ and $7$ for $3$. No component was ever too small. By upper semicontinuity, no point of such a component has the Hilbert series of an AS-regular algebra (Corollary~\ref{cor:dead-global}). Table~\ref{tab:unresolved} lists the eight components whose generic point stage~C did not reach directly.

\subsection{Outcome}
The counts are in Section~\ref{sec:results}. \draft{The rank of each stratum and the components over it are listed in the file \texttt{paper\_data/strata.csv} of \cite{repo}.}

\section{Certifying regularity}\label{sec:certify}

\subsection{Necessary conditions on $A^!$}
If $A$ is Koszul AS-regular, then $A^!$ is Frobenius with $H_{A^!}=(1+t)^4$. Every candidate satisfies both conditions at its generic point.

\subsection{Quadratic Gr\"obner bases}
We say that $A$ is \emph{QGB} if $A^!$ or its opposite has a quadratic Gr\"obner basis for one of the $4!$ orders of the variables (a degree-$3$ check by the diamond lemma \cite{Bergman78}), then $A^!$, and hence $A$, is Koszul \cite{Priddy70}. So $A$ is regular by Theorem~\ref{thm:smith}.

\subsection{Degenerations and propagation}
\begin{theorem}[Theorem~\ref{thm:propagation}]\label{thm:propagation-body}
Let $\kk$ be any field of characteristic $0$, and let $Y\subseteq\Gr(6,V\otimes V)$ be an irreducible locally closed subset with $H_{A_y^!}=(1+t)^4$ at the generic point. Let $p$ be a point of the closure $\overline{Y}$ of $Y$ in $\Gr(6,V\otimes V)$ with $H_{A_p^!}=(1+t)^4$ at which $A_p$ is Koszul. Then $A_y$ is Koszul, with $H_{A_y}=(1-t)^{-4}$, at the generic point of $Y$, and hence at every point outside a countable union of proper closed subsets.
\end{theorem}
\begin{proof}
Replace $Y$ by its closure in $\Gr(6,V\otimes V)$, with the reduced structure. Every point of the Grassmannian is a $6$-dimensional relation space, so the tautological subbundle restricts to a rank-$6$ subbundle $R\subseteq V^{\otimes2}\otimes\mathcal O_Y$, and the generic point is unchanged. Put $W_0=\mathcal O_Y$, $W_1=V\otimes\mathcal O_Y$ and, for $i\ge2$,
\[
W_i=\bigcap_{a+b=i-2}V^{\otimes a}\otimes R\otimes V^{\otimes b}\subseteq V^{\otimes i}\otimes\mathcal O_Y,
\]
the kernel of the bundle map $V^{\otimes i}\otimes\mathcal O_Y\to\bigoplus_{a+b=i-2}\bigl(V^{\otimes i}\otimes\mathcal O_Y\bigr)/\bigl(V^{\otimes a}\otimes R\otimes V^{\otimes b}\bigr)$. The targets are vector bundles because $R$ is a subbundle. The kernel of this map on the fibre at $y$ is $(A^!_y)_i^*$, so its dimension is upper semicontinuous. By hypothesis it equals $\binom4i$ at $p$ and at the generic point for $0\le i\le5$, where $\binom45=0$. The value at the generic point is the minimum over $Y$, so for each of these six values of $i$ the dimension is constant on an open neighbourhood of $p$. Let $U$ be the intersection of these six neighbourhoods. On $U$ each of the six maps has constant rank. Since $Y$ is reduced, on $U$ its kernel $W_i$ is a subbundle whose formation commutes with base change, so the fibre of $W_i$ at $y\in U$ is $(A^!_y)_i^*$. These are vector bundles of ranks $1,4,6,4,1$ for $0\le i\le4$, and $W_5=0$ on $U$. For $i>5$, $W_i\subseteq W_5\otimes V^{\otimes(i-5)}$, so $W_i=0$ on $U$ as well.

We construct by induction on $d$ open neighbourhoods $U\supseteq U_0\supseteq U_1\supseteq\cdots$ of $p$ such that on $U_d$ the sheaf $A_d$ is locally free of rank $\binom{d+3}{3}$ and the Koszul complex $K_i(d)=A_{d-i}\otimes W_i$ is exact in internal degree $d$. For $d=0,1$ take $U_0=U_1=U$, since $A_0=\kk$ and $A_1=V$. Suppose $U_{d-1}$ has been constructed. Then on $U_{d-1}$ the sheaves $K_1(d),\dots,K_4(d)$ are vector bundles. For the complex
\[
K_4(d)\xrightarrow{d_4}K_3(d)\xrightarrow{d_3}K_2(d)\xrightarrow{d_2}K_1(d)
\]
of vector bundles the ranks of the $d_i$ are lower semicontinuous, so its homology at $K_4(d)$, $K_3(d)$ and $K_2(d)$ is upper semicontinuous. It vanishes at $p$, hence on an open neighbourhood $U_d\subseteq U_{d-1}$ of $p$. On $U_d$
\[
\rk d_4=\rk K_4(d),\qquad \rk d_3=\rk K_3(d)-\rk d_4,\qquad \rk d_2=\rk K_2(d)-\rk d_3
\]
are constant. Since $Y$ is reduced, the image of $d_2$ is then a subbundle. For every quadratic algebra the sequence $K_2(d)\to K_1(d)\to A_d\to0$ is exact, so $A_d$ is locally free of rank $\sum_{i=1}^4(-1)^{i+1}\rk K_i(d)$. By the induction hypothesis $\rk K_i(d)=\binom4i\binom{d-i+3}{3}$, and this alternating sum is $\binom{d+3}{3}$, the coefficient of $t^d$ in $(1-t)^{-4}=1/(1-4t+6t^2-4t^3+t^4)$. Finally $K_1(d)\to K_0(d)=A_d$ is surjective, so the Koszul complex is exact in internal degree $d$.

Each $U_d$ is a nonempty open subset of the irreducible $Y$, so it contains the generic point. Hence $A_y$ is Koszul with $H_{A_y}=(1-t)^{-4}$ at the generic point, and at every $y\in\bigcap_dU_d$. No single neighbourhood of $p$ on which all these hold is claimed (Remark~\ref{rem:not-open}).
\end{proof}

\begin{remark}\label{rem:not-open}
The proof does not show that the Koszul locus is open: that would need a bound on the internal degrees in which Koszulity can fail, given the Hilbert series of $A$ and of $A^!$ and the Frobenius property. We do not know such a bound. For the certificates actually used, openness holds for direct reasons (Proposition~\ref{prop:cert-open}). \draft{In dimension three, finiteness follows from the classification \cite{ATV90}: the regular algebras are those with nondegenerate point scheme data, which is a finite set of conditions. In dimension four it would follow in the same way from a complete classification, so the strata of $\mathcal E$ and $\mathcal U$ are what remains.}
\end{remark}

\begin{corollary}\label{cor:prop}
\begin{enumerate}[label=(\alph*)]
\item Suppose the generic member of a candidate component $Y'$ is Koszul, and $Y'$ lies in the closure of a candidate component $Z$, up to $\GL_4$ and twists. Then the generic member of $Z$ is Koszul and AS-regular.
\item Let $\lambda$ be a one-parameter subgroup of the diagonal torus, and let $p=\lim_{t\to0}\lambda(t)\cdot R$ in $\Gr(6,16)$ for $R$ the generic relation space of $Y$. If $H_{A_p^!}=(1+t)^4$ and $A_p$ is QGB, then the generic member of $Y$ is Koszul and AS-regular.
\end{enumerate}
\end{corollary}
\begin{proof}
In both cases apply Theorem~\ref{thm:propagation-body}, together with Theorem~\ref{thm:smith} and the Frobenius check of the candidates.
\begin{enumerate}[label=(\alph*)]
\item Apply it to the family $\GL_4\cdot Z'$, for $Z'$ the relevant twist of $Z$, with $p$ a general point of $Y'$, which lies in its closure. Koszulity is invariant under isomorphism and twisting.
\item Let $K=\kk(Y)$, and let $R\subset V_K\otimes V_K$ be the generic relation space. If $\lambda$ fixes $R$, then $p=R$ and there is nothing to prove. Otherwise, since the Grassmannian is proper, $t\mapsto\lambda(t)\cdot R$ extends to a morphism $\mathbb A^1_K\to\Gr(6,V_K\otimes V_K)$ with value $p$ at $t=0$. Let $C$ be the closure of the orbit $\{\lambda(t)\cdot R\}$, a reduced irreducible curve over $K$ containing $p$. Apply the theorem over $K$: the generic member of $C$, namely $\lambda(t)\cdot R$ over $K(t)$, is Koszul. Since $\lambda(t)\in\GL(V)$, the algebra of $\lambda(t)\cdot R$ is isomorphic to $A_R\otimes_KK(t)$, and Koszulity is invariant under field extension. So $A_R$, the generic member of $Y$, is Koszul. (The pipeline computes the limit $p$ over the function field $\kk(Y)$: it degenerates the generic point, not a closed member.)\qedhere
\end{enumerate}
\end{proof}

\subsection{Ore extensions}
Let $D=4$, fix a generator $x_i$, and let $V'$ be spanned by the other generators. At the generic point, for $A$ and for $A^{\mathrm{op}}$, we test:
\begin{enumerate}
\item $R$ has no $x_i^2$ term;
\item the projection of $R$ onto $x_i\otimes V'$ has rank $D-1$;
\item the projection onto $V'\otimes x_i$ has rank $D-1$, with the same kernel $R'=R\cap(V'\otimes V')$, of dimension $6-(D-1)=3$; so the other relations have the form $x_iv-\sigma(v)x_i-\delta(v)$ with $\sigma$ invertible;
\item $(\sigma\otimes\sigma)(R')=R'$;
\item $(\delta\otimes1+\sigma\otimes\delta)(R')\subseteq R'V'+V'R'$;
\item $B'=T(V')/(R')$ is AS-regular of dimension $3$, certified recursively: in dimension $2$ by Zhang's criterion (an invertible matrix), in dimension $3$ by the theorem of Artin--Tate--Van den Bergh that a standard algebra is regular if and only if it is nondegenerate \cite[Thm.~1]{ATV90}, with nondegeneracy tested by the rank criterion of \cite[Lemma~4.4]{ATV90}, and otherwise by a QGB of $B'^!$ or of a torus degeneration, or again by an Ore structure.
\end{enumerate}
Then $A=B'[x_i;\sigma,\delta]$ is an Ore extension of an AS-regular algebra, hence AS-regular.

In dimension $3$ the pipeline checks two things. First, $B'$ is \emph{standard}: $B'^!$ is Frobenius with Hilbert series $(1+t)^3$, so the relations of $B'$ come from a twisted superpotential. Second, $B'$ is \emph{nondegenerate}: write the relations multilinearly as $\sum c_{ik}a_ib_k=M_1(a)b=M_2(b)a$; then the $2\times2$ minors of $M_1(a)$ have no common zero in $\mathbb P^2$, and neither do those of $M_2(b)$. This is checked by a Gr\"obner basis of the homogeneous ideal of these minors in $\kk[a_1,a_2,a_3]$, and similarly for $M_2(b)$: the ideal has Krull dimension $0$, so its only affine zero is the origin, equivalently it contains a power of the irrelevant ideal $(a_1,a_2,a_3)$, and its projective zero locus is empty. So $\rk M_1(a)\ge2$ and $\rk M_2(b)\ge2$ at every point.

Conditions (1)--(3) are rank conditions. On the dense open subset where they hold, $\sigma$ and $\delta$ are given by rational functions of the parameters. Conditions (4) and (5) are verified as identities over the function field, so they hold on the dense open subset where the rank conditions hold and $\sigma$, $\delta$ are defined. Condition (6) is an open condition. This is what Proposition~\ref{prop:cert-open} uses.

\begin{proposition}\label{prop:cert-open}
Let $Y$ be a candidate component.
\begin{enumerate}[label=(\alph*)]
\item If $Y$ is QGB-certified, the members of $Y$ that are QGB, hence regular, contain a dense open subset.
\item If $Y$ is Ore-certified, the members of $Y$ that are Ore extensions of regular algebras, hence regular, contain a dense open subset, and these members are noetherian domains.
\end{enumerate}
\end{proposition}
\begin{proof}
\begin{enumerate}[label=(\alph*)]
\item Take the reduced Gr\"obner basis of the generic member, computed over the function field. Its coefficients are rational functions. Where their denominators and the leading coefficients do not vanish, it specializes to a set of quadratic elements with the same leading words, whose degree-$3$ overlaps resolve identically. By the diamond lemma this is a quadratic Gr\"obner basis.
\item The Ore conditions (1)--(3) on $R$ are rank conditions, and (4), (5) are identities between rational functions, so all of them hold on a dense open subset of $Y$. The base $B'$ is certified by an open condition, either ATV nondegeneracy or invertibility of Zhang's matrix. A quadratic AS-regular algebra of dimension $\le3$ is a noetherian domain \cite{ATV91}, and Ore extensions of noetherian domains are noetherian domains.\qedhere
\end{enumerate}
\end{proof}

\begin{remark}\label{rem:qgb-domain}
For QGB-certified components we do not claim the domain property in general. A Gr\"obner degeneration lands in a monomial algebra, which has zero divisors, and the leading words of a quadratic Gr\"obner basis do not by themselves show that $A$ is a domain: $\kk\langle x,y\rangle/(yx)$ has the single leading word $yx$. When a weight filtration has initial relations $x_jx_i-q_{ij}x_ix_j$ with all $q_{ij}\ne0$ and the same Hilbert series, Lemma~\ref{lem:filtration} shows that $A$ is a noetherian domain. As evidence for the domain property, we searched the closures of all QGB families, modulo two primes, for zero divisors of the form $u\otimes v\in R$ with $u,v\in V$, at the points where the Gr\"obner basis persists. None were found. This tests only zero divisors of degree one; at the points of these closures outside the QGB locus where such zero divisors were found, $\dim A_4=37$, so those points are not AS-regular. For the algebras used in Section~\ref{sec:nakayama} we give actual domain proofs (Corollary~\ref{cor:2power-min}). In fact, $36$ of the $37$ QGB maximal families degenerate at the generic point to a skew polynomial ring, so their general members are noetherian domains (Section~\ref{sec:domains}).
\end{remark}

\subsection{Filtrations and domains}\label{sec:domains}
\begin{lemma}\label{lem:filtration}
Let $A=T(V)/(R)$ be quadratic, let $w\in\mathbb N^4$ be weights on a basis of $V$, and let $B=T(V)/(\operatorname{in}_wR)$, where $\operatorname{in}_wR$ is the span of the parts of top weight of the elements of $R$. If $H_B=H_A$ and $B$ is a noetherian domain, then $A$ is a noetherian domain.
\end{lemma}
\begin{proof}
Let $F_nA$ be the span of the images of the monomials of weight at most $n$. This is an exhaustive $\mathbb N$-filtration compatible with the grading, and $\operatorname{gr}A$ is generated by the images of the basis of $V$. If $r\in R$, its top-weight part vanishes in $\operatorname{gr}A$, so $\operatorname{gr}A$ is a quotient of $B$. In each degree $d$ the filtration on $A_d$ is finite, so $\dim(\operatorname{gr}A)_d=\dim A_d=\dim B_d$, and $\operatorname{gr}A=B$. If $\operatorname{gr}A$ is a domain, so is $A$, by comparing leading terms; if $\operatorname{gr}A$ is noetherian, so is $A$ \cite[1.6.6, 1.6.9]{MR87}.
\end{proof}
Since $R$ is quadratic, the lowest-weight parts for $w$ are the top-weight parts for $(m,\dots,m)-w$ with $m=\max_iw_i$, so the lemma also applies to lowest-weight degenerations. Zhang twists of noetherian domains are noetherian domains \cite{Zhang96}.

\paragraph{Domain certificates for the maximal families.} At the generic point of each maximal family, over its field $F_t$, we look for weights $w\in[0,3]^4$ for which $\operatorname{in}_wR$ is the relation space of a skew polynomial ring with all $q_{ij}\ne0$, or of an Ore extension $B'[x_i;\sigma,\delta]$ of a certified regular algebra $B'$ of dimension $3$; the latter is a noetherian domain \cite[Thm.~8.1]{ATV90}, \cite[Thm.~3.9]{ATV91}. The degeneration is valid on the dense open subset where the pivots of the echelon form over $F_t$ do not vanish, so Lemma~\ref{lem:filtration} shows that the general member is a noetherian domain. This succeeds for \NumMaximalDomain{} of the \NumMaximal{} maximal families:
\begin{itemize}
\item $62$ families are themselves Ore extensions ($w=0$). They include all QGB families except $F_{23}$, and \NumMaximalSkewPoly{} of them, among them $36$ of the $37$ QGB families, have a skew polynomial ring as associated graded algebra for some weights;
\item $9$ families have an Ore degeneration for some $w\ne0$;
\item $9$ families ($F_{73}$--$F_{80}$ and $F_{85}$) have one after the change of basis of their normal-element certificate (Section~\ref{sec:NE}).
\end{itemize}
No domain certificate was found for $F_{23}$, $F_{33}$, $F_{34}$, $F_{35}$, $F_{53}$, $F_{54}$, $F_{55}$, $F_{71}$, $F_{72}$, $F_{83}$ and $F_{86}$.

\subsection{Normal elements}\label{sec:NE}
The NE (normal element) certificate verifies the following.
\begin{enumerate}
\item At the generic point, $A^!$ is Frobenius with $H_{A^!}=(1+t)^4$.
\item At one point $p$ of the family, with exact coordinates in the field of the stratum, there is $z\in V$ normal in $A_p$, that is, $zV=Vz$ in $(A_p)_2$. It is found from the $5\times5$ minors of the matrix of the vectors $\pi(x_jz)$ and $\pi(zx_i)$, where $\pi\colon V\otimes V\to(V\otimes V)/R_p$, and normality is then checked directly. Also $\pi(Vz)$ has dimension $4$.
\item In a basis $y_1,y_2,y_3,y_4=z$, the lowest-weight parts of $R_p$ for the weights $(0,0,0,1)$ are $R_B+\{zy_a-\tau(y_a)z\}$, and they pass the Ore test of Section~\ref{sec:certify}: $B=T(\langle y_1,y_2,y_3\rangle)/(R_B)$ is regular of dimension $3$ by the ATV criterion, and $\tau$ is an automorphism of $B$.
\end{enumerate}
Then the degeneration is $B[z;\tau]$, which is AS-regular with $H^!=(1+t)^4$. It is Koszul: $B$ is Koszul, since a regular algebra of dimension $3$ generated in degree one with quadratic relations has a linear minimal resolution \cite{ATV90}; and $B[z;\tau]$ is the Zhang twist of $B^{\tau^{-1}}\otimes \kk[z]$ by the automorphism $\tau\otimes1$, while tensor products and Zhang twists preserve Koszulity. It is the limit at $t=0$ of $\lambda(t)\cdot R_p$ for the one-parameter subgroup $\lambda(t)=\mathrm{diag}(1,1,1,t)$ in the basis $y$, so $A_p$ is Koszul by Theorem~\ref{thm:propagation-body}, applied as in Corollary~\ref{cor:prop}(b); the hypotheses of that theorem at $A_p$ hold by the following lemma.

\begin{lemma}\label{lem:witness-hilb}
Let $p$ be a point of a candidate family $Y$ such that $H_{A^!}=(1+t)^4$ at the generic point of $Y$. Let $\lambda$ be a one-parameter subgroup of $\GL(V)$ such that the limit $B$ of $\lambda(t)\cdot R_p$ at $t=0$ has $H_{B^!}=(1+t)^4$. Then $H_{A_p^!}=(1+t)^4$. If moreover $A_p$ is Koszul, then $H_{A_p}=(1-t)^{-4}=H_B$.
\end{lemma}
\begin{proof}
For $0\le i\le5$, $\dim A^!_i$ is upper semicontinuous on $\Gr(6,16)$, being the dimension of the kernel of a linear map depending algebraically on $R$. On $Y$ its generic value is its minimum, so $\dim(A_p^!)_i\ge\binom4i$. The algebras given by $\lambda(t)\cdot R_p$ for $t\ne0$ are isomorphic to $A_p$, and $B$ is their limit, so $\dim(A_p^!)_i\le\dim B^!_i=\binom4i$, where $\binom45=0$. Hence $\dim(A_p^!)_i=\binom4i$ for $i\le5$, and $(A_p^!)_i=0$ for $i\ge5$, since $A_p^!$ is generated in degree one. If $A_p$ is Koszul, then $H_{A_p}(t)H_{A_p^!}(-t)=1$.
\end{proof}
So no separate computation at $p$ is needed beyond the certificate for $B$; the equality $H_{A_p}=H_B$ required by Lemma~\ref{lem:filtration} also follows. By Theorem~\ref{thm:propagation-body} again the generic member is Koszul, and it is AS-regular by Theorem~\ref{thm:smith} and~(1). Regularity of $z$ is not used, and neither is the domain property. In addition, $B[z;\tau]$ is a noetherian domain, since $B$ is \cite[Thm.~8.1]{ATV90}, \cite[Thm.~3.9]{ATV91}, so $A_p$ is a noetherian domain by Lemma~\ref{lem:filtration}. For example, for $F_{77}$ (\texttt{st108\_2211\_2}) at $p=(10,49,28,46,41,44)$ one finds $z=-\tfrac{1221}{34}x_3-33x_4$. The code is \texttt{classify/stageNE\_tail.m}, and \texttt{classify/stageNE\_pt\_tail.m} at a given point; the logs at the witness points of Section~\ref{sec:nakayama} are \texttt{twist2/domain/*.wit3.log} in \cite{repo}.

\subsection{Ore degenerations}\label{sec:DOM}
The DOM (degeneration to an Ore extension) certificate verifies, at an exact point $p$ of the family, that for some weights $\lambda\in[0,3]^4$ the initial relation space $\operatorname{in}_\lambda R_p$ defines an Ore extension $B=B'[x_i;\sigma,\delta]$ of an algebra $B'$ that is AS-regular of dimension $3$ by the ATV criterion (Section~\ref{sec:certify}). Then $B$ is AS-regular of global dimension four. It is Koszul with $H_{B^!}=(1+t)^4$: $B'$ is a noetherian domain \cite[Thm.~8.1]{ATV90}, \cite[Thm.~3.9]{ATV91}, hence so is the Ore extension $B$, which is generated by four elements of degree one, so its minimal resolution of $\kk$ is linear by \cite[Prop.~1.4(c)]{LPWZ07}. (In the three cases below $\delta=0$, and the Zhang-twist argument of Section~\ref{sec:NE} applies as well.) It is a degeneration of $A_p$ along the one-parameter subgroup with weights $\lambda$, so $A_p$ is Koszul by Theorem~\ref{thm:propagation-body} and Lemma~\ref{lem:witness-hilb}, and the generic member is Koszul and AS-regular as for NE. By Lemma~\ref{lem:filtration}, the algebra $A_p$ is moreover a noetherian domain. This certifies the families \texttt{st120\_222\_6} (with $\lambda=(1,1,0,0)$, an Ore extension in $x_1$ with $\delta=0$), \texttt{st120\_222\_48} and \texttt{st117\_222\_28}. As an additional cross-check, not used in the argument, $H_{A_p}=H_B$ through degree $6$ modulo two primes. The code is \texttt{classify/stageDOM\_pt\_tail.m}.

\subsection{Skew Clifford algebras}\label{sec:QC}
The QC (skew Clifford) certificate verifies the following at one point $p$, in the given coordinates.
\begin{enumerate}
\item $R_p\subseteq\operatorname{span}\{x_ix_j+\mu_{ij}x_jx_i,\ x_i^2\}$. Then $A_p^!=P/(Q)$, where $P=\kk_\nu[u_1,\dots,u_4]$ is the skew polynomial ring with $\nu_{ij}=\mu_{ij}^{-1}$ and $Q$ is the image of $R_p^\perp$, spanned by four quadrics.
\item $Q$ is spanned by a normalizing sequence of quadrics: the $P$-normal part of $Q$ has dimension $3$, and the remaining quadric is normal modulo the first three, a check in degree $3$.
\item $H_{A_p^!}=(1+t)^4$, which forces the normalizing sequence to be regular.
\end{enumerate}
If $C$ is a quadratic Koszul algebra and $q\in C_2$ is regular and normal, then $C/(q)$ is Koszul \cite[Thm.~1.2]{ST01}. Applying this four times along the normalizing sequence shows that $A_p^!$, and hence $A_p$, is Koszul. (In the commutative case this is the classical fact that a complete intersection of quadrics is Koszul, which follows from the Koszul resolution; see e.g.\ \cite{Fro99}.) The generic member is then regular as for NE. This is the graded skew Clifford construction of \cite{CV10}. For example, $F_{53}$ (\texttt{st087\_21111\_1}) is certified this way. The code is \texttt{classify/stageQC\_tail.m}, with logs in \cite{repo}.

\subsection{The Koszul complex}\label{sec:koszul-cert}
For five maximal families none of the certificates above applies, but Koszulity can be checked directly; we call this the KM (Koszul complex) certificate. Let $K$ be the number field of the stratum, and let the generic point of the family be defined over $K(t_1,\dots,t_m)$. We obtain a point $p$ of the family by specializing $t_1,\dots,t_m$ to random integers at which no denominator of the generic relations vanishes. So $p$ is a $K$-point in characteristic $0$, and all computations at $p$ are exact over $K$. At this point we compute finite Gr\"obner bases of the modules in the Koszul complex $K_p=A_p\otimes(A_p^!)^*$ and verify that $K_p$ is exact in all internal degrees. We also verify $\dim R_p=6$ and $\dim(A^!_p)_i=\binom4i$ for $i\le4$. The vanishing of $(A^!_p)_5$, and hence $H_{A_p^!}=(1+t)^4$, follows from the injectivity of $d_4$, which is part of the exactness check: a nonzero $w\in(A^!_p)_5^*\subseteq V\otimes(A^!_p)_4^*$ would give a nonzero element $d_5(1\otimes w)$ of $\ker d_4$. Then $A_p$ is Koszul, and Theorem~\ref{thm:propagation-body} shows that the generic member of the family is Koszul with $H_A=(1-t)^{-4}$. Together with Theorem~\ref{thm:smith} and the Frobenius check of the candidates, it is AS-regular.

\subsection{A test for non-regularity}\label{sec:GL}
Huang, Nguyen, Vashaw, Veerapen and Wang characterize the Koszul AS-regular superpotential algebras by the non-vanishing of a bi-Galois object \cite{HNVVW}. Let $f\in V^{\otimes4}$ be a twisted superpotential that is \emph{nondegenerate}: if $\nu\in V^*$ and $(\nu\otimes\nu_2\otimes\nu_3\otimes\nu_4)(f)=0$ for all $\nu_2,\nu_3,\nu_4\in V^*$, then $\nu=0$. This is a rank condition on $f$, checked for each object tested. Let $A(f,2)=T(V)/(\partial^2(kf))$ be its superpotential algebra; for a candidate with superpotential $\omega$ this is $A$. Let $e$ be the superpotential of $\kk[x_1,\dots,x_4]$. To $e$ and $f$ they attach a finitely presented algebra $\GL_4(e,f)$, with generators $a_{ij}$, $b_{ij}$ ($1\le i,j\le4$), $D$ and $D^{-1}$, and the relations \cite[(2.5)]{HNVVW}, and they prove \cite[Thm.~3.3.5]{HNVVW} that
\[
A(f,2)\text{ is Koszul AS-regular}\iff\GL_4(e,f)\ne0.
\]
Their definition of AS-regularity does not require finite Gelfand--Kirillov dimension. This only strengthens the negative direction: if $\GL_4(e,f)=0$, then $A$ is not Koszul AS-regular in our sense either. So a noncommutative Gr\"obner basis of the relations of $\GL_4(e,f)$ that contains $1$ proves that $A$ is not regular. The computation is rigorous over the field of definition of $f$, a number field or the function field of the generic point; over $\mathbb F_p$ it proves only that the reduction is not regular. In practice the computation ends quickly when $\GL_4(e,f)=0$ and does not end otherwise \cite[\S4.2]{HNVVW}, so it can rule candidates out but cannot certify them.

\subsection{Outcome}
Of the \NumMaximal{} maximal families, \NumMaximalCert{} are certified (Section~\ref{sec:results}). Of the $346$ non-maximal families, $337$ are certified, by an Ore extension ($149$), a QGB ($141$), a normal element ($44$) or an Ore degeneration ($3$), and $9$ are not. The \NumMaximalUncert{} uncertified maximal families are $F_{71}$ and $F_{72}$.
\begin{itemize}
\item For $F_{71}$ and $F_{72}$, the Koszul complex test of Section~\ref{sec:koszul-cert} was repeated up to degree $17$, for $A^{op}$, and after $36$ changes of basis, and no finite Gr\"obner basis was found. Each of their Zhang twists by an automorphism $g$ with $g^4=1$ fails every certificate of this section. No certified family lies in their closures, so Corollary~\ref{cor:prop}(a) does not apply. They are neither twisted tensor products of two algebras of dimension $2$ nor double Ore extensions \cite{ZZ08}: the $2$-dimensional subspaces $Y\subseteq V$ with $R\cap(Y\otimes Y)\ne0$ form a finite set, and each fails the necessary condition that $(V/Y)\otimes Y$ lie in the image of $R$, and the same on the right (exact over $\Q(\zeta_8)$ at two points).
\end{itemize}
The test of Section~\ref{sec:GL} was run modulo a prime $p\approx10^4$ at an exact point of each family below, after checking that $f$ is nondegenerate and that $\partial^2(kf)=R_p$. It never produced $1$ up to degree $6$, for $F_{71}$, $F_{72}$, $F_{91}$, \texttt{st120\_222\_6} and the nine uncertified non-maximal families, with Gr\"obner bases of $19092$ to $50012$ elements and between $4$ minutes and $5.2$ hours per family; the field, cutoff, size and time of each run are in the manifest of \cite{repo}. As controls, the Gr\"obner basis contains $1$ at degree $4$ for the two non-regular examples of \cite[\S4.2]{HNVVW} in dimension $3$, and at degree $5$ and $6$ for the Fermat quartic and a generic symmetric quartic; it keeps growing for the polynomial ring, a skew polynomial ring and the QGB family $F_{81}$. Since a non-regular control needed degree $6$, runs to degree $6$ are weak evidence only.

\section{Deformations and maximality}\label{sec:maximal}

\begin{definition}\label{def:D3}
Let $\mathcal{D}_3\subset\Gr(6,16)$ be the locus of $R$ with $\dim(R\otimes V\cap V\otimes R)\ge4$, equivalently $\dim A_3\ge20$. Its scheme structure is given by the ideal of $45\times45$ minors of the $48\times64$ matrix $S_3$ whose rows $r_i\otimes x_c$ and $x_a\otimes r_i$ span $I_3=R\otimes V+V\otimes R$, for six relations $r_1,\dots,r_6$ spanning $R$ and depending algebraically on $R$ near a given point (a \emph{local basis} of $R$). This is a Fitting ideal, so it does not depend on the choice of local basis.
\end{definition}

Every $R$ with $H_{A}=(1-t)^{-4}$ lies in $\mathcal{D}_3$ with equality. Let $R_q\in\mathcal D_3$ with $\dim A_3=20$, that is, $\rk S_3=44$. Linearizing the minors shows that the Zariski tangent space $T_{R_q}\mathcal D_3$ is the space $Z_q$ of $\varphi\in\operatorname{Hom}(R_q,V\otimes V/R_q)$ such that, for every syzygy $\sum\sigma_{ic}\,r_i\otimes x_c+\sum\sigma'_{ia}\,x_a\otimes r_i=0$ among the rows of $S_3$, the element $\sum\sigma_{ic}\,\varphi(r_i)\otimes x_c+\sum\sigma'_{ia}\,x_a\otimes\varphi(r_i)$ lies in $I_3$. This is exactly the space the pipeline computes (\texttt{classify/stageKS\_tail.m}): it imposes these conditions on lifts $\varphi\in\operatorname{Hom}(R_q,V\otimes V)$ and quotients by $\operatorname{Hom}(R_q,R_q)$, which does not change them. (It is also the degree-zero part of the Koszul $\HH^2$ cocycles, but that is not needed here.)

\begin{proposition}\label{prop:KS}
Let $P$ be a smooth irreducible variety and $P\to F$, $\tau\mapsto R_\tau$, a dominant parametrization of an irreducible family $F\subseteq\mathcal D_3$. Let $\tau\in P$ be a point at which the parametrization is defined, and let $q=R_\tau$ with $\dim A_3(q)=20$. If
\[
\dim\bigl(\mathfrak{gl}(V)\cdot q+\operatorname{im}KS_{\tau}\bigr)=\dim Z_q,
\]
where $KS_\tau$ is the differential of the parametrization at $\tau$, then $q$ is a smooth point of $\mathcal D_3$, and $\overline{\GL_4\cdot F}$ is the unique irreducible component of $\mathcal D_3$ through $q$.
\end{proposition}
\begin{proof}
Let $\Psi\colon\GL_4\times P\to\mathcal D_3$, $(g,\tau')\mapsto g\cdot R_{\tau'}$. The image of $d\Psi$ at $(1,\tau)$ is $\mathfrak{gl}(V)\cdot q+\operatorname{im}KS_\tau$. Since $\GL_4\times P$ is smooth, the rank of $d\Psi$ at $(1,\tau)$ is at most its generic rank: the Jacobian minors that vanish identically still vanish there. In characteristic zero the generic rank equals $\dim\overline{\GL_4\cdot F}$, by generic smoothness, whatever the fibres of $\Psi$. Hence
\[
\dim T_q\mathcal D_3=\dim Z_q=\rk d\Psi_{(1,\tau)}\le\dim\overline{\GL_4\cdot F}\le\dim_q\mathcal D_3\le\dim T_q\mathcal D_3,
\]
so equality holds throughout. Thus $q$ is a smooth point of $\mathcal D_3$. It lies on a unique component, of dimension $\dim\overline{\GL_4\cdot F}$, and that component contains, hence equals, $\overline{\GL_4\cdot F}$.
\end{proof}

In every case we use, $P$ is an open subset of affine space over the number field $K$ of the stratum: the generic point is defined over a purely transcendental extension $K(t_1,\dots,t_n)$, possibly written as a tower of rational function fields, and the parametrization is given by rational functions. When the proposition is applied at a specialized point, the pipeline checks that no denominator vanishes at $\tau$ and that the six specialized relations stay independent. So $\tau$ is a smooth point of $P$ at which the parametrization is defined.

If the computed Kodaira--Spencer vectors omit some parameter directions, the computed rank is that of a subfamily $F'\subseteq F$. The chain of inequalities then reads $\dim T_q\mathcal D_3=\rk d\Psi'\le\dim\overline{\GL_4\cdot F'}\le\dim\overline{\GL_4\cdot F}\le\dim_q\mathcal D_3\le\dim T_q\mathcal D_3$, so the conclusion is unaffected. A missed direction can only make the test fail, giving a false ``not a component'', never a false ``component''. Moreover $\mathfrak{gl}(V)\cdot q+\operatorname{im}KS_\tau\subseteq Z_q$ always, since $F\subseteq\mathcal D_3$; the pipeline checks this inclusion, and it never failed.

\begin{corollary}\label{cor:KS-W}
Suppose that $C=\overline{\GL_4\cdot F}$ is an irreducible component of $\mathcal D_3$, as in Proposition~\ref{prop:KS}. Let $W\subseteq\mathcal D_3$ be any subset, with the induced topology, such that $W\cap\GL_4\cdot F$ is dense in $\GL_4\cdot F$. Then $W\cap C$ is an irreducible component of $W$, and $W\cap\GL_4\cdot F$ is dense in it.
\end{corollary}
\begin{proof}
The space $\mathcal D_3$ is noetherian, hence so is $W$, and the irreducible components of $W$ are its maximal irreducible closed subsets. The set $W\cap C$ is closed in $W$. It contains $W\cap\GL_4\cdot F$, which is dense in $C$, so it is dense in the irreducible space $C$, hence irreducible. If $Z\supseteq W\cap C$ is an irreducible closed subset of $W$, then the closure of $Z$ in $\mathcal D_3$ is irreducible and contains $C$, so it equals $C$ because $C$ is a component. Hence $Z\subseteq W\cap C$, and $W\cap C$ is maximal. Finally $W\cap\GL_4\cdot F$ is dense in $C$, hence in $W\cap C$.
\end{proof}

Smoothness at $q$ is a statement about $\mathcal D_3$; it does not pass to $W$ unless $W$ is open in $\mathcal D_3$ near $q$. We apply the corollary to two loci.
\begin{itemize}
\item The locus where $\dim A_d=\binom{d+3}{3}$ for $d\le8$. Since $\dim A_d$ is upper semicontinuous, this locus is locally closed. It contains the generic point of every maximal family: for $84$ families, including the uncertified $F_{71}$ and $F_{72}$, by the exact computation of stage~C through degree $8$ at the generic point, and for the seven certified families for which stage~C stopped before degree $8$ (Section~\ref{sec:maxfam}), by their regularity certificates. So its intersection with each maximal family contains a dense open subset, and the corollary applies.
\item The regular locus, for the \NumMaximalCert{} certified maximal families. By Theorem~\ref{thm:propagation-body} the regular members of such a family include all points outside a countable union of proper closed subsets, and since $\kk$ is uncountable this set is Zariski dense. So the corollary applies. For the $63$ families certified by a QGB ($37$) or an Ore extension ($26$) the regular members even contain a dense open subset, by Proposition~\ref{prop:cert-open}. For the other $26$, certified by a normal element ($15$), the Koszul complex at a point ($4$), a known algebra ($4$) or a skew Clifford structure ($3$), we claim only density.
\end{itemize}
For the uncertified $F_{71}$ and $F_{72}$ only the first locus is covered.

\begin{remark}[Maximal families and the moduli stack]\label{rem:stack}
\draft{In \cite[\S2.3]{BILN} the moduli stack is $\mathcal A_4=[X_4/G]$, where $X_4$ parametrizes, by structure constants, graded Frobenius algebras with Hilbert series $(1+t)^4$, and $G$ is the group of graded automorphisms of the underlying graded vector space. The Koszul property is not imposed, and Zhang twists are not identified. The points of interest are the Koszul duals $A^!$: on the locus of quadratic algebras generated in degree one we have $A^!=T(V^*)/(R^\perp)$, and $G$ acts through $\GL(V)=\GL_4$, so $R\mapsto R^\perp$ identifies the Koszul points of $\mathcal A_4$ with the relation spaces of Koszul AS-regular algebras. Let $\mathcal R\subseteq\Gr(6,16)$ be the locus of these relation spaces. We do not know that $\mathcal R$ is constructible (Remark~\ref{rem:not-open}), so we speak of the irreducible components of its Zariski closure $\overline{\mathcal R}$. Since $\GL_4$ is connected, each of them is $\GL_4$-stable. If $F$ is a maximal family whose generic member is regular, then by Corollary~\ref{cor:KS-W}, with $W=\mathcal R$, the closure of $\GL_4\cdot F$ is an irreducible component of $\overline{\mathcal R}$, so $F$ gives an irreducible component of the closure of the Koszul locus of $\mathcal A_4$. Conversely, a component of $\overline{\mathcal R}$ whose generic point is a domain with eigenvalue tuple in a completed stratum comes in this way from a maximal family, by Theorems~\ref{thm:main} and~\ref{thm:families}. Galois-conjugate families give different components over $\kk$, and, as in \cite{BILN}, so do twists. We do not need to know whether the Koszul locus is open in $X_4$.}
\end{remark}

\subsection{Obstructed families}
\draft{We use the following terms. Let $\Lambda$ be a local $\kk$-algebra with residue field $\kk$, such as $\kk[t]/(t^n)$. A \emph{$\Lambda$-point} of a subscheme $X\subseteq\Gr(6,16)$ \emph{through} $q$ is a morphism $\operatorname{Spec}\Lambda\to X$ sending the closed point to $q$. Concretely, it is given by a local basis $r_1(t),\dots,r_6(t)$ with entries in $\Lambda$, reducing to a basis of $R_q$ and satisfying the equations of $X$; replacing it by an invertible $\Lambda$-linear combination, a \emph{change of basis}, gives the same $\Lambda$-point. For $\Lambda=\kk[t]/(t^n)$ we also call it an \emph{arc}. If $r_i(t)\equiv r_i+t\,\varphi(r_i)$ modulo $t^2$, the class of $\varphi$ in $\operatorname{Hom}(R_q,V\otimes V/R_q)=T_q\Gr(6,16)$ is the \emph{tangent vector} of the arc; it lies in $T_qX$, and it does not depend on the local basis. A tangent vector of $X$ at $q$ is \emph{obstructed} if it is not the tangent vector of any $\kk[t]/(t^3)$-point of $X$ through $q$.}
\begin{proposition}\label{prop:obstructed}
Let $q\in\mathcal D_3$ with $\dim A_3(q)=20$, let $O=\GL_4\cdot q$, and suppose $\dim T_q\mathcal D_3=\dim O+1$. If some vector $v\in T_q\mathcal D_3\setminus T_qO$ is not the tangent vector of a $\kk[t]/(t^3)$-point of $\mathcal D_3$ through $q$, then $\overline O$ is the unique irreducible component of $\mathcal D_3$ through $q$, and $\mathcal D_3$ is nonreduced along $O$.
\end{proposition}
\begin{proof}
Choose a smooth locally closed $S\subseteq\Gr(6,16)$ through $q$ with $T_qS\oplus T_qO=T_q\Gr(6,16)$, and a smooth locally closed $\Sigma\subseteq\GL_4$ through $1$ with $T_1\Sigma\oplus\mathfrak{stab}(q)=\mathfrak{gl}_4$, so that $\dim\Sigma=\dim O$. The action map $a\colon\Sigma\times S\to\Gr(6,16)$ has bijective differential at $(1,q)$, so it is \'etale there. Since $\mathcal D_3$ is $\GL_4$-stable, $a^{-1}(\mathcal D_3)=\Sigma\times(S\cap\mathcal D_3)$ as schemes. Hence
\[
\widehat{\mathcal O}_{\mathcal D_3,q}\cong\widehat{\mathcal O}_{S\cap\mathcal D_3,q}[[u_1,\dots,u_m]],\qquad m=\dim O .
\]
In particular $\dim_q\mathcal D_3=\dim O+\dim_q(S\cap\mathcal D_3)$ and $T_q(S\cap\mathcal D_3)=T_qS\cap T_q\mathcal D_3$, which is $1$-dimensional. Moreover every $\kk[t]/(t^3)$-point of $\mathcal D_3$ through $q$ is, after translation by a $\kk[t]/(t^3)$-point of $\Sigma$, a $\kk[t]/(t^3)$-point of $S\cap\mathcal D_3$. Since $T_q(S\cap\mathcal D_3)$ is $1$-dimensional, $\widehat{\mathcal O}_{S\cap\mathcal D_3,q}$ has embedding dimension one, so it is a quotient $\kk[[t]]/I$ with $I\subseteq(t^2)$.

Suppose $I\subseteq(t^3)$. Then there is a $\kk[t]/(t^3)$-point $s(t)$ of $S\cap\mathcal D_3$ with tangent vector $w\neq0$, $w\in T_qS$. For $\xi\in\mathfrak{gl}_4$ the arc $\exp(t\xi)\cdot s(t)$ lies in $\mathcal D_3$ and has tangent vector $w+\xi\cdot q$. Up to rescaling $t$, these tangent vectors exhaust $T_q\mathcal D_3\setminus T_qO=(\kk^\times w)+T_qO$, contradicting the hypothesis. So $I\not\subseteq(t^3)$, hence $I=(t^2)$, and $\dim_q(S\cap\mathcal D_3)=0$. Thus $\dim_q\mathcal D_3=\dim O$. Every irreducible component of $\mathcal D_3$ through $q$ is $\GL_4$-stable, hence contains $O$, and has dimension at most $\dim O$; so it equals $\overline O$. Since $\dim T_q\mathcal D_3>\dim O$, the scheme $\mathcal D_3$ is not reduced at $q$, nor, by equivariance, anywhere along $O$.
\end{proof}

The same argument shows that if one vector of $T_q\mathcal D_3\setminus T_qO$ is obstructed, then all are: a $\kk[t]/(t^3)$-arc in $\mathcal D_3$ with tangent vector outside $T_qO$ comes, after such a translation, from an arc of $S\cap\mathcal D_3$ with nonzero tangent vector.

To test the hypothesis of Proposition~\ref{prop:obstructed} by linear algebra we use the following lemma.

\begin{lemma}\label{lem:incidence}
Let $\Lambda$ be a local Artinian $\kk$-algebra with residue field $\kk$, and let $q\in\mathcal D_3$ with $\rk S_3(q)=44$. Let $R_\Lambda\in\Gr(6,16)(\Lambda)$ reduce to $q$. If $R_\Lambda\in\mathcal D_3(\Lambda)$, then the left kernel of $S_3(R_\Lambda)$ is a free $\Lambda$-module of rank $4$ reducing onto the left kernel of $S_3(q)$. In particular every basis $\sigma_1,\dots,\sigma_4$ of the latter lifts to vectors $\tilde\sigma_s\in\Lambda^{48}$ with $\tilde\sigma_sS_3(R_\Lambda)=0$.
\end{lemma}
\begin{proof}
Since $S=S_3(R_\Lambda)$ has rank $44$ modulo $\mathfrak m_\Lambda$, invertible row and column operations over the local ring $\Lambda$ bring it to the form $\begin{psmallmatrix}I_{44}&0\\0&N\end{psmallmatrix}$, with $N$ a $4\times20$ matrix with entries in $\mathfrak m_\Lambda$. The $45\times45$ minors of $S$ generate the ideal of the entries of $N$, so $R_\Lambda\in\mathcal D_3(\Lambda)$ forces $N=0$. Then the left kernel of $S$ is spanned by the last $4$ coordinate vectors, transformed back by the row operations. It is free of rank $4$ and reduces onto the left kernel of $S_3(q)$.
\end{proof}

Take $\Lambda=\kk[t]/(t^3)$ and a tangent vector $v\in T_q\mathcal D_3$. Write a local basis of a $\Lambda$-point as $r+t\varphi_1+t^2\varphi_2$, with $\varphi_1$ a lift of $v$. Changing the lift by $h\in\operatorname{Hom}(R,R)$ is the change of basis $(1+th)\,r(t)$, which does not change the $\Lambda$-point, so one lift $\varphi_1$ may be fixed. Fix also a basis $\sigma_s$ of the left kernel of $S_3(q)$. By Lemma~\ref{lem:incidence}, the vector $v$ is the tangent vector of a $\Lambda$-point of $\mathcal D_3$ only if there are $(\varphi_2,\sigma^{(1)}_s,\sigma^{(2)}_s)$ with
\[
\bigl(\sigma_s+t\sigma^{(1)}_s+t^2\sigma^{(2)}_s\bigr)\,S_3\bigl(r+t\varphi_1+t^2\varphi_2\bigr)\equiv0\pmod{t^3}.
\]
Since $S_3$ is linear in the local basis, this system is linear in the unknowns: at order $1$ it reads $\sigma^{(1)}_sS_3+\sigma_sS_3(\varphi_1)=0$, and at order $2$ it reads $\sigma^{(2)}_sS_3+\sigma^{(1)}_sS_3(\varphi_1)+\sigma_sS_3(\varphi_2)=0$. If it is inconsistent, $v$ satisfies the hypothesis of Proposition~\ref{prop:obstructed}. (The converse also holds, but is not needed.)

The four families $F_{45}$, $F_{47}$, $F_{49}$ and $F_{51}$ on stratum st086 form one Galois orbit and are certified regular. Each is a single orbit of the diagonal torus on its parameter domain: every coefficient of the generic point is a constant times a Laurent monomial in the parameters, and a direct check on the exponents of Appendix~\ref{app:relations} shows that the torus moves any parameter value to any other (\texttt{torus\_check.py}). So $\overline{\GL_4\cdot F}=\overline{\GL_4\cdot q}$ for every $q\in F$, and $\dim\GL_4\cdot q=15$.

For each of the four families and two points $q$ of the family, over $K=\Q(\zeta_{10})$, we record:
\begin{itemize}
\item the six relations;
\item a basis $\sigma$ of the left kernel of $S_3$;
\item a vector $\varphi_1\in T_q\mathcal D_3\setminus T_qO$, with a first-order lift $\sigma^{(1)}$;
\item a vector $y$ with $yA=0$ and $yb\neq0$, where $Ax=b$ is the second-order system above, in $480$ unknowns and $512$ equations.
\end{itemize}
The verification checks that $\rk S_3=44$, that $\sigma$ is a basis of the left kernel, that $\dim T_q\mathcal D_3=16$ and $\dim T_qO=15$ modulo $\operatorname{Hom}(R,R)$, that $\varphi_1$ is tangent and not tangent to the orbit, and that $yA=0\neq yb$. At every point $\rk A=396$ and $\rk[A\,|\,b]=397$. The certificates are in \cite{repo}, directory \texttt{classify/obcert}. For each family $F$ and the two points it contains the certificates \texttt{F\_s1.cert} and \texttt{F\_s2.cert}, and the script \texttt{verify\_cert.m2}. Running \texttt{M2 --script verify\_cert.m2 F45\_s1.cert}, which takes a few seconds, recomputes $S_3$ and makes the checks above in exact arithmetic over $K$, using only the data in the certificate. All eight verify; the log is \texttt{verify.log}. The directory also contains \texttt{ob\_cert.m2}, which produces the certificates, \texttt{make\_input.py}, which reads the points from the relations of Appendix~\ref{app:relations}, and \texttt{torus\_check.py}, the single-torus-orbit check. This computation is independent of the Magma pipeline, whose results it reproduces. As a control (\texttt{M2 --script ob\_cert.m2 F41\_s1.in /dev/null control}), the same computation for $F_{41}$ (st086\_21111\_1, a smooth component with one modulus), where also $\rk S_3=44$, $\dim T_q\mathcal D_3=16$ and $\dim T_qO=15$, gives a solvable system ($\rk A=\rk[A\,|\,b]=396$). Completed local rings and dimensions do not change under base change from $K$ to $\kk$.

By Proposition~\ref{prop:obstructed}, each of these four families is dense in an irreducible component of $\mathcal D_3$, along which $\mathcal D_3$ is nonreduced, of length $2$ in the normal direction. The reduced component is smooth at $q$, since near $q$ it is the orbit closure.

\begin{remark}\label{rem:KS-verdicts}
The maximality of the \NumMaximal{} maximal families is established exactly in each case:
\begin{center}\small
\begin{tabular}{lr}
\toprule
method & families\\
\midrule
Proposition~\ref{prop:KS} at the generic point & $81$\\
Proposition~\ref{prop:KS} at an exact specialized point ($F_{83}$--$F_{86}$, $F_{91}$) & $5$\\
Galois conjugate of an exact case ($F_{88}$, from $F_{87}$) & $1$\\
Proposition~\ref{prop:obstructed} ($F_{45}$, $F_{47}$, $F_{49}$, $F_{51}$) & $4$\\
\midrule
total & $91$\\
\bottomrule
\end{tabular}
\end{center}
Galois conjugation is an automorphism of the whole situation ($\mathcal D_3$, the family and all dimensions), so the verdict for $F_{88}$ transfers exactly. A ``not a component'' verdict at a random point would only be evidence, but no maximal family depends on one.
\end{remark}

\section{Isomorphism}\label{sec:iso}

\subsection{Isomorphism}
\begin{lemma}\label{lem:centralizer-stable}
Let $\eta$ be the generic point of a branch of a stratum, and let $C_\eta=\prod_\lambda\GL(V_\lambda)$ be its centralizer. Every irreducible component of the fibre over $\eta$, for any vector of block ranks, is $C_\eta$-stable.
\end{lemma}
\begin{proof}
For $g\in C_\eta$, $g^{\otimes4}$ commutes with $\Phi_\eta$, so it preserves the space of superpotentials with twist $\eta$, and the relation matrix transforms by $g\otimes g$ on rows and on columns. The rows and the columns of $M$ are indexed by the basis $x_a\otimes x_b$ of $V\otimes V$. For each block, the span of its rows is a sum of spaces $V_\lambda\otimes V_\mu$ of tensor products of eigenspaces, and so is the span of its columns; equivalently, its row and column sets are closed under replacing a letter by one with the same eigenvalue. For distinct eigenvalues each $V_\lambda$ is a line and there is nothing to check; for the $60$ strata whose generic $\eta$ has a repeated eigenvalue it is a direct check (\texttt{classify/check\_centralizer\_blocks.py}). Such spans are $g\otimes g$-stable, so each block is $g\otimes g$-stable, and its rank is $C_\eta$-invariant. The rank-$6$ condition is $\GL_4$-invariant. The two-generator condition of Corollary~\ref{cor:dead-global} refers to coordinate pairs. For the $60$ strata with a repeated eigenvalue, a direct check shows that whenever it is not vacuous, that is, whenever at least two rows are supported on the four monomials $x_a^2$, $x_ax_b$, $x_bx_a$ and $x_b^2$, the pair $\{a,b\}$ is a union of eigenvalue classes and the set of confined rows is closed under replacing a letter by one with the same eigenvalue (\texttt{classify/check\_twogen\_centralizer.py}, part of \texttt{verify\_quick.sh}). So the span of the confined rows is $g\otimes g$-stable for $g\in C_\eta$, and this condition is $C_\eta$-invariant too. So the fibre for each vector of block ranks is $C_\eta$-stable, and the connected group $C_\eta$ fixes each of its irreducible components.
\end{proof}

The lemma is used only at the generic point of a branch, where stage~B decomposes the fibre. A special point of a branch can have extra coincidences among the eigenvalues without changing $S(\eta)$, since an equality $\eta_i=\eta_j$ is not a condition on weights; its centralizer is then larger, and the lemma is not claimed there. Algebras at such points are specializations of the families, not their generic members.

Fix $\eta$ with distinct eigenvalues. Any isomorphism between algebras with twist $\eta$ commutes with $\eta$ (Lemma~\ref{lem:eta-invariant}), hence is diagonal. By Lemma~\ref{lem:orbit-sum} the torus $\Gm^4\times\Gm$ acts on the coordinates by $c_O\mapsto\lambda\,t^{\wt(O)}c_O$. For a set $S$ of orbits let
\[
\Lambda_S=\Bigl\{m\in\Z^{S}:\ \sum_{O\in S} m_O=0,\ \sum_{O\in S} m_O\,\wt(O)=0\Bigr\}.
\]

\begin{theorem}\label{thm:iso}
Let $\omega=\sum c_Ob_O$ and $\omega'=\sum c'_Ob_O$ have twist $\eta$ with distinct eigenvalues, and the same support $S=\{O:c_O\neq0\}=\{O:c'_O\neq0\}$. Then $D(\omega)\cong D(\omega')$ if and only if $c^m=c'^m$ for all $m$ in a $\Z$-basis of $\Lambda_S$.
\end{theorem}
\begin{proof}
The image of the torus in $\Gm^S$ is a subtorus $H$, and the isomorphism classes are its orbits. These orbits are the fibres of $\Gm^S\to\Gm^S/H$. The character group of $\Gm^S/H$ is $H^\perp=\Lambda_S$, and characters of a torus separate points.
\end{proof}

\begin{remark}
It is essential that $\Lambda_S$ is defined with the contents $\wt(O)$ of the orbits. Two orbits with the same weight may have different coordinates $c_O$, and orbits with different weights, such as those of $x_1x_2x_1x_2$ and $x_1x_1x_2x_2$, can have the same content (Remark~\ref{rem:weights-contents}).
\end{remark}

\begin{remark}
For repeated eigenvalues the torus is smaller than $C_\eta$, and the invariants of $\Lambda_S$ separate only torus orbits, so they overcount the moduli. We use Proposition~\ref{prop:moduli} instead. In the data, the rank of the $\Lambda_S$-invariants exceeds the moduli dimension for all $134$ components with a repeated eigenvalue for which it was computed. For distinct eigenvalues it equals the moduli dimension, plus the branch parameters when the generic point involves roots of them, with two exceptions ($F_{10}$ and $F_{11}$) where the Kodaira--Spencer rank confirms the moduli. The $\Lambda_S$-invariants are used only as a diagnostic.
\end{remark}

\begin{corollary}\label{cor:samefamily}
\begin{enumerate}[label=(\alph*)]
\item Two components $Y_1,Y_2$ of the fibre over the same generic $\eta$ give the same family, that is, their generic members are isomorphic over an algebraic closure, if and only if $Y_1=\pi^{-1}(Y_2)$ for a permutation $\pi$ of the coordinates stabilizing $\eta$.
\item Families are further grouped into Galois classes: $Y_1\sim\sigma_k\pi^{-1}(Y_2)$ for a Galois conjugation $\sigma_k\colon\zeta\mapsto\zeta^k$. Galois conjugate families are in general not isomorphic over $\kk$.
\end{enumerate}
\end{corollary}
\begin{proof}
Part~(b) is a definition. For~(a), let $Y_1,Y_2$ be components over the same $\eta$. An isomorphism between members commutes with the Nakayama automorphism (Lemma~\ref{lem:eta-invariant}), so after a permutation of the coordinates it lies in $C_\eta$. Suppose the generic point of $Y_1$ is isomorphic to a point of $Y_2$. By Lemma~\ref{lem:centralizer-stable} the generic point itself then lies in $Y_2$, which is closed and $C_\eta$-stable. So $Y_1\subseteq Y_2$, and $Y_1=Y_2$ since both are components.
\end{proof}

This is the test of stage~I: the generic point of $Y_1$, over $\kk(Y_1)$, is tested exactly for membership in $\pi^{-1}(Y_2)$, and in $\sigma_k\pi^{-1}(Y_2)$, for every permutation $\pi$ and every Galois conjugation $\sigma_k$. Geometrically this compares generic points over a common algebraic closure. Two components are merged into one family only for hits with $k=1$; hits with other $k$ only merge Galois classes. So the \NumMaximal{} maximal families are counted up to isomorphism over $\kk$, and the count \NumMaximalGal{} up to Galois is coarser. No change of basis inside an eigenspace is needed to identify families within a stratum, because $C_\eta$ preserves the components; the $\GL_2$ computations of Section~\ref{sec:nonmaximal} are needed only across strata. The membership test for the known algebras of \cite{BILN,BI} works the same way: the known algebra is diagonalized exactly, and two diagonalizing bases differ by a permutation and an element of $C_\eta$.

\begin{proposition}\label{prop:moduli}
Let $Y$ be a component of the fibre over $\eta$, and let $r$ be the rank, at the generic point of $Y$, of the infinitesimal action of $\operatorname{Lie}(C_\eta)\times \kk$ on superpotentials, the second factor acting by scaling. Then the isomorphism classes of algebras on $Y$, with $\eta$ fixed, form a family of dimension $\dim Y-r$. Letting $\eta$ vary along its branch adds the $m$ branch parameters, so the family dimension is $\dim Y-r+m$.
\end{proposition}
\begin{proof}
By Lemmas~\ref{lem:eta-invariant} and~\ref{lem:centralizer-stable}, isomorphism classes on $Y$ are the orbits of $C_\eta\times\Gm$, up to the finite group of permutations stabilizing $\eta$. For every candidate component $\dim(A^!)_4=1$ at the generic point (stage~K), so the twisted superpotential is determined by the relation space up to a scalar, generically on the component \cite{DV07,BSW10}; hence isomorphism of algebras is the same as equivalence of superpotentials under $C_\eta\times\Gm$. In characteristic zero the dimension of a general orbit is the rank of the infinitesimal action at the generic point. The Nakayama automorphism is an isomorphism invariant up to permutation, so varying $\eta$ along the branch adds $m$ independent parameters.
\end{proof}

The pipeline computes this rank at the generic point of every candidate component (stage~C), and records the moduli dimension $\dim Y-r$ and the family dimension, which adds $m$. As an independent check, the Kodaira--Spencer rank of Section~\ref{sec:maximal}, namely $\dim(\mathfrak{gl}(V)\cdot R+\operatorname{im}KS)-\dim(\mathfrak{gl}(V)\cdot R)$ at the generic point, is the dimension of the family of isomorphism classes. It is compared with the family dimension, since it counts the whole family modulo $\GL_4$. The two agree at the generic point for $432$ of the \NumCandComps{} candidate components, and at an exact point with random integer values for $24$ more, where the generic computation did not finish. Two have no Kodaira--Spencer run of their own and are Galois conjugates of checked components. The remaining four are the obstructed rigid families $F_{45}$, $F_{47}$, $F_{49}$ and $F_{51}$ (Proposition~\ref{prop:obstructed}): their Kodaira--Spencer rank is $1$ and their family dimension is $0$. Three notions should be kept apart: the isomorphism classes, which are the $C_\eta\times\Gm$-orbits in a component up to finitely many permutations; the orbit saturation $\GL_4\cdot Y$, whose closure has dimension equal to the dimension of a $\GL_4$-orbit plus the family dimension (this is $\dim Z$ for maximal families); and the moduli dimension, which is the family dimension.

\begin{remark}
Twists by automorphisms identify further families: for instance, two maximal families over the same stratum can be Zhang twists of each other by a diagonal automorphism in a non-identity component of the automorphism group. These identifications, and those by general twisting systems, are treated in \cite{II}, as is the Hochschild cohomology of the Beilinson algebras \cite{Iyer}.
\end{remark}

\subsection{Invariants}
\draft{Discrete invariants of the known families, obtained from their superpotentials by Schur--Weyl duality and the Borel--Weil theorem, are computed in \cite{BI}. We do not compute these invariants or the point schemes of our families here; our identifications use only the Nakayama automorphism and isomorphism tests (Section~\ref{sec:iso}).}

\section{The families}\label{sec:results}

\subsection{Summary}
Table~\ref{tab:thmD} collects the counts behind Theorem~\ref{thm:families}.
\begin{table}[ht]
\centering\small
\begin{tabular}{p{5.6cm}p{5.2cm}l}
\toprule
statement & count & where\\
\midrule
maximal families & \NumMaximal{} (\NumMaximalGal{} up to Galois, \NumMaximalTwist{} up to twist): \NumMaxThm{} over completed strata, $7$ over $\mathcal U$, $1$ in $\mathcal E$ & Table~\ref{tab:maximal}\\
$\GL_4\cdot F$ dense in a component of $\mathcal D_3$ & all \NumMaximal; generic point smooth for $87$, nonreduced for $4$ & Section~\ref{sec:maximal}\\
dense in a component of the locus $\dim A_d=\binom{d+3}3$, $d\le8$ & all & Section~\ref{sec:maximal}\\
generic member certified regular & \NumMaximalCert: QGB $37$, Ore $26$, normal element $15$, Koszul complex $4$, known $4$, skew Clifford $3$ & Section~\ref{sec:certify}\\
regular members contain a dense open subset & $63$ (QGB, Ore) & Proposition~\ref{prop:cert-open}\\
general member a noetherian domain & \NumMaximalDomain: Ore extension $62$, Ore degeneration $9$, after a normal-element basis change $9$ & Section~\ref{sec:domains}\\
non-maximal families & $346$: \NumClosureLinks{} exact closure links (\NumClosureExact{} over completed strata), $1$ unplaced & Section~\ref{sec:nonmaximal}\\
non-maximal families certified regular & $338$ & Section~\ref{sec:certify}\\
\bottomrule
\end{tabular}
\caption{The counts behind Theorem~\ref{thm:families}.}\label{tab:thmD}
\end{table}

\begin{theorem}[Theorem~\ref{thm:families} in detail]\label{thm:families-detail}
\begin{enumerate}[label=(\alph*)]
\item\label{it:cert} For each component marked \emph{certified} in \cite{repo}, the generic member is Koszul and AS-regular, and hence so is a very general member. If the certificate is QGB or Ore (Section~\ref{sec:certify}), the regular members contain a dense open subset. If the certificate is Ore, the members of that open subset are noetherian domains. The general members of \NumMaximalDomain{} of the \NumMaximal{} maximal families are noetherian domains (Section~\ref{sec:domains}).
\item Over the \NumStrataComplete{} completed strata of Theorem~\ref{thm:main}, each candidate component is either \emph{maximal} or contained in the closure of $\GL_4\cdot Y'$ for a twist $Y'$ of another candidate component, by \NumClosureExact{} exact closure links. Among the further candidate families computed over the strata of $\mathcal U$ and over the computed parts of strata of $\mathcal E$, there are $41$ further exact links ($32$ and $9$), and the one exceptional family is \texttt{st120\_222\_6}, treated in Section~\ref{sec:nonmaximal}. For a maximal component $F$ the orbit $\GL_4\cdot F$ is dense in an irreducible component of the scheme $\mathcal{D}_3\subset\Gr(6,16)$ of Definition~\ref{def:D3}. For every maximal family it is also dense in an irreducible component of the locus where $\dim A_d=\binom{d+3}{3}$ for $d\le8$. For the \NumMaximalCert{} certified maximal families the regular members are dense in $\GL_4\cdot F$, and they are dense in an irreducible component of the regular locus. For the $63$ certified by a QGB or an Ore extension they contain a dense open subset of $\GL_4\cdot F$. The generic point is a smooth point of $\mathcal D_3$, except for four Galois conjugate rigid families, along which $\mathcal D_3$ is nonreduced (Proposition~\ref{prop:obstructed}).
\item We find \NumMaximal{} maximal families over $\kk$, all but one ($F_{84}$, in a computed part of a stratum of $\mathcal E$) on the strata outside $\mathcal E$, each certified to be maximal (Section~\ref{sec:maximal}; Table~\ref{tab:maximal}). Apart from the exceptional family \texttt{st120\_222\_6}, every candidate family on these strata lies in the closure of one of them. They are pairwise non-isomorphic at their generic points. Table~\ref{tab:maximal} records their Galois classes and their moduli dimension up to isomorphism.
\item Every known Koszul algebra of \cite{BILN,BI} whose $\eta$ lies in a finished stratum lies on one of the components; Table~\ref{tab:known} records those in maximal families.
\end{enumerate}
\end{theorem}

\subsection{Outcome of the computation}
The \NumStrata{} strata give \NumCompsB{} stage-B components over $\Q(\zeta_N)(s)$. Two of them, \texttt{st112\_222\_8} and \texttt{st112\_222\_10}, have no rational point; over $\Q(\zeta_N)(u)$ with $s=u^2$ each splits into two pieces, which the substitution $u\mapsto-u$ interchanges. Each is therefore one irreducible family over the $s$-line, and we count it once (Section~\ref{sec:nonmaximal}). In st115, which lies in $\mathcal E$, ten further components of the generic geometric fibre are defined only over the extension fields $\Q(\zeta_{36})$ (six) and $\Q(\zeta_{60})$ (four). Counting them gives $\NumCompsB+10=\NumCompsFinal$ components, with the following verdicts; the candidate count \NumCandComps{} uses the same convention.
\begin{center}\small
\begin{tabular}{lr}
\toprule
verdict & components\\
\midrule
dead: monomial elimination (Lemma~\ref{lem:cascade}) & 380\\
dead: vertex-degree condition (Lemma~\ref{lem:caines}) & 237\\
dead: term rank (Lemma~\ref{lem:termrank}) & 50\\
dead: two-generator filter (Lemma~\ref{lem:twogen}) & 24\\
dead: Hilbert series at the generic point & 371\\
candidate & \NumCandComps\\
unclassified, over strata of $\mathcal E$ (no generic point found) & 3\\
\midrule
total & \NumCompsFinal\\
\bottomrule
\end{tabular}
\end{center}
The monomial-elimination, vertex-degree and term-rank rows are computed from the support of each component, and the two-generator and Hilbert rows at its certified generic point (for seven components, on the prime ideal); all are valid at every point of the component by Corollary~\ref{cor:dead-global}. The row ``two-generator filter'' consists of the components on which, at every point, two independent relations lie in $\kk\langle x_a,x_b\rangle_2$ for some pair $a\neq b$. This condition is open, so it is applied as a filter (case~(5) of Corollary~\ref{cor:dead-global}) rather than imposed as equations. Of these $24$ components, $17$ were excluded at the certified generic point in stage~C, before the Hilbert series test, and $7$ on the stage-B prime ideal: there the test is $\rk\le4$ for the block outside $\kk\langle x_a,x_b\rangle$, over $\operatorname{Frac}(K[c]/P)$, done by reducing all its $5\times5$ minors modulo a Gr\"obner basis of $P$. The three unclassified components are \texttt{st114\_222\_4}, \texttt{st114\_222\_6} and \texttt{st132\_24\_3}. \draft{By \cite{IN}, a family of deformations of quantum polynomial rings is dense in \texttt{st114\_222\_6}, so its generic member is AS-regular.} The \NumCandComps{} candidate components form \NumFamilies{} families over $\kk$ (\NumFamiliesGal{} up to Galois). Of these, \NumMaximal{} are maximal, \NumClosureLinks{} lie (transitively) in the closure of a maximal family, and one, \texttt{st120\_222\_6}, is unplaced (Section~\ref{sec:nonmaximal}). Maximality is exact for all \NumMaximal{} (Remark~\ref{rem:KS-verdicts}). All closure links are exact; they are described in Section~\ref{sec:nonmaximal}.

\subsection{Excluded strata}
\begin{longtable}{rrll}
\toprule
stratum & rank & $\eta$ & combinations\\
\midrule\endhead
\multicolumn{4}{l}{$\mathcal{E}$: some rank combination not decomposed}\\
114 & 3 & $(s,s^{-1},1,1)$ & $(4,1,1)$\\
115 & 4 & $(\zeta_{12}^{5},\zeta_{12},\zeta_{12}^{9},\zeta_{12})$ & $(2,2,2)$$^\ast$\\
118 & 4 & $(\zeta_{6}^{3},\zeta_{6}^{5},\zeta_{6}^{5},\zeta_{6})$ & $(2,2,2)$\\
121 & 3 & $(s,\zeta_{2}s^{-1},\zeta_{2}s^{-1},s)$ & $(4,1,1)$\\
122 & 4 & $(\zeta_{3},\zeta_{3},\zeta_{3}^{2},1)$ & $(2,2,2)$\\
123 & 4 & $(\zeta_{3},\zeta_{3}^{2},1,1)$ & $(2,2,2)$, $(4,1,1)$\\
124 & 3 & $(s,s^{-1},s^{-1},s)$ & $(2,2,2)$, $(4,1,1)$, $(6,0,0)$\\
125 & 3 & $(s,s,s^{-3},s)$ & $(3,3)$\\
126 & 4 & $(\zeta_{3},\zeta_{3},\zeta_{3},1)$ & $(3,3)$\\
127 & 4 & $(\zeta_{8}^{5},\zeta_{8}^{5},\zeta_{8}^{5},\zeta_{8})$ & $(3,3)$\\
128 & 4 & $(\zeta_{8},\zeta_{8}^{5},\zeta_{8}^{5},\zeta_{8})$ & $(3,3)$\\
129 & 4 & $(\zeta_{2},\zeta_{2},1,1)$ & $(2,4)$, $(3,3)$, $(4,2)$\\
130 & 4 & $(\zeta_{4},\zeta_{4}^{3},\zeta_{4}^{3},\zeta_{4})$ & $(0,6)$, $(1,5)$, $(2,4)$, $(3,3)$, $(4,2)$, $(5,1)$\\
131 & 4 & $(\zeta_{4}^{3},\zeta_{4}^{3},\zeta_{4}^{3},\zeta_{4})$ & $(2,4)$, $(3,3)$, $(4,2)$, $(5,1)$, $(6,0)$\\
132 & 4 & $(\zeta_{2},\zeta_{2},\zeta_{2},1)$ & $(3,3)$, $(4,2)$, $(5,1)$, $(6,0)$\\
133 & 4 & $(\zeta_{2},1,1,1)$ & $(2,4)$, $(3,3)$, $(4,2)$, $(5,1)$, $(6,0)$\\
134 & 4 & $(\zeta_{4},\zeta_{4},\zeta_{4},\zeta_{4})$ & $(6)$\\
135 & 4 & $(\zeta_{2},\zeta_{2},\zeta_{2},\zeta_{2})$ & $(6)$\\
136 & 4 & $(1,1,1,1)$ & $(6)$\\
\midrule
\multicolumn{4}{l}{$\mathcal{U}$: exact primes, completeness checked modulo primes}\\
111 & 4 & $(\zeta_{8}^{3},\zeta_{8}^{7},\zeta_{8}^{7},\zeta_{8})$ & $(2,2,2)$ (mod $p$)\\
117 & 4 & $(\zeta_{12}^{5},\zeta_{12},\zeta_{12}^{9},\zeta_{12}^{9})$ & $(2,2,2)$ (mod $p$)\\
120 & 4 & $(\zeta_{6}^{5},\zeta_{6},\zeta_{6}^{3},\zeta_{6}^{3})$ & $(2,2,2)$ (mod $p$)\\
\bottomrule
\caption{The set $\mathcal{E}$ of excluded strata (\NumStrataE{} of \NumStrata): rank combinations whose fibre was not decomposed ($^\ast$: decomposed only off the torus); and the set $\mathcal{U}$ (\NumStrataU{} strata): combinations decomposed into exact primes whose completeness was checked only modulo primes.}\label{tab:excluded}
\end{longtable}

\begin{table}[ht]
\centering\small
\begin{tabular}{llp{6.6cm}}
\toprule
family & stratum & status\\
\midrule
\texttt{st120\_222\_6} & st120 ($\mathcal U$) & unplaced; certified (Ore degeneration); maximality up to twist suggested at two points\\
\bottomrule
\end{tabular}

\medskip
\begin{tabular}{lrll}
\toprule
component & dim & outcome & test / certificate\\
\midrule
\texttt{st095\_2211\_9} & 6 & candidate & Ore, normal element; in the closure of $F_{3}$ (exact)\\
\texttt{st096\_2211\_20} & 5 & candidate & Ore, normal element; in the closure of $F_{2}$ (exact)\\
\texttt{st096\_2211\_21} & 5 & candidate & Ore, normal element; in the closure of $F_{2}$ (exact)\\
\texttt{st096\_2211\_22} & 5 & dead & Hilbert: $\dim A_3 = 22$ at the generic point\\
\texttt{st110\_2220\_6} & 6 & dead & two generators $x_1, x_2$ (exact on the prime)\\
\texttt{st111\_222\_19} & 6 & dead & two generators $x_2, x_3$ (exact on the prime)\\
\texttt{st111\_222\_21} & 6 & dead & two generators $x_2, x_3$ (exact on the prime)\\
\texttt{st117\_222\_2} & 7 & maximal & $F_{91}$, KS component at a smooth point; Ore (normal form)\\
\bottomrule
\end{tabular}

\caption{Top: the one unplaced family (Section~\ref{sec:nonmaximal}). Bottom: the eight components whose generic point stage~C did not reach directly; for these, forcing a coordinate projection with fibre degree $1$ gives a rational generic point. Prime ideals: \cite{repo}.}\label{tab:unresolved}
\end{table}

\subsection{Maximal families}\label{sec:maxfam}
Of the \NumMaximal{} maximal families, \NumMaximalCert{} have a regularity certificate: QGB 37, Ore extension 26, normal element 15, Koszul complex 4 (Section~\ref{sec:koszul-cert}; the families $F_{54}$, $F_{55}$, $F_{83}$ and $F_{86}$), identification with a known algebra 4, skew Clifford 3. The two uncertified ones are $F_{71}$ and $F_{72}$, both rigid, on stratum st103 (Section~\ref{sec:certify}). At the generic point the Hilbert series agrees with $(1-t)^{-4}$ through degree $8$ for $84$ families, through degree $6$ for the families $F_i$ with $i\in\{15,83,87,88\}$, and through degree $4$ for $F_{85}$ and $F_{86}$. At two random points of each of these six families it agrees through degree $8$. The family $F_{91}$ is an Ore extension at its generic point, so its Hilbert series is $(1-t)^{-4}$. In Table~\ref{tab:maximal}, the mark ${}^\dagger$ indicates the families over strata of $\mathcal U$ and ${}^\ddagger$ the family found in the computed part of a stratum of $\mathcal E$; they enter only Conjecture~\ref{conj:main}. The columns give the stratum and rank combination; the number of coordinates $c_O$; the dimension of the family modulo $\GL_4$, which is the Kodaira--Spencer rank; its dimension up to isomorphism (moduli); $\dim\HH^2(A)_0$ at the generic point, which exceeds the dimension exactly for the four obstructed families of Proposition~\ref{prop:obstructed}; the regularity certificate; the Galois class G and the class T up to twisting by automorphisms; and the known algebras of \cite{BILN,BI} in the family.

{\scriptsize\setlength{\tabcolsep}{2pt}
\sloppy\begin{longtable}{lllrrrrllp{3.3cm}}
\toprule
family & component & stratum & \#coeff & dim & moduli & $\HH^2$ & certificate & Gal./tw. & known\\
\midrule\endhead
$F_{1}$ & \texttt{st001\_111111\_1} & 1 (c111111) & 6 & 6 & 3 & 6 & QGB & G1/T1 & AlgebraTetrahedron, CentExtTypeS1\\
$F_{2}$ & \texttt{st003\_111111\_2} & 3 (c111111) & 6 & 3 & 1 & 3 & Ore & G2/T2 & AlgebraK, CentExtTypeS2\\
$F_{3}$ & \texttt{st007\_111111\_2} & 7 (c111111) & 7 & 4 & 2 & 4 & QGB & G3/T3 & AlgebraF1, OreExtTypeS1dash\\
$F_{4}$ & \texttt{st010\_111111\_3} & 10 (c111111) & 7 & 1 & 0 & 1 & Ore & G4/T4 & --\\
$F_{5}$ & \texttt{st010\_111111\_4} & 10 (c111111) & 7 & 1 & 0 & 1 & Ore & G5/T5 & --\\
$F_{6}$ & \texttt{st012\_111111\_2} & 12 (c111111) & 7 & 1 & 0 & 1 & Ore & G6/T6 & --\\
$F_{7}$ & \texttt{st012\_111111\_3} & 12 (c111111) & 7 & 1 & 0 & 1 & Ore & G7/T7 & AlgebraA5\\
$F_{8}$ & \texttt{st012\_111111\_4} & 12 (c111111) & 7 & 1 & 0 & 1 & Ore & G8/T8 & OreExtTypeHII\\
$F_{9}$ & \texttt{st012\_111111\_5} & 12 (c111111) & 7 & 1 & 0 & 1 & Ore & G9/T9 & --\\
$F_{10}$ & \texttt{st021\_111111\_4} & 21 (c111111) & 8 & 2 & 1 & 2 & QGB & G10/T10 & AlgebraF5\\
$F_{11}$ & \texttt{st042\_21111\_3} & 42 (c21111) & 8 & 4 & 2 & 4 & QGB & G11/T11 & AlgebraF2, AlgebraVancliff, AlgebraVancliffTwist\\
$F_{12}$ & \texttt{st044\_21111\_5} & 44 (c21111) & 8 & 1 & 0 & 1 & normal & G12/T12 & --\\
$F_{13}$ & \texttt{st045\_111111\_1} & 45 (c111111) & 9 & 1 & 0 & 1 & Ore & G13/T13 & --\\
$F_{14}$ & \texttt{st045\_111111\_2} & 45 (c111111) & 9 & 1 & 0 & 1 & Ore & G14/T14 & CentExtTypeE, OreExtTypeE1\\
$F_{15}$ & \texttt{st046\_111111\_1} & 46 (c111111) & 9 & 3 & 2 & 3 & Ore & G15/T15 & OreExtTypeA1, OreExtTypeA2, OreExtTypeA3\\
$F_{16}$ & \texttt{st048\_111111\_8} & 48 (c111111) & 9 & 0 & 0 & 0 & QGB & G16/T16 & --\\
$F_{17}$ & \texttt{st049\_111111\_8} & 49 (c111111) & 9 & 0 & 0 & 0 & QGB & G17/T17 & --\\
$F_{18}$ & \texttt{st050\_111111\_8} & 50 (c111111) & 9 & 0 & 0 & 0 & QGB & G18/T18 & --\\
$F_{19}$ & \texttt{st052\_21111\_1} & 52 (c21111) & 9 & 2 & 1 & 2 & QGB & G19/T19 & --\\
$F_{20}$ & \texttt{st066\_21111\_1} & 66 (c21111) & 11 & 2 & 1 & 2 & QGB & G20/T20 & --\\
$F_{21}$ & \texttt{st066\_21111\_7} & 66 (c21111) & 11 & 2 & 1 & 2 & QGB & G21/T21 & --\\
$F_{22}$ & \texttt{st066\_21111\_9} & 66 (c21111) & 11 & 2 & 1 & 2 & QGB & G22/T22 & --\\
$F_{23}$ & \texttt{st066\_21111\_11} & 66 (c21111) & 11 & 1 & 0 & 1 & QGB & G23/T23 & --\\
$F_{24}$ & \texttt{st069\_21111\_2} & 69 (c21111) & 11 & 0 & 0 & 0 & skew Clifford & G24/T24 & --\\
$F_{25}$ & \texttt{st069\_21111\_3} & 69 (c21111) & 11 & 0 & 0 & 0 & skew Clifford & G24/T24 & --\\
$F_{26}$ & \texttt{st070\_21111\_3} & 70 (c21111) & 11 & 0 & 0 & 0 & normal & G25/T25 & --\\
$F_{27}$ & \texttt{st070\_21111\_4} & 70 (c21111) & 11 & 0 & 0 & 0 & normal & G26/T25 & --\\
$F_{28}$ & \texttt{st070\_21111\_5} & 70 (c21111) & 11 & 0 & 0 & 0 & normal & G25/T25 & --\\
$F_{29}$ & \texttt{st070\_21111\_6} & 70 (c21111) & 11 & 0 & 0 & 0 & normal & G26/T25 & --\\
$F_{30}$ & \texttt{st072\_2211\_4} & 72 (c2211) & 12 & 3 & 1 & 3 & Ore & G27/T26 & AlgebraL, OreExtTypeS2\\
$F_{31}$ & \texttt{st074\_221001\_8} & 74 (c221001) & 12 & 1 & 0 & 1 & Ore & G28/T27 & AlgebraV\\
$F_{32}$ & \texttt{st074\_221001\_9} & 74 (c221001) & 12 & 1 & 0 & 1 & Ore & G29/T28 & AlgebraQ\\
$F_{33}$ & \texttt{st074\_221001\_12} & 74 (c221001) & 12 & 1 & 0 & 1 & known & G30/T29 & AlgebraE, AlgebraJ\\
$F_{34}$ & \texttt{st075\_221010\_1} & 75 (c221010) & 12 & 1 & 0 & 1 & known & G31/T30 & AlgebraR\\
$F_{35}$ & \texttt{st076\_2211\_2} & 76 (c2211) & 12 & 1 & 0 & 1 & known & G32/T31 & AlgebraT, AlgebraU\\
$F_{36}$ & \texttt{st077\_21111\_2} & 77 (c21111) & 12 & 0 & 0 & 0 & QGB & G33/T32 & --\\
$F_{37}$ & \texttt{st077\_21111\_3} & 77 (c21111) & 12 & 0 & 0 & 0 & QGB & G33/T32 & --\\
$F_{38}$ & \texttt{st077\_21111\_5} & 77 (c21111) & 12 & 0 & 0 & 0 & QGB & G33/T32 & --\\
$F_{39}$ & \texttt{st077\_21111\_12} & 77 (c21111) & 12 & 0 & 0 & 0 & QGB & G33/T32 & --\\
$F_{40}$ & \texttt{st080\_2211\_5} & 80 (c2211) & 13 & 1 & 0 & 1 & Ore & G34/T33 & --\\
$F_{41}$ & \texttt{st086\_21111\_1} & 86 (c21111) & 14 & 1 & 1 & 1 & QGB & G35/T34 & --\\
$F_{42}$ & \texttt{st086\_21111\_2} & 86 (c21111) & 14 & 1 & 1 & 1 & QGB & G35/T34 & --\\
$F_{43}$ & \texttt{st086\_21111\_3} & 86 (c21111) & 14 & 1 & 1 & 1 & QGB & G35/T34 & --\\
$F_{44}$ & \texttt{st086\_21111\_4} & 86 (c21111) & 14 & 1 & 1 & 1 & QGB & G35/T34 & --\\
$F_{45}$ & \texttt{st086\_21111\_7} & 86 (c21111) & 14 & 0 & 0 & 1 & QGB & G36/T35 & --\\
$F_{46}$ & \texttt{st086\_21111\_12} & 86 (c21111) & 14 & 0 & 0 & 0 & QGB & G37/T36 & --\\
$F_{47}$ & \texttt{st086\_21111\_13} & 86 (c21111) & 14 & 0 & 0 & 1 & QGB & G36/T35 & --\\
$F_{48}$ & \texttt{st086\_21111\_15} & 86 (c21111) & 14 & 0 & 0 & 0 & QGB & G37/T36 & --\\
$F_{49}$ & \texttt{st086\_21111\_34} & 86 (c21111) & 14 & 0 & 0 & 1 & QGB & G36/T35 & --\\
$F_{50}$ & \texttt{st086\_21111\_35} & 86 (c21111) & 14 & 0 & 0 & 0 & QGB & G37/T36 & --\\
$F_{51}$ & \texttt{st086\_21111\_36} & 86 (c21111) & 14 & 0 & 0 & 1 & QGB & G36/T35 & --\\
$F_{52}$ & \texttt{st086\_21111\_38} & 86 (c21111) & 14 & 0 & 0 & 0 & QGB & G37/T36 & --\\
$F_{53}$ & \texttt{st087\_21111\_1} & 87 (c21111) & 14 & 1 & 1 & 1 & skew Clifford & G38/T37 & --\\
$F_{54}$ & \texttt{st087\_21111\_2} & 87 (c21111) & 14 & 1 & 1 & 1 & Koszul complex & G39/T38 & --\\
$F_{55}$ & \texttt{st087\_21111\_3} & 87 (c21111) & 14 & 1 & 1 & 1 & Koszul complex & G39/T38 & --\\
$F_{56}$ & \texttt{st087\_21111\_9} & 87 (c21111) & 14 & 0 & 0 & 0 & QGB & G40/T39 & --\\
$F_{57}$ & \texttt{st087\_21111\_17} & 87 (c21111) & 14 & 0 & 0 & 0 & QGB & G40/T39 & --\\
$F_{58}$ & \texttt{st087\_21111\_24} & 87 (c21111) & 14 & 0 & 0 & 0 & QGB & G40/T39 & --\\
$F_{59}$ & \texttt{st087\_21111\_29} & 87 (c21111) & 14 & 0 & 0 & 0 & QGB & G40/T39 & --\\
$F_{60}$ & \texttt{st090\_2211\_6} & 90 (c2211) & 14 & 2 & 1 & 2 & Ore & G41/T40 & AlgebraF4\\
$F_{61}$ & \texttt{st090\_2211\_10} & 90 (c2211) & 14 & 1 & 0 & 1 & Ore & G42/T41 & --\\
$F_{62}$ & \texttt{st091\_2211\_1} & 91 (c2211) & 14 & 2 & 1 & 2 & Ore & G43/T42 & --\\
$F_{63}$ & \texttt{st091\_2211\_2} & 91 (c2211) & 14 & 2 & 1 & 2 & Ore & G44/T43 & --\\
$F_{64}$ & \texttt{st091\_2211\_5} & 91 (c2211) & 14 & 1 & 0 & 1 & Ore & G45/T44 & --\\
$F_{65}$ & \texttt{st091\_2211\_6} & 91 (c2211) & 14 & 1 & 0 & 1 & Ore & G46/T45 & --\\
$F_{66}$ & \texttt{st091\_2211\_7} & 91 (c2211) & 14 & 1 & 0 & 1 & Ore & G47/T46 & OreExtTypeHI\\
$F_{67}$ & \texttt{st103\_1212\_4} & 103 (c1212) & 16 & 0 & 0 & 0 & QGB & G48/T47 & --\\
$F_{68}$ & \texttt{st103\_1212\_5} & 103 (c1212) & 16 & 0 & 0 & 0 & QGB & G48/T47 & --\\
$F_{69}$ & \texttt{st103\_1212\_29} & 103 (c1212) & 16 & 0 & 0 & 0 & QGB & G48/T47 & --\\
$F_{70}$ & \texttt{st103\_1212\_30} & 103 (c1212) & 16 & 0 & 0 & 0 & QGB & G48/T47 & --\\
$F_{71}$ & \texttt{st103\_2022\_1} & 103 (c2022) & 16 & 0 & 0 & 0 & -- & G49/T48 & --\\
$F_{72}$ & \texttt{st103\_2220\_15} & 103 (c2220) & 16 & 0 & 0 & 0 & -- & G50/T49 & --\\
$F_{73}$ & \texttt{st105\_2211\_2} & 105 (c2211) & 16 & 0 & 0 & 0 & known & G51/T50 & CentExtTypeH\\
$F_{74}$ & \texttt{st105\_2211\_3} & 105 (c2211) & 16 & 0 & 0 & 0 & normal & G52/T50 & --\\
$F_{75}$ & \texttt{st105\_2211\_4} & 105 (c2211) & 16 & 0 & 0 & 0 & normal & G53/T50 & --\\
$F_{76}$ & \texttt{st105\_2211\_5} & 105 (c2211) & 16 & 0 & 0 & 0 & normal & G54/T50 & --\\
$F_{77}$ & \texttt{st108\_2211\_2} & 108 (c2211) & 17 & 0 & 0 & 0 & normal & G55/T51 & --\\
$F_{78}$ & \texttt{st108\_2211\_3} & 108 (c2211) & 17 & 0 & 0 & 0 & normal & G56/T51 & --\\
$F_{79}$ & \texttt{st108\_2211\_4} & 108 (c2211) & 17 & 0 & 0 & 0 & normal & G57/T51 & --\\
$F_{80}$ & \texttt{st108\_2211\_5} & 108 (c2211) & 17 & 0 & 0 & 0 & normal & G58/T51 & --\\
$F_{81}$ & \texttt{st112\_222\_1} & 112 (c222) & 17 & 4 & 3 & 4 & QGB & G59/T52 & AlgebraF3, AlgebraL112sigma, CentExtTypeS1dash\\
$F_{82}$ & \texttt{st112\_222\_6} & 112 (c222) & 17 & 2 & 1 & 2 & Ore & G60/T53 & --\\
$F_{83}$ & \texttt{st112\_222\_8g1} & 112 (c222) & 17 & 2 & 1 & 2 & Koszul complex & G61/T54 & --\\
$F_{84}$ & \texttt{st114\_222\_5} & 114 (c222)$^\ddagger$ & 19 & 3 & 2 & 3 & Ore & G62/T55 & --\\
$F_{85}$ & \texttt{st120\_222\_1} & 120 (c222)$^\dagger$ & 22 & 3 & 3 & 3 & normal & G63/T56 & --\\
$F_{86}$ & \texttt{st120\_222\_3} & 120 (c222)$^\dagger$ & 22 & 2 & 2 & 2 & Koszul complex & G64/T57 & --\\
$F_{87}$ & \texttt{st120\_222\_4} & 120 (c222)$^\dagger$ & 22 & 1 & 1 & 1 & normal & G65/T58 & --\\
$F_{88}$ & \texttt{st120\_222\_5} & 120 (c222)$^\dagger$ & 22 & 1 & 1 & 1 & normal & G65/T58 & --\\
$F_{89}$ & \texttt{st120\_222\_12} & 120 (c222)$^\dagger$ & 22 & 0 & 0 & 0 & Ore & G66/T59 & --\\
$F_{90}$ & \texttt{st120\_222\_13} & 120 (c222)$^\dagger$ & 22 & 0 & 0 & 0 & Ore & G66/T59 & --\\
$F_{91}$ & \texttt{st117\_222\_2} & 117 (c222)$^\dagger$ & 20 & 1 & 1 & 1 & Ore & G67/T60 & --\\
\bottomrule
\caption{The \NumMaximal{} maximal families (\NumMaximalGal{} up to Galois conjugation, \NumMaximalTwist{} up to twisting by automorphisms); \NumMaximalCert{} have a certificate of regularity. $^\dagger$: stratum complete with a probabilistic covering check; $^\ddagger$: found in an excluded stratum. Relations: Appendix~\ref{app:relations}.}\label{tab:maximal}
\end{longtable}}

\draft{By the certificate found first (Section~\ref{sec:certify}), the \NumMaximalCert{} certified maximal families are of the following kinds. A family may have several of these structures, and the kind records how regularity was proved, not an intrinsic description.
\begin{itemize}
\item $37$ have a quadratic Gr\"obner basis. All of them except $F_{23}$ are also Ore extensions, and $36$ degenerate to a skew polynomial ring.
\item $26$ are Ore extensions $B'[x;\sigma,\delta]$ of a regular algebra of dimension three.
\item $15$ have a normal element of degree one, along which they degenerate to an Ore extension $B[z;\tau]$ (Section~\ref{sec:NE}); an example is $F_{77}$.
\item $4$ are certified by the Koszul complex at a point: $F_{54}$, $F_{55}$, $F_{83}$ and $F_{86}$.
\item $4$ contain a known algebra of \cite{BILN,BI} and are certified through it: $F_{33}$, $F_{34}$, $F_{35}$ and $F_{73}$.
\item $3$ are skew Clifford algebras: $F_{24}$, $F_{25}$ and $F_{53}$.
\end{itemize}
Of the \NumMaximal{} families, $61$ are rigid (no moduli), $22$ have one modulus, $5$ have two and $3$ have three (Table~\ref{tab:maximal}). The general member is a noetherian domain for \NumMaximalDomain{} of them (Section~\ref{sec:domains}).}

\subsection{Non-maximal families}\label{sec:nonmaximal}
Of the $346$ non-maximal candidate families, \NumClosureLinks{} lie in the closure of a maximal family, and the remaining one, \texttt{st120\_222\_6}, is unplaced. In the strata of Theorem~\ref{thm:main} all \NumClosureExact{} non-maximal families lie in the closure of a maximal family. The family \texttt{st120\_222\_30} lies in the closure of $F_{83}$; this link needs the field $\Q(\zeta_{12})$, since the point of st112 where st120 lies is $s=1-\zeta_6=\zeta_6^{-1}$, and $s=u^2$ on the torsion-split components of st112. Each torsion-split component, such as \texttt{st112\_222\_8}, is computed as two pieces over $\Q(i)(u)$ with $s=u^2$; the substitution $u\mapsto-u$ carries one piece to the other, so they give one family, and we count it once.

\begin{definition}\label{def:max-twist}
The following notion names the mechanism suggested by \texttt{st120\_222\_6}. We say that a candidate family $Y$ is \emph{maximal up to twist} if it lies in no closure $\overline{\GL_4\cdot Y'}$ for a twist $Y'$ of another candidate family, but $\GL_4\cdot Y$ is not dense in a component of $\mathcal D_3$ while its Zhang twists by the automorphisms generated by its derivations of degree $0$ fill the Kodaira--Spencer deficit.
\end{definition}
For \texttt{st120\_222\_6} both conditions have been checked only in part: non-containment is exact, but only against the candidate families that were computed, and the stratum st120 is in $\mathcal U$; the twist directions were checked at two random points, not at the generic point. So we do not claim that \texttt{st120\_222\_6} is maximal up to twist; it is the one candidate family left unplaced.
For \texttt{st120\_222\_6} the derivations of degree $0$ are spanned by $1$ and a nilpotent $N$ on the $(-1)$-eigenspace $\langle x_3,x_4\rangle$ of $\eta$. The twists by $\exp(tN)$ have non-semisimple Nakayama automorphism, with semisimple part in st120, and at two random points, together with the family, they fill the tangent space of a component of dimension one more. If this holds generically, that component has as general member a twist of the family by a unipotent automorphism, as in Proposition~\ref{prop:unipotent}. The twist test is evidence only: the families \texttt{st095\_2211\_9} and \texttt{st096\_2211\_20}, \texttt{\_21} also pass it at random points, but exact closure tests place them in the closures of $F_3$ and $F_2$, through a change of basis in the centralizer of $\eta$ (the block where $\eta_2=\eta_4$). For \texttt{st120\_222\_6} the same closure tests, including those against the torsion-split families, find no containment. Every closure link is certified by an exact computation at the generic point of the smaller family, using the following two lemmas, and chains of links use only such certified links.

\begin{lemma}[Closure at the generic point]\label{lem:closure-generic}
Let $X$ be the coefficient space of the twisted superpotentials of a stratum $B$, with its torus coordinates $s$. Let $Z\subseteq X$ be an irreducible family, let $\mathfrak p$ be its prime ideal over $K(s)$, and let $J=\mathfrak p\cap K[s^{\pm1},c]\cap K[s,c]$. It is prime, and $V(J)=\overline Z$, the closure in the chart $T_B\times\mathbb A^{N_B}$. It is computed from the monic reduced Gr\"obner basis of $\mathfrak p$ over $K(s)$ by clearing denominators and saturating by the product $f$ of the denominators and the $s_j$. For a monic Gr\"obner basis this saturation equals the contraction: dividing an element of $\mathfrak p\cap K[s,c]$ by the basis over $K(s)$ introduces only denominators dividing a power of $f$. It need not equal the contraction for an arbitrary generating set. Let $Y$ be an irreducible family with generic point $y$ over $K=\kk(Y)$. Suppose that, after a permutation $\pi$ of the coordinates and the Galois conjugation $\zeta\mapsto\zeta^k$ of the target, $y$ lies on the branch of $B$, its support lies in the allowed words of $B$, and every generator of $J$ vanishes at $y$ in $K$. Then $Y\subseteq\overline Z$, and hence $R_Y\subseteq\overline{\GL_4\cdot F_Z}$ in $\Gr(6,16)$.
\end{lemma}
\begin{proof}
The generic point lies in the closed set $V(J)$, so all of $Y$ does. The map $\omega\mapsto R_\omega$, the row span of the relation matrix, is a morphism on the open set where the relation matrix has rank $6$, which contains $Y$. So $R_Y\subseteq\overline{\{R_\omega:\omega\in Z\}}$, and $\pi$ is a permutation matrix in $\GL_4$.
\end{proof}

\begin{lemma}[Change of basis in the centralizer]\label{lem:centralizer}
In the situation of Lemma~\ref{lem:closure-generic}, let $C_\eta=\prod_\lambda\GL(V_\lambda)$ be the centralizer of the generic Nakayama automorphism $\eta_y$. Let $g$ be a block-diagonal matrix of indeterminates for $C_\eta$ and $u$ a further indeterminate. Let $I\subseteq K[g,u]$ be generated by $u\det g-1$, the coefficients of $\pi(g\cdot y)$ on the words not allowed in $B$, and the generators of $J$ evaluated at $\pi(g\cdot y)$. If $1\notin I$, then $R_Y\subseteq\overline{\GL_4\cdot F_Z}$.
\end{lemma}
\begin{proof}
Since $I$ is proper, by the Nullstellensatz there is $(g_0,u_0)\in V(I)(\overline K)$, and $\det g_0\neq0$. Since $g_0$ commutes with $\eta_y$, the superpotential $g_0\cdot y$ has the same twist $\eta_y$, so it lies on the branch of $B$ when $y$ does. Lemma~\ref{lem:closure-generic}, applied over $\overline K$, puts $g_0\cdot R_y$ in $\overline{\GL_4\cdot F_Z}$, so $R_y$ lies there too. We may test membership after this extension because the target orbit closure is defined over the number field of the family: a $K$-point lies in a closed set defined over a subfield as soon as it does after extending scalars. So it contains the $K$-point $R_y$, and hence all of $Y$.
\end{proof}

No Zhang twist is involved in either lemma: only permutations, Galois conjugation and an isomorphism $g\in\GL_4$ occur. The centralizer is the whole relevant group. An element of $\GL_4$ that maps a superpotential with Nakayama automorphism $\eta$ to one with diagonal Nakayama automorphism in normal form conjugates $\eta$ to a diagonal matrix, so after a permutation it commutes with $\eta$. Scalars on the other eigenspaces are not needed, since the diagonal torus is connected and preserves the stratum, so it fixes each target component and its closure.

For $63$ links the target normal form is reached only after a change of basis inside an eigenspace of $\eta$. In all of them $\eta$ has a single repeated eigenvalue of multiplicity two, so $g$ is one $\GL_2$ block. For these we apply Lemma~\ref{lem:centralizer}: in each case a Gr\"obner basis over $\kk(Y)$ shows $1\notin I$. These $63$ cases are $34$ pairs of a source and a target stratum, covering $27$ families, and $29$ rigid families. Each test takes under $12$ seconds. Across all permutations, Galois conjugations and target components, $716$ of the $2832$ tests give a proper ideal; for example st080\_2211\_3 lies in the closure of st007\_111111\_2 but not of st007\_111111\_1. For each link the log in \cite{repo} records the source field and $\eta_y$, the target chart, the saturated closure ideals, $\pi$, $k$ and the reduced Gr\"obner basis of $I$; the generators of $I$ are determined by these data. The $63$ Magma jobs are also in \cite{repo}, and rerunning them takes a few minutes. All other links use Lemma~\ref{lem:closure-generic} directly.

\draft{The closure relations among the \NumFamilies{} candidate families, with the certificate of each link, are listed in the column \texttt{in\_closure\_of} of the file \texttt{paper\_data/families.csv} of \cite{repo}; with \NumClosureLinks{} links, a drawing of the whole poset would not be readable.}

\section{Relation to known constructions}\label{sec:known}
\begin{longtable}{@{}ll@{\qquad}ll@{}}
\caption{Known algebras of \cite{BILN,BI} contained in maximal families (\NumMaximalKnown{} families).}\label{tab:known}\\
\toprule known algebra & family & known algebra & family\\\midrule\endfirsthead
\texttt{AlgebraTetrahedron} & $F_{1}$ & \texttt{OreExtTypeA3} & $F_{15}$\\
\texttt{CentExtTypeS1} & $F_{1}$ & \texttt{AlgebraL} & $F_{30}$\\
\texttt{AlgebraK} & $F_{2}$ & \texttt{OreExtTypeS2} & $F_{30}$\\
\texttt{CentExtTypeS2} & $F_{2}$ & \texttt{AlgebraV} & $F_{31}$\\
\texttt{AlgebraF1} & $F_{3}$ & \texttt{AlgebraQ} & $F_{32}$\\
\texttt{OreExtTypeS1dash} & $F_{3}$ & \texttt{AlgebraE} & $F_{33}$\\
\texttt{AlgebraA5} & $F_{7}$ & \texttt{AlgebraJ} & $F_{33}$\\
\texttt{OreExtTypeHII} & $F_{8}$ & \texttt{AlgebraR} & $F_{34}$\\
\texttt{AlgebraF5} & $F_{10}$ & \texttt{AlgebraT} & $F_{35}$\\
\texttt{AlgebraF2} & $F_{11}$ & \texttt{AlgebraU} & $F_{35}$\\
\texttt{AlgebraVancliff} & $F_{11}$ & \texttt{AlgebraF4} & $F_{60}$\\
\texttt{AlgebraVancliffTwist} & $F_{11}$ & \texttt{OreExtTypeHI} & $F_{66}$\\
\texttt{CentExtTypeE} & $F_{14}$ & \texttt{CentExtTypeH} & $F_{73}$\\
\texttt{OreExtTypeE1} & $F_{14}$ & \texttt{AlgebraF3} & $F_{81}$\\
\texttt{OreExtTypeA1} & $F_{15}$ & \texttt{AlgebraL112sigma} & $F_{81}$\\
\texttt{OreExtTypeA2} & $F_{15}$ & \texttt{CentExtTypeS1dash} & $F_{81}$\\
\bottomrule
\end{longtable}

\draft{Table~\ref{tab:known} lists the known algebras of \cite{BILN,BI} that lie in maximal families: \NumMaximalKnown{} of the \NumMaximal{} families contain one.}

\paragraph{Questions of \cite{BI}.} \draft{In \cite[\S6]{BI} four pairs or triples of known algebras are left undecided. The Nakayama automorphism up to conjugation is an isomorphism invariant, so algebras whose Nakayama automorphisms have different multisets of eigenvalues are not isomorphic. The computations below are exact unless we say they are done modulo a prime; the scripts are in \texttt{final1122/literature/} of \cite{repo}.}
\begin{itemize}
\item \draft{\emph{H.I and H.II} \cite[Question~6.7]{BI}. The Nakayama automorphisms are $(d,-d,-d,-d^{-3})$ for H.I and $(e,-e,ie,-e^{-3})$ for H.II. These multisets are never equal. Indeed, if they were, then the three distinct values $e,-e,ie$ would be the three values $d,-d,-d^{-3}$, so $e=\pm d$ and $d^4=\pm i$; but then the fourth eigenvalue $-e^{-3}$ of H.II would have to be the repeated value $-d$, which forces $d^4=\pm1$. So H.I and H.II are not isomorphic for any values of the parameters. For generic parameters they lie in $F_{66}$, over st091, and in $F_8$, over st012.}
\item \draft{\emph{Q and V} \cite[Question~6.2]{BI}. Both are dense in rigid maximal families over the stratum st074: Q in $F_{32}$ and V in $F_{31}$. The exact membership test (ideal membership over the function field of Q, for every permutation of the coordinates and every choice of roots) puts Q on no component of $F_{31}$, and symmetrically for V. Since the generic $\eta$ of st074 has distinct eigenvalues, an isomorphism from a generic member of Q would be a permutation times a diagonal matrix, and the diagonal torus fixes each component. So a generic member of Q is isomorphic to no member of V; we make no claim about special members. Separately, $F_{31}$ and $F_{32}$ lie in different classes up to Galois conjugation and Zhang twists by automorphisms (Table~\ref{tab:maximal}), so a generic member of Q is not even such a twist or a Galois conjugate of a member of V.}
\item \draft{\emph{The Ore extensions A1, A2 and A3} \cite[Question~6.5]{BI}. All three are dense in $F_{15}$, and they are the same family: in a basis diagonalizing $\eta$, A2 and A3 are literally A1 at linearly transformed parameters, $A_2(a,b,c,d)=A_1(c+b+pa,\,c+pb+a,\,c-(p+1)(a+b),\,d)$ with $p^2+p+1=0$, and $A_3$ is the same with $p$ replaced by $p^2$. This is an identity of relations, and the linear map of parameters is invertible, with determinant $3p^2-3\neq0$. So every member of A2 or A3 is equal, in this basis, to a member of A1, wherever both are defined. At the same values of the parameters they are not isomorphic for generic values: a Gr\"obner basis computation modulo a prime, at three random points, shows that there is no $g\in\GL_4$ with $(g\otimes g)R_{A_2}=R_{A_1}$, and likewise for A3.}
\item \draft{\emph{The Ore extensions E1 and E2} \cite[Question~6.6]{BI}. The Nakayama automorphism of E2 has a triple eigenvalue for all values of the parameter, and it lies in the stratum st125 of $\mathcal E$. That of E1 is $(-\zeta_9^8d,-\zeta_9^2d,-\zeta_9^5d,-d^{-3})$, whose first three eigenvalues are always distinct, so it never has a triple eigenvalue; for generic $d$ it lies in st045, where E1 is dense in $F_{14}$. So E1 and E2 are not isomorphic for any values of the parameters.}
\end{itemize}
\draft{Our data are also consistent with \cite[Remarks~6.3 and~6.4]{BI}. The six algebras $S_{d,i}$ have the same Nakayama automorphism $(1,1,-1,-1)$, in the stratum st129 of $\mathcal E$, which we have not computed. A direct test with $g\in C_\eta=\GL_2\times\GL_2$, by Gr\"obner bases modulo a prime at random points, suggests that each $S_{d,i}$ is isomorphic to members of every $S_{d,j}$ at other values of the parameters, but that no two of them are isomorphic at the same values. So Remark~6.3 of \cite{BI} appears to hold after a change of parameters. The algebras $F(0,-1,-1,2)(0,0,0,0)$ and OreExt S1$'$ are both dense in $F_3$, so their generic members are isomorphic to members of each other.}

\paragraph{Constructions.} \draft{A family built from a standard construction, such as an Ore extension or a normal extension of an algebra of dimension three, is not new in the sense that its members could have been written down before. What was not known is which choices of data give components of the moduli space, and for some constructions, such as skew Clifford algebras, very few examples had been written down explicitly.} \draft{Of the $72$ maximal families without a known algebra, $3$ are twists of known families ($F_{74}$, $F_{75}$, $F_{76}$, twists of $F_{73}$, which contains the central extension of type H). Of the remaining $69$, $47$ are Ore extensions of regular algebras of dimension three, $12$ have a normal element of degree one with regular quotient, and $3$ are skew Clifford algebras. A normal element of degree one with regular quotient is regular, and it becomes central after a Zhang twist by the inverse of its normalizing automorphism, so these $12$ families are twists of central extensions of algebras of dimension three. The remaining seven, $F_{23}$, $F_{54}$, $F_{55}$, $F_{71}$, $F_{72}$, $F_{83}$ and $F_{86}$, come from none of the constructions we checked; none of them has a domain certificate, and two of them are not certified regular. The absence of a domain certificate is not evidence of zero divisors.}

\section{The Nakayama automorphism up to twist}\label{sec:nakayama}

Zhang twists by automorphisms change the Nakayama automorphism but not the category of graded modules. In this section we ask how small the order of $\eta$ can be made by twisting. Subsection~\ref{sec:nak-general} works in any dimension, and Subsection~\ref{sec:nak-four} uses the classification in dimension four.

By a \emph{twist} of $A$ we mean an algebra obtained from $A$ by finitely many Zhang twists by graded automorphisms, each taken in the automorphism group of the algebra at that step. We do not consider general twisting systems; see \cite{II}. For an algebra $A$ we write $o(A)$ for the order of $\eta_A$ and $o_{\min}(A)$ for the minimum of $o(A')$ over all twists $A'$ of $A$.

\subsection{All dimensions}\label{sec:nak-general}
In this subsection $A$ is a Koszul AS-regular algebra of global dimension $d\ge2$ generated by $n$ elements of degree one, so that $A=D(\omega)$ for an $\eta$-twisted superpotential $\omega\in V^{\otimes d}$ \cite{DV07,BSW10,MS16}. Words, orbits under rotation, weights and the sets $S(\eta)$, $H_T$, $G_T$ are defined as in Sections~\ref{sec:strata} and~\ref{sec:homog}, with words of degree $d$ in $n$ letters, contents of size $d$, and $\Gm^n$ in place of $\Gm^4$. Lemma~\ref{lem:orbit-sum} holds with the same proof.

We use three facts, all from \cite{MS16}.
\begin{enumerate}
\item[(N1)] For a graded automorphism $\sigma$ we have $\sigma^{\otimes d}\omega=\hdet(\sigma)\,\omega$ \cite[Thm.~3.3]{MS16}, and $\sigma$ is an automorphism if and only if it preserves the line $\kk\omega$ \cite[Thm.~3.2]{MS16}. In particular a diagonal $t$ is an automorphism of $D(\omega)$ if and only if $t^{\cont(w)}$ takes the same value on every word $w$ in the support of $\omega$, and that value is $\hdet(t)$.
\item[(N2)] The Nakayama automorphism is central in $\Aut_{\mathrm{gr}}(A)$ \cite[Cor.~4.9]{MS16}, and $\hdet\eta_A=1$ \cite[Thm.~4.11]{MS16}, \cite{RRZ14}. (These are stated for $\nu_A$; they hold for $\eta_A=(-1)^{d+1}\nu_A$ because the scalar $(-1)^{d+1}$ is central, and its homological determinant is $(-1)^{(d+1)d}=1$.)
\item[(N3)] The Zhang twist $A^\sigma$, with $a*b=a\sigma^{|a|}(b)$, is again Koszul AS-regular, and $\eta_{A^\sigma}=\hdet(\sigma)^{-1}\sigma^d\eta_A$ \cite[Thm.~5.5]{MS16}. Its relation space is $(\sigma\otimes1)R=(1\otimes\sigma)^{-1}R$ \cite[Lemma~5.1]{MS16}; the two agree because $\sigma\otimes\sigma$ preserves $R$. (The convention of \cite{RRZ14} is the twist by $\sigma^{-1}$.)
\end{enumerate}
In particular twisting by a power $\eta_A^j$ gives $\eta\mapsto\eta^{dj+1}$, and twisting by a scalar does not change the algebra.

\begin{theorem}\label{thm:primes}
Let $A$ be a Koszul AS-regular algebra of global dimension $d$. Then $A$ has a twist $A'$ by a single automorphism such that $\eta_{A'}$ is semisimple of finite order, and every prime dividing $o(A')$ divides $d$.
\end{theorem}
\begin{proof}
\begin{enumerate}
\item Let $Z$ be the Zariski closure of $\{\eta^j:j\in\Z\}$ in $\Aut_{\mathrm{gr}}(A)$. It is a commutative algebraic group, central by (N2). In characteristic zero $Z=U\times D$ with $U$ unipotent and $D$ diagonalizable, and $D=D^0\times C$ with $D^0$ a torus and $C$ finite cyclic.
\item The homological determinant is a character of $\Aut_{\mathrm{gr}}(A)$ that is trivial on $\eta$, hence on $Z$. By (N3), twisting by $\tau\in Z$ gives $\eta_{A^\tau}=\tau^d\eta$.
\item Write $\eta=u\,s\,c\,c'$ with $u\in U$, $s\in D^0$, $c\in C$ of order divisible only by primes dividing $d$, and $c'\in C$ of order prime to $d$. The map $x\mapsto x^d$ is surjective on $U$ (logarithms), on $D^0$ (a torus is divisible) and on the prime-to-$d$ part of $C$. Choose $\tau\in Z$ with $\tau^d=(u\,s\,c')^{-1}$. Then $\eta_{A^\tau}=c$.\qedhere
\end{enumerate}
\end{proof}

For $d=4$ the order of $\eta$ can always be made a power of $2$. The next result bounds the exponent. For a set $S$ of weights let $e_S$ be the exponent of the torsion subgroup of $\Z^n/\Z S$.

\begin{theorem}\label{thm:bound}
Let $A=D(\omega)$ with $\eta$ diagonal, and let $S$ be the set of weights of the orbits that occur in $\omega$. Then $A$ has a twist $A'$ with $\eta_{A'}$ diagonal of order $\prod_{p\mid d}p^{k_p}$, where $p^{k_p}$ divides $e_S$ for every prime $p\mid d$. Moreover
\[
e_S\le H_{d,n}=(d^2-2d+2)^{n/2}.
\]
\end{theorem}
\begin{proof}
Put $\Lambda=\Z S$ and $\Lambda^{\mathrm{sat}}=\Q S\cap\Z^n$. Since $\Z^n/\Lambda^{\mathrm{sat}}$ is torsion-free, $\Lambda^{\mathrm{sat}}$ is a direct summand of $\Z^n$, and $\Lambda^{\mathrm{sat}}/\Lambda$ is the torsion subgroup of $\Z^n/\Lambda$.
\begin{enumerate}
\item \emph{Moving along a coset.} Let $G_S=\{t\in\Gm^n: t^{\wt(a)}\text{ is independent of }a\in S\}$. By (N1) its elements are automorphisms of $A$, and by (N3) twisting by $t\in G_S$ multiplies $\eta$ by $\pi(t)=\hdet(t)^{-1}t^d$. The proof of Proposition~\ref{prop:transitive} applies verbatim, with $4$ replaced by $d$, and shows that $\pi(G_S^0)=H_S^0=\{\chi:\chi|_{\Lambda^{\mathrm{sat}}}=1\}$. The support of $\omega$ is unchanged by these twists.
\item \emph{The minimal order on the coset.} Let $m$ be the order of the character $\eta|_{\Lambda^{\mathrm{sat}}}$. Choose a complement $\Z^n=\Lambda^{\mathrm{sat}}\oplus C$ and let $\eta_0$ agree with $\eta$ on $\Lambda^{\mathrm{sat}}$ and be trivial on $C$. Then $\eta_0\in\eta H_S^0$. Since $\eta_0$ is trivial on $C$ and its restriction to $\Lambda^{\mathrm{sat}}$ has order $m$, it has order exactly $m$, so step~1 gives a twist with Nakayama automorphism of order $m$.
\item \emph{The order of $\eta|_{\Lambda^{\mathrm{sat}}}$.} Since $\eta^a=1$ for every $a\in S$, the character $\eta$ is trivial on $\Lambda$. For $x\in\Lambda^{\mathrm{sat}}$ we have $e_Sx\in\Lambda$, so $\eta(x)^{e_S}=1$. Hence $m\mid e_S$.
\item \emph{Removing the other primes.} Write $m=m_dm'$, where $m_d$ is divisible only by primes dividing $d$ and $\gcd(m',d)=1$. Choose $e\equiv1\pmod d$ with $e\equiv0\pmod{m'}$. Twisting by a power of $\eta$ replaces $\eta$ by $\eta^e$, whose restriction to $\Lambda^{\mathrm{sat}}$ has order $m_d$, and step~2 brings it to a point of order $m_d$.
\item \emph{Hadamard.} Choose $S'\subseteq S$ of $r=\rk\Lambda$ linearly independent weights. Then $\Lambda^{\mathrm{sat}}/\Lambda$ is a quotient of $(\Q S'\cap\Z^n)/\Z S'$, whose order is the gcd of the $r\times r$ minors of the matrix with rows $S'$. So $e_S$ is at most the absolute value of any nonzero such minor, which by Hadamard's inequality is at most $\prod_{a\in S'}\|a\|$. A weight $a$ is the content of a primitive word of degree $\ell=|a|\le d$. If $\ell\ge2$ that word is not a power of one letter, so $a$ has at least two nonzero entries and $\|a\|^2\le(\ell-1)^2+1\le(d-1)^2+1$. If $\ell=1$ then $\|a\|=1$. Since $r\le n$ we get $e_S\le(d^2-2d+2)^{n/2}$.\qedhere
\end{enumerate}
\end{proof}

\begin{remark}\label{rem:bound-closed}
The same proof works with $S$ replaced by any set $T$ of weights with $\eta^a=1$ for all $a\in T$ and $\operatorname{supp}\omega\subseteq\Orb(T)$, for example $T=S(\eta)$; then the torus $G_T^0$ is used. The support gives the strongest bound, because a smaller set of weights gives a larger torus.
\end{remark}

Let $B(d)$ be the largest value of the $d$-primary part of $e_S$ over all sets $S$ of weights with $n=d$. Table~\ref{tab:hadamard} compares the bound of Theorem~\ref{thm:bound} with $B(d)$, which we computed by enumerating independent sets of weights for $d\le5$ (\texttt{bound.py}, \texttt{bound5.py}).

\begin{table}[ht]
\centering\small
\begin{tabular}{@{}rrrrll@{}}
\toprule
$d$ & weights & orbits & $H_{d,d}$ & bound from $H_{d,d}$ & $B(d)$\\
\midrule
$2$ & $3$ & $3$ & $2$ & $2$ & $1$\\
$3$ & $10$ & $11$ & $11.2$ & $3^2$ & $3^2$\\
$4$ & $41$ & $70$ & $100$ & $2^6$ & $2^5$\\
$5$ & $126$ & $629$ & $1.19\cdot10^3$ & $5^4$ & $5^3$\\
$6$ & $527$ & $7826$ & $1.76\cdot10^4$ & $2^{14}$, $3^8$ & ?\\
$7$ & & & $3.08\cdot10^5$ & $7^6$ & ?\\
$8$ & & & $6.25\cdot10^6$ & $2^{22}$ & ?\\
\bottomrule
\end{tabular}
\caption{The Hadamard bound of Theorem~\ref{thm:bound} for $n=d$ and the exact maximum $B(d)$ of the $d$-primary part of $e_S$. For $d=6$ random sets of six weights give $2^{10}$ and $3^6$.}\label{tab:hadamard}
\end{table}

\begin{remark}
\begin{enumerate}
\item For $d=2$ every $e_S$ is $1$, so every Koszul AS-regular algebra of dimension two twists to $\eta=1$. For example, the twist of $\kk[x,y]$ by $\operatorname{diag}(1,-1)$ is $\kk\langle x,y\rangle/(yx+xy)$, and $\eta$ changes from $-1$ to $1$.
\item The bound $k_p\le\tfrac d2\log_p(d^2-2d+2)$ grows like $d\log_pd$. It is sharp for $d=3$ and off by one for $d=4,5$. There are three sources of slack: the exponent of a torsion group can be much smaller than its order; weights are nonnegative and close to the direction $(1,\dots,1)$, so Hadamard's inequality is far from equality; and if $r=n$ and every weight in $S'$ has $|a|=d$, then $d$ divides the determinant.
\item The bound uses only linear algebra over $\Z$. It does not ask whether $S$ carries a regular domain. For $d=5$ the only weight sets with $5$-primary part $5^3$ are removed by monomial elimination (Lemma~\ref{lem:cascade}), so for domains of dimension five the true maximum may be smaller. For $d=4$ the maximum $2^5$ is attained only by stratum st023, and no regular algebra in it uses all four weights (Remark~\ref{rem:st023}).
\item The enumeration of closed weight sets needed for a stratum-level statement has $71$ sets for $d=3$, $10598$ for $d=4$ and $10\,089\,462$ ($93\,028$ up to $S_5$) for $d=5$. For $d\ge6$ it is out of reach by brute force.
\end{enumerate}
\end{remark}

\subsection{Dimension four}\label{sec:nak-four}
From now on $d=n=4$. We first record where $\eta$ can lie at all.

\begin{theorem}\label{thm:four-sets}
Assume the computations of Section~\ref{sec:results}. Let $A$ be a Koszul AS-regular domain of global dimension four with four generators, and let $\eta_1,\dots,\eta_4$ be the eigenvalues of $\eta_A$. After a permutation of the variables, $\eta^a=1$ for every weight $a$ in one of the following four sets:
\begin{center}
\begin{tabular}{lll}
rank $1$: & $(1,1,1,1)$ & \\
rank $2$: & $(2,0,1,1),\ (0,2,1,1)$ & (stratum st003)\\
rank $3$: & $(0,1,1,2),\ (1,2,1,0),\ (2,0,1,1)$ & (Caines, case 1; st045)\\
rank $3$: & $(0,1,1,2),\ (1,2,1,0),\ (3,0,1,0)$ & (Caines, case 2; st012)
\end{tabular}
\end{center}
Each of the four sets carries Koszul AS-regular domains.
\end{theorem}
\begin{proof}
By Proposition~\ref{prop:unipotent} and Lemma~\ref{lem:eta-invariant} we may assume that $\eta$ is diagonal. Then $S(\eta)$ is one of the \NumStrata{} closed sets of Proposition~\ref{prop:strata}. Of these, the finished strata whose fibre has no candidate component carry no AS-regular domain, by Corollary~\ref{cor:dead-global}. In particular, for every component excluded by its Hilbert series the generic dimension $\dim A_d$ exceeds $\binom{d+3}{3}$, so by semicontinuity no point of it has the Hilbert series of an AS-regular algebra. Each of the remaining $89$ closed sets ($72$ strata with a candidate component and $22$ unfinished strata, $5$ of them in both) contains one of the four sets up to $S_4$; this is a direct check (\texttt{classify/check\_four\_sets.py}). The skew polynomial rings $\kk_Q[x_1,\dots,x_4]$ realize the first set, and certified families on the strata st003, st045 and st012 realize the others.
\end{proof}

\begin{remark}
The condition is $\eta\in H_T=\{\eta:\eta^a=1,\ a\in T\}$, not $\eta\in H_T^0$, and $H_T$ can be disconnected. For example $\eta=\zeta_{32}^{(21,5,29,1)}$ (stratum st023) satisfies the conditions of the second rank-$3$ set without lying on the identity component.
\end{remark}

\subsubsection{The stratum-level bound}
For a branch $\eta_0H_T^0$ of a stratum put $\Lambda=\Z T$ and $\Lambda^{\mathrm{sat}}=\Q T\cap\Z^4$. Every $\eta$ in the branch has the same restriction to $\Lambda^{\mathrm{sat}}$, a character whose order $m$ we call the \emph{order of the branch}.

\begin{lemma}\label{lem:min-order}
Every finite-order point of a branch of order $m$ has order divisible by $m$, and some point has order exactly $m$.
\end{lemma}
\begin{proof}
If $\eta^j=1$ then the restriction to $\Lambda^{\mathrm{sat}}$ satisfies the same equation, so $m\mid j$. The second claim is step~2 of the proof of Theorem~\ref{thm:bound}.
\end{proof}

\begin{corollary}\label{cor:2power}
Let $A$ be a Koszul AS-regular algebra of global dimension four with four generators. Then $A$ has a twist $A'$ such that $\eta_{A'}$ is diagonal of order $2^k$ with $k\le5$. The twist uses only the unipotent twist of Proposition~\ref{prop:unipotent}, elements of $G_T^0$ and powers of $\eta_A$.

If $A$ is a domain then, up to permutation of the variables and Galois conjugation, $\eta_{A'}$ can be taken to be one of the $31$ values of Table~\ref{tab:2power-strata}. The numbers of strata with $k=0,1,2,3,4,5$ are $37$, $45$, $29$, $18$, $6$, $1$. For $28$ of the \NumStrata{} strata, every algebra in the stratum is a twist of a Calabi--Yau algebra.
\end{corollary}
\begin{proof}
\begin{enumerate}
\item By Proposition~\ref{prop:unipotent} we may assume that $\eta$ is diagonal, with $\omega$ supported on $\Orb(T)$ for $T=S(\eta)$.
\item By Theorem~\ref{thm:homog-body}, twisting by $G_T^0$ moves $\eta$ to any point of its branch, and by Lemma~\ref{lem:min-order} to a point of order exactly $m$.
\item Twisting by $\eta^j$ gives $\eta\mapsto\eta^{4j+1}$, so every exponent $e\equiv1\pmod4$ occurs. Write $m=2^kn'$ with $n'$ odd, and put $e=n'$ if $n'\equiv1\pmod4$ and $e=n'^2$ otherwise. Then $\eta^e$ has order $2^k$, and step~2 moves it to any point of order $2^k$ of its branch.
\item It remains to compute $m$ for every branch, a Smith normal form computation. Over all $10598$ closed weight sets and all their branches the $2$-part of $m$ is at most $2^5$. For domains only the \NumStrata{} strata of Proposition~\ref{prop:strata} occur. For each of them we take, among the points of order $2^k$ in the twisted branch, one with the fewest nontrivial coordinates, and then the lexicographically smallest up to $S_4$ and Galois. This gives Table~\ref{tab:2power-strata}.
\item A twist $A'$ is Calabi--Yau if and only if $\eta_{A'}=-1$ (Convention~\ref{conv:eta}). By (N3) the element $-\eta$ transforms under twisting exactly as $\eta$ does, so steps~2--4 apply to $-\eta$, with the branch $-\eta_0H_T^0$ and the order of $-\eta$ on $\Lambda^{\mathrm{sat}}$. This order is odd for exactly $28$ strata \cite{repo}, and for those steps~2--3 give a twist with $-\eta_{A'}=1$.\qedhere
\end{enumerate}
\end{proof}

\begin{table}[ht]
\centering\small
\renewcommand{\arraystretch}{1.15}
\begin{tabular}{@{}cll@{}}
\toprule
$2^k$ & $\eta'=(\zeta_{2^k}^{f_1},\dots,\zeta_{2^k}^{f_4})$, exponents $(f_1,f_2,f_3,f_4)$ & strata\\
\midrule
$1$ & $(0,0,0,0)$ & 37\\
$2$ & $(0,0,0,1)$, $(0,0,1,1)$, $(0,1,1,1)$, $(1,1,1,1)$ & 16, 14, 5, 10\\
$4$ & $(0,0,1,2)$, $(0,1,1,2)$, $(0,1,1,3)$, $(0,1,2,2)$, $(0,1,2,3)$, & 6, 2, 1, 1, 3,\\
    & $(1,1,1,1)$, $(1,1,1,3)$, $(1,1,2,3)$, $(1,1,3,3)$ & 8, 4, 1, 3\\
$8$ & $(0,1,2,5)$, $(0,1,5,6)$, $(1,1,1,5)$, $(1,1,3,5)$, $(1,1,3,7)$, & 2, 2, 3, 1, 1,\\
    & $(1,1,5,5)$, $(1,1,5,7)$, $(1,2,3,5)$, $(1,2,3,7)$, $(1,3,5,7)$ & 5, 1, 1, 1, 1\\
$16$ & $(1,1,5,9)$, $(1,1,5,13)$, $(1,1,9,13)$, $(1,3,5,9)$, $(1,3,9,13)$, $(1,5,9,13)$ & 1 each\\
$32$ & $(1,5,21,29)$ & 1\\
\bottomrule
\end{tabular}
\caption{The $31$ values of $\eta'$ in Corollary~\ref{cor:2power}, up to permutation of the exponents and multiplication of all of them by a unit modulo $2^k$ (Galois). The last column counts the strata giving each value; in total \NumStrata.}\label{tab:2power-strata}
\end{table}

\begin{remark}\label{rem:st023}
The value $k$ of Corollary~\ref{cor:2power} depends only on $S(\eta)$. It is an upper bound for $o_{\min}(A)$, not an invariant of $A$, for two reasons. First, $\omega$ may use only some of the weights of $T$, and then the larger torus of Theorem~\ref{thm:bound} acts. Second, $\Aut(A)$ may contain automorphisms that are not diagonal in any eigenbasis of $\eta$, which happens only when $\eta$ has a repeated eigenvalue. For example, the only stratum with $k=5$ is st023, with $T=\{(0,0,1,3),(0,1,2,1),(1,2,0,1),(3,0,0,1)\}$, $\Z^4/\Z T\cong\Z/32$ and $\eta=\zeta_{32}^{(21,5,29,1)}$. It contains four regular families, all rigid and certified as Ore extensions. All four have $\omega$ supported on the three weights other than $(0,0,1,3)$, a configuration of Caines' second case. Each is an Ore extension $B[x_4;\tau]$ with $\tau=\operatorname{diag}(-\zeta_{32}^{11},\zeta_{32}^{11},-\zeta_{32}^{3})$ up to signs, and twisting by $\operatorname{diag}(1,1,1,\lambda)$ brings $\tau$, and $\eta$, to order $4$.
\end{remark}

\subsubsection{Minimal orders}
The computations behind the next result were done for $-\eta$, which is the Nakayama automorphism as normalized in \cite{MS16}. The following lemma transfers them.

\begin{lemma}\label{lem:sign}
Let $A$ be as in Corollary~\ref{cor:2power}, and let $o^-_{\min}(A)$ be the minimal order of $-\eta_{A'}$ over the twists $A'$ of $A$. If $o_{\min}(A)\ge4$ or $o^-_{\min}(A)\ge4$, then $o_{\min}(A)=o^-_{\min}(A)$. Otherwise both are at most $2$. Moreover, if $x$ has order $2^k$ with $k\ge2$, then so has $-x$.
\end{lemma}
\begin{proof}
If $x$ has order $2^k$ with $k\ge2$, some coordinate has order $2^k$, and changing its sign does not change its order; the other coordinates of $-x$ have order dividing $2^k$. Let $R$ be the set of Nakayama automorphisms of twists of $A$. Both $R$ and $-R$ are closed under $x\mapsto x^{4j+1}$, since $(-x)^{4j+1}=-x^{4j+1}$. By the argument of step~3 of Corollary~\ref{cor:2power}, the minimal order on each of them is a power of $2$. Suppose the minimum on $R$ is $2^k$ with $k\ge2$, attained at $x$. Then $-x$ has order $2^k$, so the minimum on $-R$ is at most $2^k$. If it were $2^{k'}<2^k$, attained at $y$, then $-y\in R$ would have order $2^{k'}$ if $k'\ge2$, and order at most $2$ if $k'\le1$; both contradict minimality. The argument is symmetric in $R$ and $-R$.
\end{proof}

We say $A$ is \emph{twist-minimal} if $o(A)=o_{\min}(A)<\infty$. A value $v\in\mu_{2^k}^4$ is \emph{a priori possible} if it satisfies:
\begin{enumerate}
\item[(F1)] $S(v)$ is one of the \NumStrata{} closed sets of Proposition~\ref{prop:strata};
\item[(F2)] the order of $v$ equals the $2$-part of the order of the branch of $S(v)$ containing $v$.
\end{enumerate}

\begin{lemma}\label{lem:F1F2}
If $A$ is a twist-minimal Koszul AS-regular domain with $\eta_A$ diagonal, then $\eta_A$ is a priori possible, and $o(A)$ is a power of $2$.
\end{lemma}
\begin{proof}
Condition (F1) is Proposition~\ref{prop:strata}. For (F2), let $T'=S(\eta_A)$ and let $m'$ be the order of its branch. Since $\operatorname{supp}\omega\subseteq\Orb(T')$, the torus $G_{T'}^0$ and the powers of $\eta$ act on $A$, and steps~2--3 of the proof of Corollary~\ref{cor:2power} give $o_{\min}(A)\le2^{v_2(m')}$. By Lemma~\ref{lem:min-order}, the integer $m'$ divides $o(A)$. Twist-minimality forces $o(A)=m'=2^{v_2(m')}$.
\end{proof}

A direct enumeration of $\mu_q^4$ for $q\mid32$, up to $S_4$ and Galois, shows that the a priori possible values of order at least $4$ are exactly the $28$ values of Table~\ref{tab:2power-min}. By Lemma~\ref{lem:sign} the same $28$ values arise for $-\eta$.

We call a stratum \emph{finished} if the decomposition of its fibre is complete, that is, if it is not in $\mathcal E$ (Table~\ref{tab:excluded}). The families of a finished stratum are the irreducible components of its fibre. A \emph{general member} of a family is a point outside a proper closed subset.

\begin{corollary}\label{cor:2power-min}
Assume the classification of Section~\ref{sec:results}. Let $A$ be a Koszul AS-regular domain of global dimension four with four generators. All statements are up to $S_4$ and Galois, and refer to Table~\ref{tab:2power-min}.
\begin{enumerate}
\item \textup{(Realization.)} Each of the seven values of order at least $4$ marked \emph{certified} is $\eta_W$ for a Koszul AS-regular domain $W$ (from the witness in the table) with $o_{\min}(W)=o(W)$. Their orders are $4,4,4,4,4,4,8$. Every value in $\{\pm1\}^4$ is $\eta_W$ for a Koszul AS-regular domain $W$.
\item \textup{(Exclusion.)} Let $A'$ be a twist-minimal twist of $A$ with $\eta_{A'}$ diagonal of order at least $4$. If $\eta_{A'}$ is marked \emph{excluded}, then $A'$ is not a general member of its family. If it is marked excluded without ${}^\dagger$, then no such $A'$ exists.
\item \textup{(Bound.)} If $A$ is a general member of a family of a finished stratum, then $o_{\min}(A)\in\{1,2,4,8\}$, and if $o_{\min}(A)\ge4$ the value of $\eta$ at a twist-minimal twist is one of the seven certified values. The values marked \emph{open} lie in the unfinished strata st111, st127, st128, st130 and st131.
\end{enumerate}
In particular no Koszul AS-regular domain in a general member of a family of a finished stratum has $o_{\min}=16$ or $32$.
\end{corollary}

The proof rests on three lemmas.

\begin{lemma}[closure]\label{lem:closure}
Let $G\subseteq\Aut(A)$ be an abelian subgroup containing the scalars, and suppose that $\Aut(A^g)\subseteq G$ for every $g\in G$. Then every twist of $A$ is isomorphic to $A^g$ for some $g\in G$, and
\[
o_{\min}(A)=\min_{g\in G}\ \operatorname{ord}\bigl(\hdet(g)^{-1}g^4\eta_A\bigr).
\]
\end{lemma}
\begin{proof}
If $g\in G$ and $h\in\Aut(A^g)\subseteq G$, then $gh=hg\in\Aut(A)$. Twisting $A^g$ by $h$ gives $a*'b=a*_gh^{|a|}(b)=a\,(gh)^{|a|}(b)$, so $(A^g)^h=A^{gh}$. Induction on the number of twists and (N3) give the claim.
\end{proof}

When $G=G_{\mathrm{diag}}(S)$ is the group of diagonal automorphisms of $D(\omega)$ for $\omega$ with support $S$ (see (N1)), the minimum in Lemma~\ref{lem:closure} is a finite computation. The set $\{\hdet(g)^{-1}g^4\eta\}$ is a union of cosets of $H_S^0$, one for each component of $G$, and by Lemma~\ref{lem:min-order} the minimal order on each coset is the order of its restriction to $\Lambda_S^{\mathrm{sat}}$.

\begin{lemma}[specialization]\label{lem:special}
Let $\mathcal F$ be a family on which $\eta$ is constant and diagonal in a fixed basis, and let $S$ be the support of its general member. Then every member $A_c$ of $\mathcal F$ has $G_{\mathrm{diag}}(S)\subseteq\Aut(A_c)$. Consequently $o_{\min}(A_c)$ is at most the minimum over $G_{\mathrm{diag}}(S)$ in Lemma~\ref{lem:closure}.
\end{lemma}
\begin{proof}
The support of $\omega_c$ is contained in $S$, and condition (N1) is inherited by subsets of the support.
\end{proof}

\begin{lemma}[twisted automorphisms]\label{lem:twaut}
Let $g\in\Aut(A)$. Then $\sigma\in\Aut(A^g)$ if and only if $\sigma\otimes g\sigma g^{-1}$ preserves the relation space $R$ of $A$.
\end{lemma}
\begin{proof}
By (N3) the relation space of $A^g$ is $\Delta^{-1}R$ with $\Delta=1\otimes g$, and $\Delta(\sigma\otimes\sigma)\Delta^{-1}=\sigma\otimes g\sigma g^{-1}$.
\end{proof}

\begin{proof}[Proof of Corollary~\ref{cor:2power-min}]
The computations were done for $-\eta$ (see \cite{repo}); by Lemma~\ref{lem:sign} the minimal orders agree whenever one of them is at least $4$, and both are at most $2$ otherwise. The values of order at least $4$ in Table~\ref{tab:2power-min} are the negatives of the computed ones.

\emph{(1) Realization.} Each witness $W$ is rigid (moduli dimension $0$) and certified regular. At the point used in each computation the $C_\eta$-orbit has dimension equal to the dimension of the component; this was checked at each witness point, with the same specialization, and the stabilizer dimension agrees with the Lie algebra of $\Aut(W)\cap C(\eta)$ computed independently \cite{repo}. The component is irreducible and $C_\eta$-stable (Lemma~\ref{lem:centralizer-stable}), so this orbit is open and dense, and the point is isomorphic to every general member. For witnesses from strata of rank less than $4$ the stratum parameter is set to $1$; by Theorem~\ref{thm:homog-body} this point is a twist of the generic member. We apply Lemma~\ref{lem:closure} with the following $G$. In each case the hypothesis $\Aut(W^g)\subseteq G$ is checked by a Gr\"obner basis computation over $\Q(\zeta_M)$, using Lemma~\ref{lem:twaut} and (N2).
\begin{itemize}
\item[\textup{[F]}] $G=G_{\mathrm{diag}}(S)$ with $S$ of rank $4$, so that $G$ is finite modulo scalars. For each of its elements every point of $\{\sigma\in C(\eta_{W^g}):\sigma\otimes g\sigma g^{-1}\text{ preserves }R\}$ is diagonal: each off-diagonal entry $u$ satisfies $1\in I+(uv-1)$.
\item[\textup{[P]}] $G=G_{\mathrm{diag}}(S)$ with $S$ of rank $3$, so $G$ is a finite union of cosets $\theta\lambda(\Gm)$ times the scalars. We write $g=\theta\lambda(s)$ with $s$ a Laurent variable and impose $(\eta'_i(s)-\eta'_j(s))\sigma_{ij}=0$, which is valid by (N2) and accounts for eigenvalue collisions. Then $1\in I+(uv-1)$ in $\Q(\zeta_M)[s^{\pm1},\sigma,\det^{-1},v]$, so no value of $s$ admits a non-diagonal automorphism.
\item[\textup{[A]}] For st108\_2211\_2 the group $\Aut(W)$ is finite modulo scalars: $32$ elements of determinant $1$, computed explicitly. It is abelian, $\Aut(W^g)=\Aut(W)$ for all $g$, and all $32$ twisted Nakayama automorphisms $\hdet(g)^{-1}g^4\eta$ have order $4$.
\end{itemize}
For the witness st104\_2211\_19, whose pipeline basis has a repeated eigenvalue, $S$ is the support in an eigenbasis of the maximal torus of $\Aut(W)$. That torus was computed from the Lie algebra of $\Aut(W)\cap C(\eta)$, whose dimension equals $5-\rk S$. In every case the minimum of Lemma~\ref{lem:closure} equals the order of the value, so $o_{\min}(W)=o(W)$. If $o_{\min}(W)=m$, then every point of order $m$ of every coset in Lemma~\ref{lem:closure} is $\eta_{W'}$ for a twist $W'$ of $W$, by twisting with $G^0$ as in step~1 of Theorem~\ref{thm:bound}, and $W'$ is twist-minimal. The table lists all these values. For the values $(0,1,1,3)$ and $(1,1,2,3)$ the witness is again st104\_2211\_19: the [P$^*$] computation shows $\Aut(W^g)\subseteq G$ for all $g\in G$, so $o_{\min}(W)=4$ by Lemma~\ref{lem:closure}. This is a lower bound, not only a twist of order $4$. Its single coset contains points of order $4$ with all four values $(0,0,1,2)$, $(0,1,1,3)$, $(0,1,2,2)$ and $(1,1,2,3)$. For each of the seven values the witness, its specialized parameters, the method and the logs are listed in a manifest in \cite{repo}.

Each witness is a domain, and hence so is each of its Zhang twists \cite{Zhang96}. At the manifest points, st077\_21111\_2 and st103\_1212\_4 are Ore extensions of regular algebras of dimension $3$, hence noetherian domains. For st104\_2211\_19, st106\_2211\_1, st108\_2211\_2 and st109\_2211\_7, the normal-element degeneration of Section~\ref{sec:NE}, computed at the manifest point, is an Ore extension $B[z;\tau]$ of a regular algebra of dimension $3$. This is a noetherian domain, so the witness is a noetherian domain by Lemma~\ref{lem:filtration}. For st074\_220110\_5 the relations at $s=1$ are, with $\zeta=i$ and nonzero monomials $a$, $b$, $d$ in the parameters,
\begin{gather*}
x_1x_4=i\,x_4x_1,\quad x_2^2+d\,x_3^2=0,\quad x_1x_2=-ia\,x_3x_4,\\
x_1x_3=-b\,x_2x_4,\quad x_2x_1=-ia\,x_4x_3,\quad x_3x_1=b\,x_4x_2.
\end{gather*}
Let $C$ be the subalgebra generated by $x_1,x_4$, a quantum plane, and $B$ the subalgebra generated by $W=\langle x_2,x_3\rangle$, a quotient of $\kk\langle x_2,x_3\rangle/(x_2^2+dx_3^2)\cong \kk_{-1}[u,v]$. The last four relations read $x_1w=\varphi(w)x_4$ and $x_4w=\psi^{-1}(w)x_1$ for invertible linear maps $\varphi,\psi$ of $W$. So moving $x_1$ or $x_4$ to the right past $b\in B_n$ gives $\theta(b)x_{\pi(i)}$, with $\theta$ a bijection of $B_n$ and $\pi$ the identity or the transposition of $x_1$ and $x_4$, according to the parity of $n$. Hence $A=B\cdot C$, and since $H_{\kk_{-1}[u,v]}H_C=(1-t)^{-4}=H_A$, the multiplication map $\kk_{-1}[u,v]\otimes C\to A$ is bijective, and $B\cong \kk_{-1}[u,v]$. The relations are homogeneous for the $\Z^2$-grading by $B$-degree and $C$-degree. For bihomogeneous $f=\sum_mb_mm$ and $g=\sum_{m'}b'_{m'}m'$, with $b_m,b'_{m'}\in B$ and $m,m'$ monomials in $x_1,x_4$, the product $fg$ is $\sum b_m\theta(b'_{m'})\pi(m)m'$ up to nonzero scalars. Taking the lexicographically leading $\pi(m)$ and $m'$, the leading coefficient is $b_{m_0}\theta(b'_{m'_0})\ne0$, since $B$ is a domain and $\theta$ is injective. So $A$ is a domain, and the same argument applies to every member of the family with $s,a,b,d\ne0$. Independently, the same computation [P$^*$] for the eight families st106\_2211\_1--4 and st109\_2211\_7--10 shows that every automorphism of every twist is diagonal in the adapted basis, so $o_{\min}=4$ for each, and their own diagonal twists reach $(1,1,2,3)$ and $(0,1,1,3)$ respectively. For the values in $\{\pm1\}^4$, the three with an even number of entries $-1$ are realized by skew polynomial rings with $q_{ij}=\pm1$: all $q_{ij}=1$, only $q_{12}=-1$, and $q_{12}=q_{34}=-1$. These are noetherian domains. The two others are realized by st070\_21111\_3 and st069\_21111\_2, whose degenerations for the weights $(1,0,0,0)$ and $(1,1,0,0)$ are Ore extensions of regular algebras of dimension $3$, so they are noetherian domains by Lemma~\ref{lem:filtration}. The set $\{\pm1\}^4$ is closed under $\eta\mapsto-\eta$, so the sign convention does not matter here.

\emph{(2) Exclusion.} Let $v$ be marked excluded and let $T'=S(v)$, a finished stratum. An algebra with $\eta=v$ is a point of the fibre of $T'$ over $v$. By Theorem~\ref{thm:homog-body}, each component of that fibre is a twist of a family of $T'$, and twisting does not change $o_{\min}$. The table lists the families of $T'$ and the order to which their general member twists, which is smaller than $\operatorname{ord}v$ in every case. If the family has no repeated eigenvalue of $\eta$ in the pipeline basis, Lemma~\ref{lem:special} applies to every member, so no member is twist-minimal with value $v$. For the families marked ${}^\dagger$ the lower order uses a maximal torus of the general member that is not diagonal in the pipeline basis. For the rigid families it was computed at an explicit point, and an orbit-dimension computation shows that this point lies in the dense $C_\eta$-orbit of the family, so the torus exists for every member of that orbit. Families with moduli whose diagonal twists already reach a lower order do not need the torus, by Lemma~\ref{lem:special}. For the two remaining families with moduli, st095\_2211\_7 and st100\_222\_8, the Lie algebra of $\Aut\cap C_\eta$, its eigenbasis and the support of the superpotential in that eigenbasis were computed over the function field of the family. They agree with those at a random point, and they specialize to every member of the dense open subset where the eigenbasis matrix and its inverse are defined. The minimal-order computation uses only this support and $\eta$. So in all cases the conclusion holds for general members. Four excluded values (st033, st035, st036, st059) have no family at all.

\emph{(3) Bound.} Every row of order at least $4$ is certified, excluded or open, and the open rows are those whose stratum is unfinished and that have no witness. Every row of order $16$ or $32$ lies in a finished stratum and is excluded.
\end{proof}

\begin{table}[ht]
\centering\scriptsize
\renewcommand{\arraystretch}{1.12}
\setlength{\tabcolsep}{4pt}
\begin{tabular}{@{}llrll@{}}
\toprule
$\eta'$ exponents & $S(\eta')$ & fam. & status & witness or reason\\
\midrule
\multicolumn{5}{@{}l}{\emph{Order $4$:} $\eta'=\operatorname{diag}(i^{f_1},\dots,i^{f_4})$}\\[2pt]
$(0,0,1,2)$ & st108 & 52 (52) & certified & st108\_2211\_2 [A]; NE\\
$(0,1,1,2)$ & st100 & -- & excluded$^\dagger$ & st100: 3 families $\to$ order $\le2$\\
$(0,1,1,3)$ & st109 & 48 (48) & certified & st104\_2211\_19, st109\_2211\_7 [P$^*$]; NE\\
$(0,1,2,2)$ & st105 & 52 (52) & certified & st104\_2211\_19 [P$^*$]; NE\\
$(0,1,2,3)$ & st101 & 24 (15) & certified & st074\_220110\_5 [P]; known\\
$(1,1,1,1)$ & st134$^\circ$ & 5 (5) & certified & st077\_21111\_2 [F]; QGB\\
$(1,1,1,3)$ & st131$^\circ$ & -- & open & stratum unfinished\\
$(1,1,2,3)$ & st106 & 48 (48) & certified & st104\_2211\_19, st106\_2211\_1 [P$^*$]; NE\\
$(1,1,3,3)$ & st130$^\circ$ & -- & open & stratum unfinished\\
\midrule
\multicolumn{5}{@{}l}{\emph{Order $8$:} $\eta'=\operatorname{diag}(\zeta_8^{f_1},\dots,\zeta_8^{f_4})$}\\[2pt]
$(0,1,2,5)$ & st028 & -- & excluded & st028: 3 families $\to$ order $\le2$\\
$(0,1,5,6)$ & st029 & -- & excluded & st029: 2 families $\to$ order $\le2$\\
$(1,1,1,5)$ & st127$^\circ$ & -- & open & stratum unfinished\\
$(1,1,3,5)$ & st110 & -- & excluded$^\dagger$ & st110: 4 (+1) families $\to$ order $\le4$\\
$(1,1,3,7)$ & st089 & -- & excluded & st089: 2 families $\to$ order $\le2$\\
$(1,1,5,5)$ & st128$^\circ$ & -- & open & stratum unfinished\\
$(1,1,5,7)$ & st111$^\circ$ & -- & open & stratum unfinished\\
$(1,2,3,5)$ & st035 & -- & excluded & no families\\
$(1,2,3,7)$ & st036 & -- & excluded & no families\\
$(1,2,4,5)$ & st025 & -- & excluded & st025: 2 families $\to$ order $\le2$\\
$(1,3,5,7)$ & st103 & 4 (4) & certified & st103\_1212\_4 [F]; QGB\\
$(1,4,5,6)$ & st024 & -- & excluded & st024: 3 families $\to$ order $\le2$\\
\midrule
\multicolumn{5}{@{}l}{\emph{Order $16$:} $\eta'=\operatorname{diag}(\zeta_{16}^{f_1},\dots,\zeta_{16}^{f_4})$}\\[2pt]
$(1,1,5,9)$ & st095 & -- & excluded$^\dagger$ & st095: 5 (+3) families $\to$ order $\le2$\\
$(1,1,5,13)$ & st104 & -- & excluded$^\dagger$ & st104: 4 families $\to(0,1,2,2)$\\
$(1,1,9,13)$ & st096 & -- & excluded$^\dagger$ & st096: 8 (+3) families $\to$ order $\le2$\\
$(1,3,5,9)$ & st033 & -- & excluded & no families\\
$(1,3,9,13)$ & st059 & -- & excluded & no families\\
$(1,5,9,13)$ & st102 & -- & excluded & st102: 16 families $\to(0,1,2,2)$\\
\midrule
\multicolumn{5}{@{}l}{\emph{Order $32$:} $\eta'=\operatorname{diag}(\zeta_{32}^{f_1},\dots,\zeta_{32}^{f_4})$}\\[2pt]
$(1,5,21,29)$ & st023 & -- & excluded & st023: 4 families $\to(0,1,2,2)$\\
\bottomrule
\end{tabular}
\caption{The $28$ a priori possible values of $\eta$ of order at least $4$ after twisting, for Koszul AS-regular domains of dimension four, up to $S_4$ and Galois. The second column gives the stratum $S(\eta')$ of the value itself, and ${}^\circ$ marks an unfinished stratum. The column ``fam.'' gives the number of regular components (and families) whose general member reaches this value at its minimal diagonal or torus order; a component can reach several values, and these numbers are upper bounds on $o_{\min}$, certified equal for the witnesses and the eight [P$^*$] families of the proof. The status is as in Corollary~\ref{cor:2power-min}, and ${}^\dagger$ means the exclusion uses a maximal torus that is not diagonal in the pipeline basis, so it is proved for general members only (by a dense-orbit computation for rigid families, and over the function field for st095 and st100); ``(+$k$)'' counts components rerun after a timeout. The witness certificates are [F] finite set of twists, [P] one-parameter set of twists, [A] finite abelian automorphism group; $^*$ in an eigenbasis of the maximal torus of $\Aut(W)$ (a second witness for $(0,1,2,2)$ is st012\_111111\_2 [P], an Ore extension). After the semicolon comes the regularity certificate: QGB, Ore, NE (normal element), QC (skew Clifford), known (contains a known algebra). Data of 21 November 2026.}\label{tab:2power-min}
\end{table}

\begin{remark}
\begin{enumerate}
\item Of the $451$ regular components (\NumCertified{} families), the general member of $256$ ($248$ families) twists to a Calabi--Yau algebra ($\eta=-1$), and that of $361$ ($345$ families) to order at most $2$. The remaining $90$ ($81$ families) twist to certified values of order $4$ ($86$) and $8$ ($4$).
\item Some certified values lie in unfinished strata, and are realized by twists of algebras from finished strata. For example $\eta=\zeta_4\cdot1$ is reached from st077\_21111\_2, so st134 contains regular algebras.
\item Only the general member of each family was computed, at a random point for families with moduli. The witnesses are rigid, so part~(1) of Corollary~\ref{cor:2power-min} is exact.
\item The components \texttt{st095\_2211\_9} (order $1$) and \texttt{st096\_2211\_20}, \texttt{\_21} (order $2$) of Table~\ref{tab:unresolved} lie in finished strata and are counted in~(1). The family $F_{91}$ (\texttt{st117\_222\_2}) twists to order at most $4$, with the certified value $(1,1,1,1)$. So no exclusion changes.
\end{enumerate}
\end{remark}

\section{Open problems}\label{sec:open}
\begin{enumerate}
\item Finish the combinations in $\mathcal{E}$, in particular the strata with scalar $\eta$.
\item Finish the completeness checks for the strata of $\mathcal U$.
\item Certify the remaining \NumMaximalUncert{} maximal families, and decide the special members.
\item Is the regular locus of a family open? Is there a degree bound for Koszulity given the Hilbert series of $A$ and of $A^!$ and the Frobenius property?
\item Decide whether \texttt{st120\_222\_6} lies in a larger family, and classify the three unclassified components over strata of $\mathcal E$.
\item Compute $B(d)$ for $d\ge6$, and find a better bound than Theorem~\ref{thm:bound}. Is there a formula for the sequence $1,3^2,2^5,5^3,\dots$?
\item Decide the five open values of Corollary~\ref{cor:2power-min}. Is $8$ the largest minimal order in dimension four? What is the largest minimal order of the Nakayama automorphism of a regular domain in dimension $d$?
\item Dimension five: do $5$ generators imply Koszul?; the domain property; a replacement for Proposition~\ref{prop:duality}; enumeration of strata up to $S_5$.
\end{enumerate}

\section*{Acknowledgements}
Much of the work for this paper was done with the AI system Claude, developed by Anthropic. It was used in two ways:
\begin{itemize}
\item as a coding assistant (Claude Code), which wrote and ran most of the Magma, Macaulay2 and Python code of the computation, kept its logs, and organized the data in \cite{repo};
\item as a chat assistant, which helped to check arguments, suggested several of the proofs, and drafted parts of the text.
\end{itemize}
The mathematical arguments were checked by the author; the computational claims were checked by the independent reruns and cross-checks described in Appendix~\ref{app:software}. The author is responsible for any remaining errors.

\draft{The author thanks Vishal Bhatoy, F\'elix LaRoche and Ravali Nookala for the joint work \cite{BILN} and the theses \cite{BhatoyThesis,NookalaThesis}, which collected the known families on which this classification builds, and in particular F\'elix LaRoche, who as an undergraduate wrote the code there for computing Hochschild cohomology; Ravali Nookala and Brent Pym for the collaborations \cite{IN} and \cite{IP}; and Chandrashekar Iyer, whose thesis \cite{Iyer} on the Hochschild cohomology of Beilinson algebras is the basis of \cite{II}.}

The author was supported by a Discovery Grant from the Natural Sciences and Engineering Research Council of Canada (NSERC). This research was enabled in part by computing resources provided by the Digital Research Alliance of Canada (alliancecan.ca), on the clusters fir, nibi, rorqual and trillium.

\appendix
\section{Software, certificates and verification}\label{app:software}
The computation runs in stages, listed in Table~\ref{tab:stages}. All code, logs and data are in \cite{repo}; the tables of the paper are generated from the data by \texttt{make\_paper\_data.py} and \texttt{make\_paper\_summary.py}.

\begin{table}[ht]
\centering\small
\begin{tabular}{@{}lp{5.2cm}p{5.8cm}@{}}
\toprule
stage & content & field and exactness\\
\midrule
A & the \NumStrata{} strata: closed weight sets and branches (\texttt{strata.py}) & combinatorics, exact\\
B & decomposition of the generic fibre of each branch, by rank combination (Magma; Macaulay2 by modular interpolation over the primitive roots, with Chinese remaindering and rational reconstruction) & exact over $\Q(\zeta_N)$: Gr\"obner bases over $K$, primality by the reduction lemma, covering certificate $I:P_1^\infty:\cdots=(1)$; for the strata of $\mathcal U$ only a covering modulo primes\\
C & generic point, rank $6$, Hilbert series to degree $8$, moduli & exact over $F_t$\\
K & $H_{A^!}=(1+t)^4$, Frobenius, QGB implies Koszul & exact\\
KS & Kodaira--Spencer component test (Section~\ref{sec:maximal}) & exact, at the generic point or at an exact point with random integer values ($24$ candidates); for five maximal families ($F_{83}$--$F_{86}$, $F_{91}$) the latter is the maximality certificate of Remark~\ref{rem:KS-verdicts}, for the others a comparison of rank and family dimension\\
Ob & order-$2$ obstruction certificates & exact, with an independent verifier\\
R, NE, QC, KM & Ore extensions and degenerations, normal elements, skew Clifford, Koszul complex at a point & exact\\
DOM & Ore degenerations at a point (Section~\ref{sec:DOM}) and domain certificates at the generic point (Section~\ref{sec:domains}) & exact\\
2G & two-generator test on the stage-B prime ideal & exact\\
GL & bi-Galois test of \cite{HNVVW} (Section~\ref{sec:GL}) & a proof of non-regularity if $1$ appears over the exact field; here over $\mathbb F_p$, a screen, with no hits\\
I & isomorphism, up to permutation and Galois & exact at the generic point\\
U, Ug & closure links (Section~\ref{sec:nonmaximal}) & exact at the generic point\\
\S\ref{sec:nakayama} & minimal orders up to twist; witness manifest & exact\\
\bottomrule
\end{tabular}
\caption{The stages of the computation.}\label{tab:stages}
\end{table}

\paragraph{Independent cross-checks.}
\begin{itemize}
\item The Magma and Macaulay2 decompositions of stage~B gave identical components where both were run (st076, st090, st102), and the computation at the torsion point agreed with the computation with $s$ as a variable on st073, st076, st090, st099 and st112.
\item The obstruction certificates are verified by Macaulay2 from the certificate files alone.
\item The Kodaira--Spencer rank equals the family dimension for all $436$ candidates with a verdict at the generic point, except the four obstructed rigid families of Proposition~\ref{prop:obstructed} (rank $1$, family dimension $0$).
\item The $63$ closure links of Lemma~\ref{lem:centralizer} agree with tests at random points.
\item Known algebras are found by membership tests in the expected families.
\item The relations of Appendix~\ref{app:relations} were checked in two ways. \emph{Exactly:} for each family printed with the parameters $p_k$, $s_j$, $u_j$, the six relations as printed (from the text file \texttt{maximal\_relations.txt} in \cite{repo}) were read over the field of definition of the generic point, with these parameters as indeterminates. Magma verified that they have rank $6$ and that, stacked with the certified generic relation matrix of the family, they still have rank $6$. So the printed row space is the certified generic one. For each family printed in normal form, Magma verified that the certified generic point and the normal form have the same canonical form, so that they differ by an explicit element of $\GL_4$ over the function field, and that the coordinates of the normal form are algebraically independent functions of the parameters, so that the normal form is generic on the family. Changing one printed coefficient raises the rank to $7$ (\texttt{classify/make\_relcheck\_exact.py}). \emph{Independently of the pipeline:} a randomized test over finite fields, from the printed text alone (\texttt{classify/check\_appendix\_relations.py}). At three random points modulo a prime $p\equiv1\pmod N$, it checks that $\dim A_d=\binom{d+3}{3}$ for $2\le d\le5$, that $W_4=RVV\cap VRV\cap VVR$ is one-dimensional, and that its generator is $\eta$-twisted for the $\eta$ printed in the header. All \NumMaximal{} families pass both checks. The \LaTeX{} of the appendix is generated mechanically from the same text file.
\end{itemize}

\paragraph{Reproducing.} Each stage can be rerun from the scripts in \cite{repo}; the certificates of Section~\ref{sec:maximal} run in seconds with Macaulay2, and the closure tests of Section~\ref{sec:nonmaximal} in a few minutes with Magma. The script \texttt{verify\_quick.sh} runs eleven independent checks in about two minutes, with Python and Macaulay2 and without Magma: it recomputes the strata and the data tables byte for byte, and checks Lemma~\ref{lem:GT-aut}, the centralizer blocks, the four sets of Theorem~\ref{thm:nak}, the obstruction certificates, the torus-orbit check, Appendix~\ref{app:relations} and the bounds of Section~\ref{sec:nakayama}, and it recounts the headline numbers of the paper from the data files; all eleven pass from a clean checkout of the release \texttt{v1.0-dim4}. The file \texttt{REPRODUCE.md} gives the software versions (Magma V2.25-7, Macaulay2 1.25, 1.25.06 and 1.26.06, Python 3.9 and 3.10 with numpy 1.21) and the command for each Magma stage, and states that a short run does not reproduce stage~B. The file \texttt{MANIFEST.md} maps each statement of the paper to its script, its log, its field (generic point, exact point or modulo a prime) and the expected output.

\section{Relations of the maximal families}\label{app:relations}
The six relations of the generic member of each maximal family, as generated from \cite{repo}. The header of each family gives its stratum, its Nakayama automorphism $\eta$, its rank combination (Section~\ref{sec:rankcomb}) and its certificate. In $\eta$, the $s_j$ are the parameters of the branch of the stratum, written $s$ when there is only one, and $\zeta_k$ is a primitive $k$-th root of unity. In the relations, $\zeta$ is a primitive $N$-th root of unity, where $N$ is the least common multiple of the $k$ occurring in $\eta$, and $\zeta_k=\zeta^{N/k}$. For most families the $p_k$ are the free parameters of the generic point. Twenty-six families are printed instead in a \emph{normal form}, which is much shorter. A graded isomorphism preserves the eigenspaces of $\eta$. If $\eta$ has a $2$-dimensional eigenspace $\langle x_b,x_c\rangle$, the relations of the form $x_av+N_a(v)x_a+\cdots$ with $v\in\langle x_b,x_c\rangle$ define an endomorphism $N_a$ of that eigenspace; we take $x_b$ and $x_c$ to be eigenvectors of $N_a$, and then use the diagonal torus to scale up to three coefficients to $1$, as many as it acts on effectively. When the eigenvalues of $\eta$ are distinct, only the scaling is done. \draft{For example, for $F_{82}$ we have $\eta=(s_1,s_1^{-1},-1,-1)$, with the $2$-dimensional eigenspace $\langle x_3,x_4\rangle$ for $-1$. For generic $s_1$ the only words of weight $-s_1$ are $x_1x_3$, $x_1x_4$, $x_3x_1$ and $x_4x_1$, and the relations of this weight have the form $x_1v+N_1(v)x_1$ for $v\in\langle x_3,x_4\rangle$. In any basis of the eigenspace, $N_1$ has the eigenvalues $\lambda$ and $-\lambda$. Taking $x_3$ and $x_4$ to be eigenvectors gives the relations~(ii) and~(iii), and then (iv) and~(v) are diagonal too. Rescaling the generators by the diagonal torus makes the coefficients of $x_3x_4$ in~(i) and of $x_4^2$ in~(vi) equal to $1$; the remaining coefficients are then functions of $s_1$ and $\lambda$. So a normal form is not the relation space of the generic point itself but its image under an element of $\GL_4$ defined over the function field of the family, and the algebras are isomorphic; this element is part of the certificate described in Appendix~\ref{app:software}.} The coordinates of a normal form are branch coordinates and moduli, and their number is the family dimension; the line beginning ``Here'' names them, and the header gives $\eta$ in these coordinates. A line beginning ``Here'' lists the substitutions $s_j=u_j^L$ used to write down the generic point, and the minimal polynomials over $\Q(\zeta)$ of the algebraic numbers $r$ and $a$ adjoined to it. For eighteen families the generic point is defined over a finite extension of $\Q(\zeta)$, obtained by adjoining $r$ (and $a$ for $F_{34}$); these are listed in Table~\ref{tab:roots}. Applying the embeddings of the field generated over $\Q$ by $\zeta$, $r$ and, for $F_{34}$, $a$ gives the Galois conjugate families. Each line is an element of $V\otimes V$. For all \NumMaximal{} families the printed relations were verified exactly to span the certified generic relation space, and cross-checked independently of the pipeline at random points over finite fields (Appendix~\ref{app:software}). A machine-readable text of all \NumMaximal{} lists is the file \texttt{maximal\_relations.txt} in \cite{repo}.

\begin{table}[ht]
\centering\small
\begin{tabular}{@{}llcll@{}}
\toprule
family & component & $N$ & $r$ satisfies, over $\Q(\zeta)$ & $r$ is\\
\midrule
$F_{11}$ & \texttt{st042\_21111\_3} & 1 & $r^2=-1$ & $i$\\
$F_{12}$ & \texttt{st044\_21111\_5} & 2 & $r^4=-1$ & a primitive $8$th root of unity\\
$F_{13}$ & \texttt{st045\_111111\_1} & 3 & $r^3=\zeta^2$ & a primitive $9$th root of unity\\
$F_{14}$ & \texttt{st045\_111111\_2} & 3 & $r^3=\zeta$ & a primitive $9$th root of unity\\
$F_{21}$, $F_{22}$ & \texttt{st066\_21111\_7}, \texttt{\_9} & 1 & $r^2=-1$ & $i$\\
$F_{31}$ & \texttt{st074\_221001\_8} & 4 & $r^2=-\zeta$ & a primitive $8$th root of unity\\
$F_{32}$ & \texttt{st074\_221001\_9} & 4 & $r^2=\zeta$ & a primitive $8$th root of unity\\
$F_{34}$ & \texttt{st075\_221010\_1} & 2 & $r^2=2$, over $\Q(a)$ with $a^2=-\tfrac12$ & $\sqrt2$\\
$F_{56}$ & \texttt{st087\_21111\_9} & 10 & $r^2=\zeta^9$ & a primitive $20$th root of unity\\
$F_{57}$, $F_{58}$, $F_{59}$ & \texttt{st087\_21111\_17}, \texttt{\_24}, \texttt{\_29} & 10 & $r^2=\zeta^3$ & a primitive $20$th root of unity\\
$F_{66}$ & \texttt{st091\_2211\_7} & 2 & $r^2=-1$ & $i$\\
$F_{67}$, $F_{70}$ & \texttt{st103\_1212\_4}, \texttt{\_30} & 8 & $r^2=\zeta^3$ & a primitive $16$th root of unity\\
$F_{68}$, $F_{69}$ & \texttt{st103\_1212\_5}, \texttt{\_29} & 8 & $r^2=\zeta^7$ & a primitive $16$th root of unity\\
\bottomrule
\end{tabular}
\caption{The root $r$ in the relations of Appendix~\ref{app:relations}, for the eighteen families whose generic point needs it; $\zeta=\zeta_N$.}\label{tab:roots}
\end{table}

\paragraph{$F_{1}$ (\texttt{st001\_111111\_1})} stratum 1, $\eta=(s_{1}^{-1}s_{2}^{-1}s_{3}^{-1},s_{1},s_{2},s_{3})$, combination $(1,1,1,1,1,1)$, certificate: QGB.
\begin{enumerate}[label=(\roman*),nosep]
\item $x_1\,x_2 + s_1\,p_4/p_1\,x_2\,x_1$
\item $x_1\,x_3 + s_2\,p_2/p_3\,x_3\,x_1$
\item $x_1\,x_4 + s_3\,p_1\,p_3/(p_2\,p_4)\,x_4\,x_1$
\item $x_2\,x_3 + p_3/p_1\,x_3\,x_2$
\item $x_2\,x_4 + p_4/p_3\,x_4\,x_2$
\item $x_3\,x_4 + p_2/p_1\,x_4\,x_3$
\end{enumerate}
\paragraph{$F_{2}$ (\texttt{st003\_111111\_2})} stratum 3, $\eta=(\zeta_{2}s_{2},s_{1}^{-1}s_{2}^{-2},s_{1},s_{2})$, combination $(1,1,1,1,1,1)$, certificate: Ore.
\begin{enumerate}[label=(\roman*),nosep]
\item $x_1^2 + s_2^2\,p_1/p_3\,x_4^2$
\item $x_1\,x_2 + 1/s_2\,p_2/p_1\,x_2\,x_1$
\item $x_1\,x_3 - p_1/p_2\,x_3\,x_1$
\item $x_2\,x_3 + s_1\,p_2^2/p_1^2\,x_3\,x_2$
\item $x_2\,x_4 + s_2\,p_1/p_2\,x_4\,x_2$
\item $x_3\,x_4 + p_2/p_1\,x_4\,x_3$
\end{enumerate}
\paragraph{$F_{3}$ (\texttt{st007\_111111\_2})} stratum 7, $\eta=(s_{1},s_{1}^{-1}s_{2}^{2},s_{2}^{-3},s_{2})$, combination $(1,1,1,1,1,1)$, certificate: QGB.
\begin{enumerate}[label=(\roman*),nosep]
\item $x_1\,x_2 + s_2^2/s_1\,p_4/p_2\,x_2\,x_1 + s_2^2\,p_1/p_2\,x_4^2$
\item $x_1\,x_3 + 1/s_2^2\,p_2/p_3\,x_3\,x_1$
\item $x_1\,x_4 + p_3/p_4\,x_4\,x_1$
\item $x_2\,x_3 + p_3/p_2\,x_3\,x_2$
\item $x_2\,x_4 + p_4/p_3\,x_4\,x_2$
\item $x_3\,x_4 + s_2\,x_4\,x_3$
\end{enumerate}
\paragraph{$F_{4}$ (\texttt{st010\_111111\_3})} stratum 10, $\eta=(\zeta_{2}s^{-3},s^{5},s^{-3},s)$, combination $(1,1,1,1,1,1)$, certificate: Ore.
\begin{enumerate}[label=(\roman*),nosep]
\item $x_1^2 + 1/s_1^4\,p_2/p_3\,x_3^2$
\item $x_1\,x_2 - s_1^2\,x_2\,x_1$
\item $x_1\,x_4 + s_1\,x_4\,x_1$
\item $x_2\,x_3 + 1/s_1^2\,x_3\,x_2 + s_1^2\,p_1/p_2\,x_4^2$
\item $x_2\,x_4 + 1/s_1\,x_4\,x_2$
\item $x_3\,x_4 + s_1\,x_4\,x_3$
\end{enumerate}
\paragraph{$F_{5}$ (\texttt{st010\_111111\_4})} stratum 10, $\eta=(\zeta_{2}s^{-3},s^{5},s^{-3},s)$, combination $(1,1,1,1,1,1)$, certificate: Ore.
\begin{enumerate}[label=(\roman*),nosep]
\item $x_1^2 + 1/s_1^4\,p_2/p_3\,x_3^2$
\item $x_1\,x_2 + s_1^2\,x_2\,x_1$
\item $x_1\,x_4 - s_1\,x_4\,x_1$
\item $x_2\,x_3 + 1/s_1^2\,x_3\,x_2 + s_1^2\,p_1/p_2\,x_4^2$
\item $x_2\,x_4 + 1/s_1\,x_4\,x_2$
\item $x_3\,x_4 + s_1\,x_4\,x_3$
\end{enumerate}
\paragraph{$F_{6}$ (\texttt{st012\_111111\_2})} stratum 12, $\eta=(\zeta_{4}s,\zeta_{4}^{2}s,s^{-3},s)$, combination $(1,1,1,1,1,1)$, certificate: Ore.
\begin{enumerate}[label=(\roman*),nosep]
\item $x_1^2 + s_1\,p_2/p_3\,x_2\,x_4 + s_1\,p_2/p_3\,x_4\,x_2$
\item $x_1\,x_2 - x_2\,x_1$
\item $x_1\,x_3 + \zeta/s_1\,x_3\,x_1$
\item $x_2^2 + s_1^2\,p_1/p_2\,x_4^2$
\item $x_2\,x_3 - 1/s_1\,x_3\,x_2$
\item $x_3\,x_4 + s_1\,x_4\,x_3$
\end{enumerate}
\paragraph{$F_{7}$ (\texttt{st012\_111111\_3})} stratum 12, $\eta=(\zeta_{4}s,\zeta_{4}^{2}s,s^{-3},s)$, combination $(1,1,1,1,1,1)$, certificate: Ore.
\begin{enumerate}[label=(\roman*),nosep]
\item $x_1^2 + s_1\,p_2/p_3\,x_2\,x_4 + s_1\,p_2/p_3\,x_4\,x_2$
\item $x_1\,x_2 + x_2\,x_1$
\item $x_1\,x_3 - \zeta/s_1\,x_3\,x_1$
\item $x_2^2 + s_1^2\,p_1/p_2\,x_4^2$
\item $x_2\,x_3 - 1/s_1\,x_3\,x_2$
\item $x_3\,x_4 + s_1\,x_4\,x_3$
\end{enumerate}
\paragraph{$F_{8}$ (\texttt{st012\_111111\_4})} stratum 12, $\eta=(\zeta_{4}s,\zeta_{4}^{2}s,s^{-3},s)$, combination $(1,1,1,1,1,1)$, certificate: Ore.
\begin{enumerate}[label=(\roman*),nosep]
\item $x_1^2 - s_1\,p_2/p_3\,x_2\,x_4 + s_1\,p_2/p_3\,x_4\,x_2$
\item $x_1\,x_2 + \zeta\,x_2\,x_1$
\item $x_1\,x_3 - 1/s_1\,x_3\,x_1$
\item $x_2^2 + s_1^2\,p_1/p_2\,x_4^2$
\item $x_2\,x_3 + 1/s_1\,x_3\,x_2$
\item $x_3\,x_4 + s_1\,x_4\,x_3$
\end{enumerate}
\paragraph{$F_{9}$ (\texttt{st012\_111111\_5})} stratum 12, $\eta=(\zeta_{4}s,\zeta_{4}^{2}s,s^{-3},s)$, combination $(1,1,1,1,1,1)$, certificate: Ore.
\begin{enumerate}[label=(\roman*),nosep]
\item $x_1^2 - s_1\,p_2/p_3\,x_2\,x_4 + s_1\,p_2/p_3\,x_4\,x_2$
\item $x_1\,x_2 - \zeta\,x_2\,x_1$
\item $x_1\,x_3 + 1/s_1\,x_3\,x_1$
\item $x_2^2 + s_1^2\,p_1/p_2\,x_4^2$
\item $x_2\,x_3 + 1/s_1\,x_3\,x_2$
\item $x_3\,x_4 + s_1\,x_4\,x_3$
\end{enumerate}
\paragraph{$F_{10}$ (\texttt{st021\_111111\_4})} stratum 21, $\eta=(s^{-7},s^{9},s^{-3},s)$, combination $(1,1,1,1,1,1)$, certificate: QGB.
\begin{enumerate}[label=(\roman*),nosep]
\item $x_1\,x_2 + s_1^9\,p_4/p_3\,x_2\,x_1 + s_1^2\,p_1/p_3\,x_4^2$
\item $x_1\,x_3 + s_1\,x_3\,x_1$
\item $x_1\,x_4 + 1/s_1^{10}\,p_2/p_4\,x_3^2 + 1/s_1^3\,p_3/p_4\,x_4\,x_1$
\item $x_2\,x_3 + 1/s_1^3\,x_3\,x_2$
\item $x_2\,x_4 + s_1^3\,p_4/p_3\,x_4\,x_2$
\item $x_3\,x_4 + s_1\,x_4\,x_3$
\end{enumerate}
\paragraph{$F_{11}$ (\texttt{st042\_21111\_3})} stratum 42, $\eta=(s_{1},s_{1}^{-1},s_{2}^{-1},s_{2})$, combination $(2,1,1,1,1)$, certificate: QGB.
Here $r^2 + 1 = 0$, $s_1 = u_1^2$, $s_2 = u_2^2$.
\begin{enumerate}[label=(\roman*),nosep]
\item $x_1\,x_2 + r\,p_1/(u_1^2\,u_2\,p_2)\,x_2\,x_1 + u_2^2\,p_4/p_2\,x_4\,x_3$
\item $x_1\,x_3 - p_3/p_1\,x_3\,x_1$
\item $x_1\,x_4 + r\,u_2\,p_2/p_3\,x_4\,x_1$
\item $x_2\,x_3 + r\,p_1/(u_2\,p_3)\,x_3\,x_2$
\item $x_2\,x_4 + p_3/p_2\,x_4\,x_2$
\item $x_3\,x_4 - r\,u_2\,x_4\,x_3$
\end{enumerate}
\paragraph{$F_{12}$ (\texttt{st044\_21111\_5})} stratum 44, $\eta=(s,s^{-1},\zeta_{2},1)$, combination $(2,1,1,1,1)$, certificate: normal.
Here $r^4 + 1 = 0$, $s_1 = u_1^4$.
\begin{enumerate}[label=(\roman*),nosep]
\item $x_1\,x_2 - r^2\,p_3/(u_1^2\,p_2)\,x_3^2 - r^3\,p_1/(u_1\,p_2)\,x_4^2$
\item $x_1\,x_3 + r^3/u_1\,x_3\,x_1$
\item $x_1\,x_4 - r^3/u_1\,x_4\,x_1$
\item $x_2\,x_1 + p_3/p_2\,x_3^2 + r\,u_1\,p_1/p_2\,x_4^2$
\item $x_2\,x_3 + r\,u_1\,x_3\,x_2$
\item $x_2\,x_4 + r\,u_1\,x_4\,x_2$
\end{enumerate}
\paragraph{$F_{13}$ (\texttt{st045\_111111\_1})} stratum 45, $\eta=(\zeta_{3}^{2}s,\zeta_{3}^{2}s^{-3},\zeta_{3}s,s)$, combination $(1,1,1,1,1,1)$, certificate: Ore.
Here $r^3 + \zeta + 1 = 0$, $s_1 = u_1^3$.
\begin{enumerate}[label=(\roman*),nosep]
\item $x_1^2 + u_1^3\,p_1/p_3\,x_3\,x_4 + r^2\,u_1^3\,p_1/p_3\,x_4\,x_3$
\item $x_1\,x_2 + (-\zeta - 1)\,r^2/u_1^3\,x_2\,x_1$
\item $x_1\,x_3 + (-\zeta - 1)\,r^2\,x_3\,x_1 + (-\zeta - 1)\,r^2\,u_1^6\,p_1/p_2\,x_4^2$
\item $x_1\,x_4 + \zeta\,r^2\,p_2/(u_1^3\,p_3)\,x_3^2 + r\,x_4\,x_1$
\item $x_2\,x_3 + r\,u_1^3\,x_3\,x_2$
\item $x_2\,x_4 + \zeta\,r\,u_1^3\,x_4\,x_2$
\end{enumerate}
\paragraph{$F_{14}$ (\texttt{st045\_111111\_2})} stratum 45, $\eta=(\zeta_{3}^{2}s,\zeta_{3}^{2}s^{-3},\zeta_{3}s,s)$, combination $(1,1,1,1,1,1)$, certificate: Ore.
Here $r^3 - \zeta = 0$, $s_1 = u_1^3$.
\begin{enumerate}[label=(\roman*),nosep]
\item $x_1^2 + \zeta\,u_1^3\,p_1/p_3\,x_3\,x_4 + r^2\,u_1^3\,p_1/p_3\,x_4\,x_3$
\item $x_1\,x_2 + (-\zeta - 1)\,r^2/u_1^3\,x_2\,x_1$
\item $x_1\,x_3 + r^2\,x_3\,x_1 + r^2\,u_1^6\,p_1/p_2\,x_4^2$
\item $x_1\,x_4 + (-\zeta - 1)\,r^2\,p_2/(u_1^3\,p_3)\,x_3^2 + \zeta\,r\,x_4\,x_1$
\item $x_2\,x_3 + r\,u_1^3\,x_3\,x_2$
\item $x_2\,x_4 + r\,u_1^3\,x_4\,x_2$
\end{enumerate}
\paragraph{$F_{15}$ (\texttt{st046\_111111\_1})} stratum 46, $\eta=(\zeta_{3}s,\zeta_{3}^{2}s,s^{-3},s)$, combination $(1,1,1,1,1,1)$, certificate: Ore.
\begin{enumerate}[label=(\roman*),nosep]
\item $x_1^2 + s_1\,p_3/p_5\,x_2\,x_4 + (-\zeta - 1)\,s_1^2\,p_4/p_5\,x_4\,x_2$
\item $x_1\,x_2 + (-\zeta - 1)\,s_1\,p_4/p_3\,x_2\,x_1 + s_1^2\,p_1/p_3\,x_4^2$
\item $x_1\,x_3 + (-\zeta - 1)/s_1\,x_3\,x_1$
\item $x_1\,x_4 + \zeta/s_1^2\,p_2/p_4\,x_2^2 + \zeta/s_1\,p_3/p_4\,x_4\,x_1$
\item $x_2\,x_3 + \zeta/s_1\,x_3\,x_2$
\item $x_3\,x_4 + s_1\,x_4\,x_3$
\end{enumerate}
\paragraph{$F_{16}$ (\texttt{st048\_111111\_8})} stratum 48, $\eta=(\zeta_{28}^{21},\zeta_{28}^{9},\zeta_{28}^{25},\zeta_{28})$, combination $(1,1,1,1,1,1)$, certificate: QGB.
\begin{enumerate}[label=(\roman*),nosep]
\item $x_1\,x_2 - \zeta^{11}\,x_2\,x_1 + \zeta^2\,p_1/p_4\,x_4^2$
\item $x_1\,x_3 + \zeta^3\,p_3/p_4\,x_2^2 + \zeta\,x_3\,x_1$
\item $x_1\,x_4 + \zeta^2\,p_2/p_4\,x_3^2 + \zeta^9\,x_4\,x_1$
\item $x_2\,x_3 - \zeta^{11}\,x_3\,x_2$
\item $x_2\,x_4 - \zeta^5\,x_4\,x_2$
\item $x_3\,x_4 + \zeta\,x_4\,x_3$
\end{enumerate}
\paragraph{$F_{17}$ (\texttt{st049\_111111\_8})} stratum 49, $\eta=(\zeta_{28}^{14},\zeta_{28}^{18},\zeta_{28}^{22},\zeta_{28}^{2})$, combination $(1,1,1,1,1,1)$, certificate: QGB.
\begin{enumerate}[label=(\roman*),nosep]
\item $x_1\,x_2 - \zeta^8\,x_2\,x_1 + \zeta^4\,p_1/p_4\,x_4^2$
\item $x_1\,x_3 + \zeta^6\,p_3/p_4\,x_2^2 + \zeta^2\,x_3\,x_1$
\item $x_1\,x_4 + \zeta^4\,p_2/p_4\,x_3^2 - \zeta^4\,x_4\,x_1$
\item $x_2\,x_3 - \zeta^8\,x_3\,x_2$
\item $x_2\,x_4 + \zeta^{10}\,x_4\,x_2$
\item $x_3\,x_4 + \zeta^2\,x_4\,x_3$
\end{enumerate}
\paragraph{$F_{18}$ (\texttt{st050\_111111\_8})} stratum 50, $\eta=(\zeta_{7}^{2},\zeta_{7}^{4},\zeta_{7},1)$, combination $(1,1,1,1,1,1)$, certificate: QGB.
\begin{enumerate}[label=(\roman*),nosep]
\item $x_1^2 + \zeta^5\,p_2/p_4\,x_2\,x_4 + \zeta^4\,p_2/p_4\,x_4\,x_2$
\item $x_1\,x_2 + \zeta^4\,x_2\,x_1$
\item $x_1\,x_3 + \zeta^5\,x_3\,x_1$
\item $x_1\,x_4 + \zeta^5\,p_1/p_2\,x_3^2 + \zeta^3\,x_4\,x_1$
\item $x_2^2 + p_2/p_3\,x_3\,x_4 + \zeta^5\,p_2/p_3\,x_4\,x_3$
\item $x_2\,x_3 + \zeta\,x_3\,x_2$
\end{enumerate}
\paragraph{$F_{19}$ (\texttt{st052\_21111\_1})} stratum 52, $\eta=(\zeta_{2}s^{3},\zeta_{2}s^{-1},s^{-3},s)$, combination $(2,1,1,1,1)$, certificate: QGB.
\begin{enumerate}[label=(\roman*),nosep]
\item $x_1\,x_2 - 1/s_1\,x_2\,x_1 + s_1^2\,p_1/p_3\,x_4^2$
\item $x_1\,x_3 + 1/s_1^2\,p_3/p_4\,x_3\,x_1 + s_1\,p_2/p_4\,x_4\,x_2$
\item $x_1\,x_4 + p_4/p_3\,x_4\,x_1$
\item $x_2^2 + p_1/p_2\,x_3\,x_4 + s_1\,p_1/p_2\,x_4\,x_3$
\item $x_2\,x_3 + p_4/p_3\,x_3\,x_2$
\item $x_2\,x_4 + p_3/p_4\,x_4\,x_2$
\end{enumerate}
\paragraph{$F_{20}$ (\texttt{st066\_21111\_1})} stratum 66, $\eta=(s^{3},s^{-3},s^{-1},s)$, combination $(2,1,1,1,1)$, certificate: QGB.
\begin{enumerate}[label=(\roman*),nosep]
\item $x_1\,x_2 + 1/s_1^2\,p_4/p_3\,x_2\,x_1 + (s_1^2\,p_1\,p_3^2\,p_4 - s_1\,p_1\,p_4^3)/(p_3^4 + 1/s_1\,p_3^2\,p_4^2)\,x_4\,x_3$
\item $x_1\,x_3 + 1/s_1\,x_3\,x_1 + s_1^3\,p_2/p_3\,x_4^2$
\item $x_1\,x_4 + p_3/p_4\,x_4\,x_1$
\item $x_2\,x_3 + p_4/p_3\,x_3\,x_2$
\item $x_2\,x_4 + p_1/p_2\,x_3^2 + s_1\,x_4\,x_2$
\item $x_3\,x_4 + p_4/p_3\,x_4\,x_3$
\end{enumerate}
\paragraph{$F_{21}$ (\texttt{st066\_21111\_7})} stratum 66, $\eta=(s^{3},s^{-3},s^{-1},s)$, combination $(2,1,1,1,1)$, certificate: QGB.
Here $r^2 + 1 = 0$, $s_1 = u_1^2$.
\begin{enumerate}[label=(\roman*),nosep]
\item $x_1\,x_2 + r\,p_2/(u_1^3\,p_1)\,x_3\,x_4 + r\,p_4/(u_1^3\,p_1)\,x_4\,x_3$
\item $x_1\,x_3 + r\,p_4/(u_1^3\,p_2)\,x_3\,x_1 + u_1^6\,p_3/p_2\,x_4^2$
\item $x_1\,x_4 + p_2/p_4\,x_4\,x_1$
\item $x_2\,x_1 + p_2/p_1\,x_3\,x_4 + p_4/p_1\,x_4\,x_3$
\item $x_2\,x_3 - r\,u_1\,x_3\,x_2$
\item $x_2\,x_4 + u_1^2\,x_4\,x_2$
\end{enumerate}
\paragraph{$F_{22}$ (\texttt{st066\_21111\_9})} stratum 66, $\eta=(s^{3},s^{-3},s^{-1},s)$, combination $(2,1,1,1,1)$, certificate: QGB.
Here $r^2 + 1 = 0$, $s_1 = u_1^2$.
\begin{enumerate}[label=(\roman*),nosep]
\item $x_1\,x_2 + p_4/(u_1^6\,p_1)\,x_2\,x_1 + u_1^2\,p_3/p_1\,x_4\,x_3$
\item $x_1\,x_3 + 1/u_1^2\,x_3\,x_1$
\item $x_1\,x_4 + u_1^2\,p_1/p_4\,x_4\,x_1$
\item $x_2\,x_3 - r\,u_1\,x_3\,x_2$
\item $x_2\,x_4 + p_2/p_1\,x_3^2 + r\,p_4/(u_1\,p_1)\,x_4\,x_2$
\item $x_3\,x_4 - r\,u_1\,x_4\,x_3$
\end{enumerate}
\paragraph{$F_{23}$ (\texttt{st066\_21111\_11})} stratum 66, $\eta=(u_1^{6},u_1^{-6},u_1^{-2},u_1^{2})$, combination $(2,1,1,1,1)$, certificate: QGB.
Here $s_1 = u_1^2$; normal form in the coordinate $u_1$ (branch $u_1$).
\begin{enumerate}[label=(\roman*),nosep]
\item $x_1\,x_2 + 1/u_1\,x_3\,x_4 + x_4\,x_3$
\item $x_1\,x_3 + 1/u_1^2\,x_3\,x_1 + 2\,u_1\,x_4^2$
\item $x_1\,x_4 + 1/u_1\,x_4\,x_1$
\item $x_2\,x_1 + u_1^2\,x_3\,x_4 + u_1^3\,x_4\,x_3$
\item $x_2\,x_3 + u_1\,x_3\,x_2$
\item $x_2\,x_4 + x_3^2 + u_1^2\,x_4\,x_2$
\end{enumerate}
\paragraph{$F_{24}$ (\texttt{st069\_21111\_2})} stratum 69, $\eta=(\zeta_{6}^{2},\zeta_{6}^{4},\zeta_{6}^{3},1)$, combination $(2,1,1,1,1)$, certificate: skew Clifford.
\begin{enumerate}[label=(\roman*),nosep]
\item $x_1^2 + p_1/p_2\,x_2\,x_4 + (\zeta - 1)\,p_1/p_2\,x_4\,x_2$
\item $x_1\,x_2 + (\zeta - 1)\,x_2\,x_1$
\item $x_1\,x_3 + \zeta\,x_3\,x_1$
\item $x_1\,x_4 - \zeta\,p_1/p_3\,x_2^2 - \zeta\,x_4\,x_1$
\item $x_2\,x_3 + (\zeta - 1)\,x_3\,x_2$
\item $x_3^2 + p_3/p_4\,x_4^2$
\end{enumerate}
\paragraph{$F_{25}$ (\texttt{st069\_21111\_3})} stratum 69, $\eta=(\zeta_{6}^{2},\zeta_{6}^{4},\zeta_{6}^{3},1)$, combination $(2,1,1,1,1)$, certificate: skew Clifford.
\begin{enumerate}[label=(\roman*),nosep]
\item $x_1^2 + p_1/p_2\,x_2\,x_4 + (\zeta - 1)\,p_1/p_2\,x_4\,x_2$
\item $x_1\,x_2 + (\zeta - 1)\,x_2\,x_1$
\item $x_1\,x_3 - \zeta\,x_3\,x_1$
\item $x_1\,x_4 - \zeta\,p_1/p_3\,x_2^2 - \zeta\,x_4\,x_1$
\item $x_2\,x_3 + (-\zeta + 1)\,x_3\,x_2$
\item $x_3^2 + p_3/p_4\,x_4^2$
\end{enumerate}
\paragraph{$F_{26}$ (\texttt{st070\_21111\_3})} stratum 70, $\eta=(\zeta_{6},\zeta_{6}^{5},\zeta_{6}^{3},1)$, combination $(2,1,1,1,1)$, certificate: normal.
\begin{enumerate}[label=(\roman*),nosep]
\item $x_1^2 + p_3/p_4\,x_2\,x_3 - \zeta\,p_3/p_4\,x_3\,x_2$
\item $x_1\,x_2 + p_3/p_1\,x_3^2 + p_2/p_1\,x_4^2$
\item $x_1\,x_3 + (-\zeta + 1)\,x_3\,x_1$
\item $x_1\,x_4 + (-\zeta + 1)\,x_4\,x_1$
\item $x_2\,x_1 + (\zeta - 1)\,p_3/p_1\,x_3^2 + (\zeta - 1)\,p_2/p_1\,x_4^2$
\item $x_2\,x_4 + \zeta\,x_4\,x_2$
\end{enumerate}
\paragraph{$F_{27}$ (\texttt{st070\_21111\_4})} stratum 70, $\eta=(\zeta_{6},\zeta_{6}^{5},\zeta_{6}^{3},1)$, combination $(2,1,1,1,1)$, certificate: normal.
\begin{enumerate}[label=(\roman*),nosep]
\item $x_1^2 + p_3/p_4\,x_2\,x_3 - \zeta\,p_3/p_4\,x_3\,x_2$
\item $x_1\,x_2 + p_3/p_1\,x_3^2 + p_2/p_1\,x_4^2$
\item $x_1\,x_3 + (-\zeta + 1)\,x_3\,x_1$
\item $x_1\,x_4 + (\zeta - 1)\,x_4\,x_1$
\item $x_2\,x_1 + (\zeta - 1)\,p_3/p_1\,x_3^2 + (\zeta - 1)\,p_2/p_1\,x_4^2$
\item $x_2\,x_4 - \zeta\,x_4\,x_2$
\end{enumerate}
\paragraph{$F_{28}$ (\texttt{st070\_21111\_5})} stratum 70, $\eta=(\zeta_{6},\zeta_{6}^{5},\zeta_{6}^{3},1)$, combination $(2,1,1,1,1)$, certificate: normal.
\begin{enumerate}[label=(\roman*),nosep]
\item $x_1\,x_2 + p_4/p_2\,x_3^2 + p_3/p_2\,x_4^2$
\item $x_1\,x_3 + (-\zeta + 1)\,p_1/p_4\,x_2^2 + (\zeta - 1)\,x_3\,x_1$
\item $x_1\,x_4 + (-\zeta + 1)\,x_4\,x_1$
\item $x_2\,x_1 + (\zeta - 1)\,p_4/p_2\,x_3^2 + (\zeta - 1)\,p_3/p_2\,x_4^2$
\item $x_2\,x_3 + \zeta\,x_3\,x_2$
\item $x_2\,x_4 + \zeta\,x_4\,x_2$
\end{enumerate}
\paragraph{$F_{29}$ (\texttt{st070\_21111\_6})} stratum 70, $\eta=(\zeta_{6},\zeta_{6}^{5},\zeta_{6}^{3},1)$, combination $(2,1,1,1,1)$, certificate: normal.
\begin{enumerate}[label=(\roman*),nosep]
\item $x_1\,x_2 + p_4/p_2\,x_3^2 + p_3/p_2\,x_4^2$
\item $x_1\,x_3 + (-\zeta + 1)\,p_1/p_4\,x_2^2 + (\zeta - 1)\,x_3\,x_1$
\item $x_1\,x_4 + (\zeta - 1)\,x_4\,x_1$
\item $x_2\,x_1 + (\zeta - 1)\,p_4/p_2\,x_3^2 + (\zeta - 1)\,p_3/p_2\,x_4^2$
\item $x_2\,x_3 + \zeta\,x_3\,x_2$
\item $x_2\,x_4 - \zeta\,x_4\,x_2$
\end{enumerate}
\paragraph{$F_{30}$ (\texttt{st072\_2211\_4})} stratum 72, $\eta=(s_2,s_1^{-1}s_2^{-2},s_1,s_2)$, combination $(2,2,1,1)$, certificate: Ore.
Here: normal form in the coordinates $s_1, s_2, \lambda$ (branch $s_1, s_2$; modulus $\lambda$).
\begin{enumerate}[label=(\roman*),nosep]
\item $x_1^2 + x_4^2$
\item $x_1\,x_2 + \lambda/s_2\,x_2\,x_1$
\item $x_1\,x_3 + 1/\lambda\,x_3\,x_1$
\item $x_2\,x_3 + s_1\,\lambda^2\,x_3\,x_2$
\item $x_2\,x_4 - s_2/\lambda\,x_4\,x_2$
\item $x_3\,x_4 - \lambda\,x_4\,x_3$
\end{enumerate}
\paragraph{$F_{31}$ (\texttt{st074\_221001\_8})} stratum 74, $\eta=(\zeta_{4}^{2}s,\zeta_{4}^{3}s^{-1},\zeta_{4}s^{-1},s)$, combination $(2,2,1,0,0,1)$, certificate: Ore.
Here $r^2 + \zeta = 0$, $s_1 = u_1^2$.
\begin{enumerate}[label=(\roman*),nosep]
\item $x_1^2 + u_1^2\,p_1/p_3\,x_4^2$
\item $x_1\,x_2 - \zeta\,r\,u_1\,p_1/p_2\,x_3\,x_4 + \zeta\,u_1^2\,p_1/p_2\,x_4\,x_3$
\item $x_1\,x_3 + r/u_1\,x_3\,x_1 + p_2/p_3\,x_4\,x_2$
\item $x_2\,x_1 - u_1^2\,p_1/p_2\,x_3\,x_4 + \zeta\,r\,u_1^3\,p_1/p_2\,x_4\,x_3$
\item $x_2\,x_3 - x_3\,x_2$
\item $x_2\,x_4 - r\,u_1\,x_4\,x_2$
\end{enumerate}
\paragraph{$F_{32}$ (\texttt{st074\_221001\_9})} stratum 74, $\eta=(\zeta_{4}^{2}s,\zeta_{4}^{3}s^{-1},\zeta_{4}s^{-1},s)$, combination $(2,2,1,0,0,1)$, certificate: Ore.
Here $r^2 - \zeta = 0$, $s_1 = u_1^2$.
\begin{enumerate}[label=(\roman*),nosep]
\item $x_1^2 - u_1^2\,p_1/p_3\,x_4^2$
\item $x_1\,x_2 - \zeta\,r\,u_1\,p_1/p_2\,x_3\,x_4 + \zeta\,u_1^2\,p_1/p_2\,x_4\,x_3$
\item $x_1\,x_3 - r/u_1\,x_3\,x_1 + p_2/p_3\,x_4\,x_2$
\item $x_2\,x_1 - u_1^2\,p_1/p_2\,x_3\,x_4 - \zeta\,r\,u_1^3\,p_1/p_2\,x_4\,x_3$
\item $x_2\,x_3 + x_3\,x_2$
\item $x_2\,x_4 - r\,u_1\,x_4\,x_2$
\end{enumerate}
\paragraph{$F_{33}$ (\texttt{st074\_221001\_12})} stratum 74, $\eta=(\zeta_{4}^{2}s,\zeta_{4}^{3}s^{-1},\zeta_{4}s^{-1},s)$, combination $(2,2,1,0,0,1)$, certificate: known.
\begin{enumerate}[label=(\roman*),nosep]
\item $x_1^2 + \zeta\,s_1^3\,p_1^2/(p_2\,p_3)\,x_4^2$
\item $x_1\,x_2 + \zeta\,s_1\,p_1/p_3\,x_3\,x_4$
\item $x_1\,x_3 + s_1\,p_1/p_2\,x_2\,x_4$
\item $x_2\,x_1 - s_1^2\,p_1/p_3\,x_4\,x_3$
\item $x_2\,x_3 + \zeta\,x_3\,x_2$
\item $x_3\,x_1 - \zeta\,s_1^2\,p_1/p_2\,x_4\,x_2$
\end{enumerate}
\paragraph{$F_{34}$ (\texttt{st075\_221010\_1})} stratum 75, $\eta=(\zeta_{2}s,\zeta_{2}s^{-1},s^{-1},s)$, combination $(2,2,1,0,1,0)$, certificate: known.
Here $r^2 - 2 = 0$, $a^2 + 1/2 = 0$, $s_1 = u_1^2$.
\begin{enumerate}[label=(\roman*),nosep]
\item $x_1^2 + r\,u_1\,p_1^2/(p_2\,p_3)\,x_4^2$
\item $x_1\,x_2 + 2\,a\,p_1/(u_1\,p_3)\,x_3\,x_4 - 2\,a\,r\,p_1/p_3\,x_4\,x_3$
\item $x_1\,x_3 - a\,r\,p_1/p_2\,x_2\,x_4$
\item $x_2\,x_1 + 2\,p_1/p_3\,x_3\,x_4 - r\,u_1\,p_1/p_3\,x_4\,x_3$
\item $x_2^2 - 2\,a\,p_2/(u_1\,p_3)\,x_3^2$
\item $x_3\,x_1 - u_1^2\,p_1/p_2\,x_4\,x_2$
\end{enumerate}
\paragraph{$F_{35}$ (\texttt{st076\_2211\_2})} stratum 76, $\eta=(\zeta_{2}u_1^{2},u_1^{-2},u_1^{-2},u_1^{2})$, combination $(2,2,1,1)$, certificate: known.
Here $s_1 = u_1^2$; normal form in the coordinate $u_1$ (branch $u_1$).
\begin{enumerate}[label=(\roman*),nosep]
\item $x_1^2 + x_4^2$
\item $x_1\,x_2 + 1/u_1\,x_2\,x_1$
\item $x_1\,x_3 - 1/u_1\,x_3\,x_1$
\item $x_2\,x_3 + x_3\,x_2$
\item $x_2\,x_4 + x_4\,x_3$
\item $x_3\,x_4 + u_1^2\,x_4\,x_2$
\end{enumerate}
\paragraph{$F_{36}$ (\texttt{st077\_21111\_2})} stratum 77, $\eta=(\zeta_{20}^{13},\zeta_{20}^{9},\zeta_{20}^{17},\zeta_{20})$, combination $(2,1,1,1,1)$, certificate: QGB.
\begin{enumerate}[label=(\roman*),nosep]
\item $x_1^2 + p_3/p_4\,x_2\,x_3 + \zeta^7\,p_3/p_4\,x_3\,x_2$
\item $x_1\,x_2 + (\zeta^7 - \zeta^5 + \zeta^3 - \zeta)\,x_2\,x_1 + \zeta^2\,p_1/p_3\,x_4^2$
\item $x_1\,x_3 - \zeta\,x_3\,x_1 - \zeta^4\,p_2/p_3\,x_4\,x_2$
\item $x_1\,x_4 + \zeta^7\,x_4\,x_1$
\item $x_2^2 + p_1/p_2\,x_3\,x_4 + \zeta\,p_1/p_2\,x_4\,x_3$
\item $x_2\,x_4 - \zeta^3\,x_4\,x_2$
\end{enumerate}
\paragraph{$F_{37}$ (\texttt{st077\_21111\_3})} stratum 77, $\eta=(\zeta_{20}^{13},\zeta_{20}^{9},\zeta_{20}^{17},\zeta_{20})$, combination $(2,1,1,1,1)$, certificate: QGB.
\begin{enumerate}[label=(\roman*),nosep]
\item $x_1\,x_2 + (\zeta^7 - \zeta^5 + \zeta^3 - \zeta)\,x_2\,x_1 + \zeta^2\,p_1/p_4\,x_4^2$
\item $x_1\,x_3 + \zeta\,x_3\,x_1 + \zeta^4\,p_3/p_4\,x_4\,x_2$
\item $x_1\,x_4 - p_2/p_4\,x_3^2 - \zeta^7\,x_4\,x_1$
\item $x_2^2 + p_1/p_3\,x_3\,x_4 + \zeta\,p_1/p_3\,x_4\,x_3$
\item $x_2\,x_3 - \zeta^7\,x_3\,x_2$
\item $x_2\,x_4 + \zeta^3\,x_4\,x_2$
\end{enumerate}
\paragraph{$F_{38}$ (\texttt{st077\_21111\_5})} stratum 77, $\eta=(\zeta_{20}^{13},\zeta_{20}^{9},\zeta_{20}^{17},\zeta_{20})$, combination $(2,1,1,1,1)$, certificate: QGB.
\begin{enumerate}[label=(\roman*),nosep]
\item $x_1^2 + p_1/p_4\,x_2\,x_3 - \zeta^7\,p_1/p_4\,x_3\,x_2$
\item $x_1\,x_2 + (\zeta^7 - \zeta^5 + \zeta^3 - \zeta)\,x_2\,x_1$
\item $x_1\,x_3 - \zeta\,x_3\,x_1$
\item $x_1\,x_4 + p_1/p_2\,x_3^2 + \zeta^7\,x_4\,x_1$
\item $x_2^2 + p_2/p_3\,x_3\,x_4 - \zeta\,p_2/p_3\,x_4\,x_3$
\item $x_2\,x_4 - p_4/p_2\,x_3\,x_1 + \zeta^3\,x_4\,x_2$
\end{enumerate}
\paragraph{$F_{39}$ (\texttt{st077\_21111\_12})} stratum 77, $\eta=(\zeta_{20}^{13},\zeta_{20}^{9},\zeta_{20}^{17},\zeta_{20})$, combination $(2,1,1,1,1)$, certificate: QGB.
\begin{enumerate}[label=(\roman*),nosep]
\item $x_1^2 + p_2/p_4\,x_2\,x_3 - \zeta^7\,p_2/p_4\,x_3\,x_2$
\item $x_1\,x_2 + (-\zeta^7 + \zeta^5 - \zeta^3 + \zeta)\,x_2\,x_1 + \zeta^2\,p_1/p_3\,x_4^2$
\item $x_1\,x_3 + \zeta\,x_3\,x_1$
\item $x_1\,x_4 + p_2/p_3\,x_3^2 + \zeta^7\,x_4\,x_1$
\item $x_2\,x_4 - p_4/p_3\,x_3\,x_1 - \zeta^3\,x_4\,x_2$
\item $x_3\,x_4 + \zeta\,x_4\,x_3$
\end{enumerate}
\paragraph{$F_{40}$ (\texttt{st080\_2211\_5})} stratum 80, $\eta=(\zeta_{2}s_1,\zeta_{2}s_1,s_1^{-3},s_1)$, combination $(2,2,1,1)$, certificate: Ore.
Here: normal form in the coordinate $s_1$ (branch $s_1$).
\begin{enumerate}[label=(\roman*),nosep]
\item $x_1^2 + x_2^2 + x_4^2$
\item $x_1\,x_3 + 1/s_1\,x_3\,x_1$
\item $x_1\,x_4 - x_4\,x_1$
\item $x_2\,x_3 - 1/s_1\,x_3\,x_2$
\item $x_2\,x_4 + x_4\,x_2$
\item $x_3\,x_4 + s_1\,x_4\,x_3$
\end{enumerate}
\paragraph{$F_{41}$ (\texttt{st086\_21111\_1})} stratum 86, $\eta=(\zeta_{10}^{3},\zeta_{10}^{7},\zeta_{10}^{9},\zeta_{10})$, combination $(2,1,1,1,1)$, certificate: QGB.
\begin{enumerate}[label=(\roman*),nosep]
\item $x_1\,x_2 - \zeta^2\,p_5/p_4\,x_2\,x_1 - \zeta^3\,p_1/p_4\,x_4\,x_3$
\item $x_1\,x_3 + (-\zeta^3 + \zeta^2 - \zeta + 1)\,x_3\,x_1$
\item $x_1\,x_4 + p_2/p_5\,x_2^2 + \zeta\,p_4/p_5\,x_4\,x_1$
\item $x_2\,x_3 + \zeta^3\,x_3\,x_2$
\item $x_2\,x_4 - \zeta^2\,p_3/p_4\,x_3^2 - \zeta^2\,p_5/p_4\,x_4\,x_2$
\item $x_3\,x_4 + \zeta^3\,x_4\,x_3$
\end{enumerate}
\paragraph{$F_{42}$ (\texttt{st086\_21111\_2})} stratum 86, $\eta=(\zeta_{10}^{3},\zeta_{10}^{7},\zeta_{10}^{9},\zeta_{10})$, combination $(2,1,1,1,1)$, certificate: QGB.
\begin{enumerate}[label=(\roman*),nosep]
\item $x_1\,x_2 + p_4/p_3\,x_3\,x_4 + p_5/p_3\,x_4\,x_3$
\item $x_1\,x_3 - \zeta\,p_5/p_4\,x_3\,x_1 + (-\zeta^3 + \zeta^2 - \zeta + 1)\,p_1/p_4\,x_4^2$
\item $x_1\,x_4 + (-\zeta^3 + \zeta^2 - \zeta + 1)\,p_2/p_5\,x_2^2 + p_4/p_5\,x_4\,x_1$
\item $x_2\,x_1 + (\zeta^3 - \zeta^2 + \zeta - 1)\,p_4/p_3\,x_3\,x_4 + (\zeta^3 - \zeta^2 + \zeta - 1)\,p_5/p_3\,x_4\,x_3$
\item $x_2\,x_3 + \zeta^3\,x_3\,x_2$
\item $x_2\,x_4 + \zeta\,x_4\,x_2$
\end{enumerate}
\paragraph{$F_{43}$ (\texttt{st086\_21111\_3})} stratum 86, $\eta=(\zeta_{10}^{3},\zeta_{10}^{7},\zeta_{10}^{9},\zeta_{10})$, combination $(2,1,1,1,1)$, certificate: QGB.
\begin{enumerate}[label=(\roman*),nosep]
\item $x_1^2 + p_3/p_5\,x_2\,x_3 + p_4/p_5\,x_3\,x_2$
\item $x_1\,x_2 + p_3/p_2\,x_3\,x_4 + p_4/p_2\,x_4\,x_3$
\item $x_1\,x_3 + (-\zeta^3 + \zeta^2 - \zeta + 1)\,x_3\,x_1$
\item $x_1\,x_4 - \zeta^2\,x_4\,x_1$
\item $x_2\,x_1 + (\zeta^3 - \zeta^2 + \zeta - 1)\,p_3/p_2\,x_3\,x_4 + (\zeta^3 - \zeta^2 + \zeta - 1)\,p_4/p_2\,x_4\,x_3$
\item $x_2\,x_4 + p_1/p_4\,x_3^2 + (\zeta^3 - \zeta^2 + \zeta - 1)\,p_3/p_4\,x_4\,x_2$
\end{enumerate}
\paragraph{$F_{44}$ (\texttt{st086\_21111\_4})} stratum 86, $\eta=(\zeta_{10}^{3},\zeta_{10}^{7},\zeta_{10}^{9},\zeta_{10})$, combination $(2,1,1,1,1)$, certificate: QGB.
\begin{enumerate}[label=(\roman*),nosep]
\item $x_1^2 + p_3/p_5\,x_2\,x_3 + p_4/p_5\,x_3\,x_2$
\item $x_1\,x_2 - \zeta^3\,p_4/p_3\,x_2\,x_1 - \zeta^3\,p_1/p_3\,x_4\,x_3$
\item $x_1\,x_3 + \zeta^2\,p_3/p_4\,x_3\,x_1 + \zeta^2\,p_2/p_4\,x_4^2$
\item $x_1\,x_4 - \zeta^2\,x_4\,x_1$
\item $x_2\,x_4 + \zeta\,x_4\,x_2$
\item $x_3\,x_4 + \zeta^3\,x_4\,x_3$
\end{enumerate}
\paragraph{$F_{45}$ (\texttt{st086\_21111\_7})} stratum 86, $\eta=(\zeta_{10}^{3},\zeta_{10}^{7},\zeta_{10}^{9},\zeta_{10})$, combination $(2,1,1,1,1)$, certificate: QGB.
\begin{enumerate}[label=(\roman*),nosep]
\item $x_1\,x_2 + \zeta\,x_2\,x_1 - \zeta^3\,p_1/p_4\,x_4\,x_3$
\item $x_1\,x_3 + (-\zeta^3 + \zeta^2 - \zeta + 1)\,x_3\,x_1 + (-\zeta^3 + \zeta^2 - \zeta + 1)\,p_2/p_4\,x_4^2$
\item $x_1\,x_4 - \zeta\,p_3/p_4\,x_2^2 - \zeta^2\,x_4\,x_1$
\item $x_2\,x_3 + \zeta^3\,x_3\,x_2$
\item $x_2\,x_4 + \zeta\,x_4\,x_2$
\item $x_3\,x_4 + \zeta^3\,x_4\,x_3$
\end{enumerate}
\paragraph{$F_{46}$ (\texttt{st086\_21111\_12})} stratum 86, $\eta=(\zeta_{10}^{3},\zeta_{10}^{7},\zeta_{10}^{9},\zeta_{10})$, combination $(2,1,1,1,1)$, certificate: QGB.
\begin{enumerate}[label=(\roman*),nosep]
\item $x_1\,x_2 + p_4/p_3\,x_3\,x_4 + \zeta^3\,p_4/p_3\,x_4\,x_3$
\item $x_1\,x_3 + (-\zeta^3 + \zeta^2 - \zeta + 1)\,x_3\,x_1$
\item $x_1\,x_4 + \zeta\,p_1/p_4\,x_2^2 + \zeta^2\,x_4\,x_1$
\item $x_2\,x_1 + (-\zeta^3 + \zeta^2 - \zeta + 1)\,p_4/p_3\,x_3\,x_4 + \zeta^2\,p_4/p_3\,x_4\,x_3$
\item $x_2\,x_3 + \zeta^3\,x_3\,x_2$
\item $x_2\,x_4 - \zeta^2\,p_2/p_4\,x_3^2 - \zeta\,x_4\,x_2$
\end{enumerate}
\paragraph{$F_{47}$ (\texttt{st086\_21111\_13})} stratum 86, $\eta=(\zeta_{10}^{3},\zeta_{10}^{7},\zeta_{10}^{9},\zeta_{10})$, combination $(2,1,1,1,1)$, certificate: QGB.
\begin{enumerate}[label=(\roman*),nosep]
\item $x_1\,x_2 + p_4/p_3\,x_3\,x_4 + \zeta^3\,p_4/p_3\,x_4\,x_3$
\item $x_1\,x_3 + (-\zeta^3 + \zeta^2 - \zeta + 1)\,x_3\,x_1$
\item $x_1\,x_4 - \zeta\,p_1/p_4\,x_2^2 - \zeta^2\,x_4\,x_1$
\item $x_2\,x_1 + (\zeta^3 - \zeta^2 + \zeta - 1)\,p_4/p_3\,x_3\,x_4 - \zeta^2\,p_4/p_3\,x_4\,x_3$
\item $x_2\,x_3 + \zeta^3\,x_3\,x_2$
\item $x_2\,x_4 - \zeta^2\,p_2/p_4\,x_3^2 + \zeta\,x_4\,x_2$
\end{enumerate}
\paragraph{$F_{48}$ (\texttt{st086\_21111\_15})} stratum 86, $\eta=(\zeta_{10}^{3},\zeta_{10}^{7},\zeta_{10}^{9},\zeta_{10})$, combination $(2,1,1,1,1)$, certificate: QGB.
\begin{enumerate}[label=(\roman*),nosep]
\item $x_1\,x_2 + \zeta\,x_2\,x_1 + \zeta^3\,p_1/p_4\,x_4\,x_3$
\item $x_1\,x_3 + (\zeta^3 - \zeta^2 + \zeta - 1)\,x_3\,x_1 + (-\zeta^3 + \zeta^2 - \zeta + 1)\,p_2/p_4\,x_4^2$
\item $x_1\,x_4 + \zeta\,p_3/p_4\,x_2^2 + \zeta^2\,x_4\,x_1$
\item $x_2\,x_3 + \zeta^3\,x_3\,x_2$
\item $x_2\,x_4 + \zeta\,x_4\,x_2$
\item $x_3\,x_4 - \zeta^3\,x_4\,x_3$
\end{enumerate}
\paragraph{$F_{49}$ (\texttt{st086\_21111\_34})} stratum 86, $\eta=(\zeta_{10}^{3},\zeta_{10}^{7},\zeta_{10}^{9},\zeta_{10})$, combination $(2,1,1,1,1)$, certificate: QGB.
\begin{enumerate}[label=(\roman*),nosep]
\item $x_1^2 + p_3/p_4\,x_2\,x_3 + \zeta^3\,p_3/p_4\,x_3\,x_2$
\item $x_1\,x_2 + \zeta\,x_2\,x_1 - \zeta^3\,p_1/p_3\,x_4\,x_3$
\item $x_1\,x_3 + (-\zeta^3 + \zeta^2 - \zeta + 1)\,x_3\,x_1$
\item $x_1\,x_4 - \zeta^2\,x_4\,x_1$
\item $x_2\,x_4 - \zeta^2\,p_2/p_3\,x_3^2 + \zeta\,x_4\,x_2$
\item $x_3\,x_4 + \zeta^3\,x_4\,x_3$
\end{enumerate}
\paragraph{$F_{50}$ (\texttt{st086\_21111\_35})} stratum 86, $\eta=(\zeta_{10}^{3},\zeta_{10}^{7},\zeta_{10}^{9},\zeta_{10})$, combination $(2,1,1,1,1)$, certificate: QGB.
\begin{enumerate}[label=(\roman*),nosep]
\item $x_1^2 + p_3/p_4\,x_2\,x_3 - \zeta^3\,p_3/p_4\,x_3\,x_2$
\item $x_1\,x_2 + \zeta\,x_2\,x_1 + \zeta^3\,p_1/p_3\,x_4\,x_3$
\item $x_1\,x_3 + (-\zeta^3 + \zeta^2 - \zeta + 1)\,x_3\,x_1$
\item $x_1\,x_4 - \zeta^2\,x_4\,x_1$
\item $x_2\,x_4 + \zeta^2\,p_2/p_3\,x_3^2 - \zeta\,x_4\,x_2$
\item $x_3\,x_4 - \zeta^3\,x_4\,x_3$
\end{enumerate}
\paragraph{$F_{51}$ (\texttt{st086\_21111\_36})} stratum 86, $\eta=(\zeta_{10}^{3},\zeta_{10}^{7},\zeta_{10}^{9},\zeta_{10})$, combination $(2,1,1,1,1)$, certificate: QGB.
\begin{enumerate}[label=(\roman*),nosep]
\item $x_1^2 + p_3/p_4\,x_2\,x_3 + \zeta^3\,p_3/p_4\,x_3\,x_2$
\item $x_1\,x_2 + p_3/p_2\,x_3\,x_4 + \zeta^3\,p_3/p_2\,x_4\,x_3$
\item $x_1\,x_3 + (-\zeta^3 + \zeta^2 - \zeta + 1)\,x_3\,x_1 + (-\zeta^3 + \zeta^2 - \zeta + 1)\,p_1/p_3\,x_4^2$
\item $x_1\,x_4 - \zeta^2\,x_4\,x_1$
\item $x_2\,x_1 + (\zeta^3 - \zeta^2 + \zeta - 1)\,p_3/p_2\,x_3\,x_4 - \zeta^2\,p_3/p_2\,x_4\,x_3$
\item $x_2\,x_4 + \zeta\,x_4\,x_2$
\end{enumerate}
\paragraph{$F_{52}$ (\texttt{st086\_21111\_38})} stratum 86, $\eta=(\zeta_{10}^{3},\zeta_{10}^{7},\zeta_{10}^{9},\zeta_{10})$, combination $(2,1,1,1,1)$, certificate: QGB.
\begin{enumerate}[label=(\roman*),nosep]
\item $x_1^2 + p_3/p_4\,x_2\,x_3 - \zeta^3\,p_3/p_4\,x_3\,x_2$
\item $x_1\,x_2 + p_3/p_2\,x_3\,x_4 + \zeta^3\,p_3/p_2\,x_4\,x_3$
\item $x_1\,x_3 + (\zeta^3 - \zeta^2 + \zeta - 1)\,x_3\,x_1 + (\zeta^3 - \zeta^2 + \zeta - 1)\,p_1/p_3\,x_4^2$
\item $x_1\,x_4 - \zeta^2\,x_4\,x_1$
\item $x_2\,x_1 + (-\zeta^3 + \zeta^2 - \zeta + 1)\,p_3/p_2\,x_3\,x_4 + \zeta^2\,p_3/p_2\,x_4\,x_3$
\item $x_2\,x_4 + \zeta\,x_4\,x_2$
\end{enumerate}
\paragraph{$F_{53}$ (\texttt{st087\_21111\_1})} stratum 87, $\eta=(\zeta_{10}^{6},\zeta_{10}^{4},\zeta_{10}^{8},\zeta_{10}^{2})$, combination $(2,1,1,1,1)$, certificate: skew Clifford.
\begin{enumerate}[label=(\roman*),nosep]
\item $x_1^2 + (\zeta^3 - \zeta^2 + \zeta - 1)\,p_3/p_5\,x_2\,x_3 + p_3/p_5\,x_3\,x_2$
\item $x_1\,x_2 + \zeta^2\,x_2\,x_1$
\item $x_1\,x_3 - \zeta^3\,x_3\,x_1 - \zeta^3\,p_1/p_4\,x_4^2$
\item $x_1\,x_4 + \zeta^2\,p_1\,p_3/(p_2\,p_4)\,x_2^2 + (\zeta^3 - \zeta^2 + \zeta - 1)\,x_4\,x_1$
\item $x_2\,x_4 + (\zeta^3 - \zeta^2 + \zeta - 1)\,p_1/p_2\,x_3^2 + \zeta^2\,x_4\,x_2$
\item $x_3\,x_4 - \zeta\,x_4\,x_3$
\end{enumerate}
\paragraph{$F_{54}$ (\texttt{st087\_21111\_2})} stratum 87, $\eta=(\zeta_{10}^{6},\zeta_{10}^{4},\zeta_{10}^{8},\zeta_{10}^{2})$, combination $(2,1,1,1,1)$, certificate: Koszul complex.
Here: normal form in the coordinate $\alpha$ (modulus $\alpha$).
\begin{enumerate}[label=(\roman*),nosep]
\item $x_1^2 + \alpha\,x_2\,x_3 - \zeta\,\alpha\,x_3\,x_2$
\item $x_1\,x_2 + \zeta^2\,x_2\,x_1 + 2\,\zeta^4\,\alpha\,x_4\,x_3$
\item $x_1\,x_3 - \zeta^3\,x_3\,x_1 + x_4^2$
\item $x_1\,x_4 + x_2^2 + \zeta^4\,x_4\,x_1$
\item $x_2\,x_4 + x_3^2 + \zeta^2\,x_4\,x_2$
\item $x_3\,x_4 + \zeta\,x_4\,x_3$
\end{enumerate}
\paragraph{$F_{55}$ (\texttt{st087\_21111\_3})} stratum 87, $\eta=(\zeta_{10}^{6},\zeta_{10}^{4},\zeta_{10}^{8},\zeta_{10}^{2})$, combination $(2,1,1,1,1)$, certificate: Koszul complex.
Here: normal form in the coordinate $\alpha$ (modulus $\alpha$).
\begin{enumerate}[label=(\roman*),nosep]
\item $x_1^2 + \alpha\,x_2\,x_3 - \zeta\,\alpha\,x_3\,x_2$
\item $x_1\,x_2 + x_3\,x_4 - \zeta\,x_4\,x_3$
\item $x_1\,x_3 - \zeta^3\,x_3\,x_1 + x_4^2$
\item $x_1\,x_4 + x_2^2 + \zeta^4\,x_4\,x_1$
\item $x_2\,x_1 - \zeta^3\,x_3\,x_4 + \zeta^4\,x_4\,x_3$
\item $x_2\,x_4 + 2\,\zeta^2\,x_3^2 + \zeta^2\,x_4\,x_2$
\end{enumerate}
\paragraph{$F_{56}$ (\texttt{st087\_21111\_9})} stratum 87, $\eta=(\zeta_{10}^{6},\zeta_{10}^{4},\zeta_{10}^{8},\zeta_{10}^{2})$, combination $(2,1,1,1,1)$, certificate: QGB.
Here $r^2 + \zeta^3 - \zeta^2 + \zeta - 1 = 0$.
\begin{enumerate}[label=(\roman*),nosep]
\item $x_1\,x_2 + (\zeta^3 - \zeta^2 + \zeta - 1)\,r\,p_4/p_2\,x_3\,x_4 + r\,p_4/p_2\,x_4\,x_3$
\item $x_1\,x_3 - \zeta^3\,x_3\,x_1$
\item $x_1\,x_4 - \zeta\,p_3/p_4\,x_2^2 + \zeta^2\,r\,x_4\,x_1$
\item $x_2\,x_1 + (\zeta^3 - \zeta^2 + \zeta - 1)\,p_4/p_2\,x_3\,x_4 + p_4/p_2\,x_4\,x_3$
\item $x_2\,x_3 - \zeta\,x_3\,x_2$
\item $x_2\,x_4 + \zeta\,r\,p_1/p_4\,x_3^2 - r\,x_4\,x_2$
\end{enumerate}
\paragraph{$F_{57}$ (\texttt{st087\_21111\_17})} stratum 87, $\eta=(\zeta_{10}^{6},\zeta_{10}^{4},\zeta_{10}^{8},\zeta_{10}^{2})$, combination $(2,1,1,1,1)$, certificate: QGB.
Here $r^2 - \zeta^3 = 0$.
\begin{enumerate}[label=(\roman*),nosep]
\item $x_1\,x_2 + \zeta^2\,x_2\,x_1 + p_3/p_4\,x_4\,x_3$
\item $x_1\,x_3 + (-\zeta^3 + \zeta^2 - \zeta + 1)\,r\,x_3\,x_1 + \zeta^3\,r\,p_2/p_4\,x_4^2$
\item $x_1\,x_4 - \zeta\,p_1/p_4\,x_2^2 + r\,x_4\,x_1$
\item $x_2\,x_3 - \zeta\,x_3\,x_2$
\item $x_2\,x_4 + \zeta^2\,x_4\,x_2$
\item $x_3\,x_4 - \zeta^2\,r\,x_4\,x_3$
\end{enumerate}
\paragraph{$F_{58}$ (\texttt{st087\_21111\_24})} stratum 87, $\eta=(\zeta_{10}^{6},\zeta_{10}^{4},\zeta_{10}^{8},\zeta_{10}^{2})$, combination $(2,1,1,1,1)$, certificate: QGB.
Here $r^2 - \zeta^3 = 0$.
\begin{enumerate}[label=(\roman*),nosep]
\item $x_1^2 + \zeta^2\,r\,p_3/p_4\,x_2\,x_3 + \zeta^2\,p_3/p_4\,x_3\,x_2$
\item $x_1\,x_2 + \zeta^2\,x_2\,x_1 + p_2/p_3\,x_4\,x_3$
\item $x_1\,x_3 - \zeta^3\,x_3\,x_1$
\item $x_1\,x_4 + (\zeta^3 - \zeta^2 + \zeta - 1)\,x_4\,x_1$
\item $x_2\,x_4 - \zeta^3\,p_1/p_3\,x_3^2 - \zeta^3\,r\,x_4\,x_2$
\item $x_3\,x_4 - \zeta^2\,r\,x_4\,x_3$
\end{enumerate}
\paragraph{$F_{59}$ (\texttt{st087\_21111\_29})} stratum 87, $\eta=(\zeta_{10}^{6},\zeta_{10}^{4},\zeta_{10}^{8},\zeta_{10}^{2})$, combination $(2,1,1,1,1)$, certificate: QGB.
Here $r^2 - \zeta^3 = 0$.
\begin{enumerate}[label=(\roman*),nosep]
\item $x_1^2 + \zeta^2\,r\,p_3/p_4\,x_2\,x_3 + \zeta^2\,p_3/p_4\,x_3\,x_2$
\item $x_1\,x_2 + \zeta^2\,r\,p_3/p_1\,x_3\,x_4 - \zeta^3\,r\,p_3/p_1\,x_4\,x_3$
\item $x_1\,x_3 + (\zeta^3 - \zeta^2 + \zeta - 1)\,r\,x_3\,x_1 + \zeta^2\,p_2/p_3\,x_4^2$
\item $x_1\,x_4 + (\zeta^3 - \zeta^2 + \zeta - 1)\,x_4\,x_1$
\item $x_2\,x_1 + (\zeta^3 - \zeta^2 + \zeta - 1)\,p_3/p_1\,x_3\,x_4 + p_3/p_1\,x_4\,x_3$
\item $x_2\,x_4 + \zeta^2\,x_4\,x_2$
\end{enumerate}
\paragraph{$F_{60}$ (\texttt{st090\_2211\_6})} stratum 90, $\eta=(s_1^{5},s_1^{-3},s_1^{-3},s_1)$, combination $(2,2,1,1)$, certificate: Ore.
Here: normal form in the coordinates $s_1, \alpha$ (branch $s_1$; modulus $\alpha$).
\begin{enumerate}[label=(\roman*),nosep]
\item $x_1\,x_2 + \alpha/s_1^2\,x_2\,x_1 + x_4^2$
\item $x_1\,x_3 + 1/(s_1^2\,\alpha)\,x_3\,x_1 + x_4^2$
\item $x_1\,x_4 + 1/s_1\,x_4\,x_1$
\item $x_2\,x_3 + \alpha\,x_3\,x_2$
\item $x_2\,x_4 + s_1\,x_4\,x_2$
\item $x_3\,x_4 + s_1\,x_4\,x_3$
\end{enumerate}
\paragraph{$F_{61}$ (\texttt{st090\_2211\_10})} stratum 90, $\eta=(s_1^{5},s_1^{-3},s_1^{-3},s_1)$, combination $(2,2,1,1)$, certificate: Ore.
Here: normal form in the coordinate $s_1$ (branch $s_1$).
\begin{enumerate}[label=(\roman*),nosep]
\item $x_1\,x_2 + 1/s_1^2\,x_2\,x_1 + x_4^2$
\item $x_1\,x_3 - 1/s_1^2\,x_3\,x_1$
\item $x_1\,x_4 + 1/s_1\,x_4\,x_1$
\item $x_2^2 + x_3^2$
\item $x_2\,x_4 + s_1\,x_4\,x_2$
\item $x_3\,x_4 - s_1\,x_4\,x_3$
\end{enumerate}
\paragraph{$F_{62}$ (\texttt{st091\_2211\_1})} stratum 91, $\eta=(\zeta_{2}s,s,s^{-3},s)$, combination $(2,2,1,1)$, certificate: Ore.
\begin{enumerate}[label=(\roman*),nosep]
\item $x_1^2 + (-s_1\,p_2\,p_4 + s_1\,p_3^2)/(p_3\,p_6 - p_4\,p_5)\,x_2\,x_4 + (-s_1\,p_2\,p_4 + s_1\,p_3^2)/(p_3\,p_6 - p_4\,p_5)\,x_4\,x_2 + (-s_1^2\,p_1\,p_4 + s_1^2\,p_2\,p_3)/(p_3\,p_6 - p_4\,p_5)\,x_4^2$
\item $x_1\,x_2 + s_1\,p_5/p_6\,x_1\,x_4 + x_2\,x_1 + s_1\,p_5/p_6\,x_4\,x_1$
\item $x_1\,x_3 - 1/s_1\,x_3\,x_1$
\item $x_2^2 + (s_1\,p_2\,p_6 - s_1\,p_3\,p_5)/(p_3\,p_6 - p_4\,p_5)\,x_2\,x_4 + (s_1\,p_2\,p_6 - s_1\,p_3\,p_5)/(p_3\,p_6 - p_4\,p_5)\,x_4\,x_2 + (s_1^2\,p_1\,p_6 - s_1^2\,p_2\,p_5)/(p_3\,p_6 - p_4\,p_5)\,x_4^2$
\item $x_2\,x_3 + 1/s_1\,x_3\,x_2$
\item $x_3\,x_4 + s_1\,x_4\,x_3$
\end{enumerate}
\paragraph{$F_{63}$ (\texttt{st091\_2211\_2})} stratum 91, $\eta=(\zeta_{2}s,s,s^{-3},s)$, combination $(2,2,1,1)$, certificate: Ore.
\begin{enumerate}[label=(\roman*),nosep]
\item $x_1^2 + (-s_1\,p_2\,p_4 + s_1\,p_3^2)/(p_3\,p_6 - p_4\,p_5)\,x_2\,x_4 + (-s_1\,p_2\,p_4 + s_1\,p_3^2)/(p_3\,p_6 - p_4\,p_5)\,x_4\,x_2 + (-s_1^2\,p_1\,p_4 + s_1^2\,p_2\,p_3)/(p_3\,p_6 - p_4\,p_5)\,x_4^2$
\item $x_1\,x_2 + s_1\,p_5/p_6\,x_1\,x_4 - x_2\,x_1 - s_1\,p_5/p_6\,x_4\,x_1$
\item $x_1\,x_3 + 1/s_1\,x_3\,x_1$
\item $x_2^2 + (s_1\,p_2\,p_6 - s_1\,p_3\,p_5)/(p_3\,p_6 - p_4\,p_5)\,x_2\,x_4 + (s_1\,p_2\,p_6 - s_1\,p_3\,p_5)/(p_3\,p_6 - p_4\,p_5)\,x_4\,x_2 + (s_1^2\,p_1\,p_6 - s_1^2\,p_2\,p_5)/(p_3\,p_6 - p_4\,p_5)\,x_4^2$
\item $x_2\,x_3 + 1/s_1\,x_3\,x_2$
\item $x_3\,x_4 + s_1\,x_4\,x_3$
\end{enumerate}
\paragraph{$F_{64}$ (\texttt{st091\_2211\_5})} stratum 91, $\eta=(\zeta_{2}s_1,s_1,s_1^{-3},s_1)$, combination $(2,2,1,1)$, certificate: Ore.
Here: normal form in the coordinate $s_1$ (branch $s_1$).
\begin{enumerate}[label=(\roman*),nosep]
\item $x_1^2 + x_2^2 + x_4^2$
\item $x_1\,x_2 + x_2\,x_1$
\item $x_1\,x_3 - 1/s_1\,x_3\,x_1$
\item $x_2\,x_3 + 1/s_1\,x_3\,x_2$
\item $x_2\,x_4 - x_4\,x_2$
\item $x_3\,x_4 - s_1\,x_4\,x_3$
\end{enumerate}
\paragraph{$F_{65}$ (\texttt{st091\_2211\_6})} stratum 91, $\eta=(\zeta_{2}s_1,s_1,s_1^{-3},s_1)$, combination $(2,2,1,1)$, certificate: Ore.
Here: normal form in the coordinate $s_1$ (branch $s_1$).
\begin{enumerate}[label=(\roman*),nosep]
\item $x_1^2 + x_2^2 + x_4^2$
\item $x_1\,x_2 - x_2\,x_1$
\item $x_1\,x_3 + 1/s_1\,x_3\,x_1$
\item $x_2\,x_3 + 1/s_1\,x_3\,x_2$
\item $x_2\,x_4 - x_4\,x_2$
\item $x_3\,x_4 - s_1\,x_4\,x_3$
\end{enumerate}
\paragraph{$F_{66}$ (\texttt{st091\_2211\_7})} stratum 91, $\eta=(\zeta_{2}s_1,s_1,s_1^{-3},s_1)$, combination $(2,2,1,1)$, certificate: Ore.
Here $r^2 + 1 = 0$; normal form in the coordinate $s_1$ (branch $s_1$).
\begin{enumerate}[label=(\roman*),nosep]
\item $x_1^2 - x_2\,x_4 + x_4\,x_2$
\item $x_1\,x_3 + r/s_1\,x_3\,x_1$
\item $x_1\,x_4 + r\,x_4\,x_1$
\item $x_2^2 + x_4^2$
\item $x_2\,x_3 + 1/s_1\,x_3\,x_2$
\item $x_3\,x_4 - s_1\,x_4\,x_3$
\end{enumerate}
\paragraph{$F_{67}$ (\texttt{st103\_1212\_4})} stratum 103, $\eta=(\zeta_{8}^{3},\zeta_{8}^{5},\zeta_{8}^{7},\zeta_{8})$, combination $(1,2,1,2)$, certificate: QGB.
Here $r^2 - \zeta^3 = 0$.
\begin{enumerate}[label=(\roman*),nosep]
\item $x_1\,x_2 - \zeta\,r\,x_2\,x_1 + \zeta\,r\,p_3/p_4\,x_4\,x_3$
\item $x_1\,x_3 + r\,p_1/p_4\,x_2^2 - \zeta^3\,x_3\,x_1$
\item $x_1\,x_4 - \zeta^3\,p_1\,p_2/p_4^2\,x_3\,x_2 - \zeta^2\,r\,x_4\,x_1$
\item $x_2\,x_3 - \zeta\,r\,x_3\,x_2$
\item $x_2\,x_4 + r\,p_2/p_4\,x_3^2 + \zeta^3\,x_4\,x_2$
\item $x_3\,x_4 - \zeta\,r\,x_4\,x_3$
\end{enumerate}
\paragraph{$F_{68}$ (\texttt{st103\_1212\_5})} stratum 103, $\eta=(\zeta_{8}^{3},\zeta_{8}^{5},\zeta_{8}^{7},\zeta_{8})$, combination $(1,2,1,2)$, certificate: QGB.
Here $r^2 + \zeta^3 = 0$.
\begin{enumerate}[label=(\roman*),nosep]
\item $x_1\,x_2 - p_4/p_2\,x_3\,x_4 - \zeta\,r\,p_4/p_2\,x_4\,x_3$
\item $x_1\,x_3 - r\,p_3/p_4\,x_2^2 - \zeta^3\,x_3\,x_1$
\item $x_1\,x_4 + \zeta^3\,p_1\,p_3/p_4^2\,x_3\,x_2 - \zeta^2\,r\,x_4\,x_1$
\item $x_2\,x_1 + r\,p_4/p_2\,x_3\,x_4 + p_4/p_2\,x_4\,x_3$
\item $x_2\,x_3 + \zeta\,r\,x_3\,x_2$
\item $x_2\,x_4 - r\,p_1/p_4\,x_3^2 + \zeta^3\,x_4\,x_2$
\end{enumerate}
\paragraph{$F_{69}$ (\texttt{st103\_1212\_29})} stratum 103, $\eta=(\zeta_{8}^{3},\zeta_{8}^{5},\zeta_{8}^{7},\zeta_{8})$, combination $(1,2,1,2)$, certificate: QGB.
Here $r^2 + \zeta^3 = 0$.
\begin{enumerate}[label=(\roman*),nosep]
\item $x_1^2 - \zeta^3\,r\,p_2/p_4\,x_2\,x_4 + r\,p_2/p_4\,x_4\,x_2$
\item $x_1\,x_2 - \zeta^3\,r\,x_2\,x_1 + \zeta^3\,r\,p_1/p_2\,x_4\,x_3$
\item $x_1\,x_3 - \zeta\,x_3\,x_1 + p_3/p_4\,x_4^2$
\item $x_1\,x_4 + \zeta^2\,r\,x_4\,x_1$
\item $x_2\,x_3 + \zeta\,r\,x_3\,x_2 - \zeta^2\,r\,p_3/p_2\,x_4\,x_1$
\item $x_3\,x_4 - \zeta^3\,r\,x_4\,x_3$
\end{enumerate}
\paragraph{$F_{70}$ (\texttt{st103\_1212\_30})} stratum 103, $\eta=(\zeta_{8}^{3},\zeta_{8}^{5},\zeta_{8}^{7},\zeta_{8})$, combination $(1,2,1,2)$, certificate: QGB.
Here $r^2 - \zeta^3 = 0$.
\begin{enumerate}[label=(\roman*),nosep]
\item $x_1^2 - \zeta^3\,r\,p_2/p_4\,x_2\,x_4 + r\,p_2/p_4\,x_4\,x_2$
\item $x_1\,x_2 - p_2/p_1\,x_3\,x_4 - \zeta^3\,r\,p_2/p_1\,x_4\,x_3$
\item $x_1\,x_3 - \zeta\,x_3\,x_1 + p_3/p_4\,x_4^2$
\item $x_1\,x_4 + \zeta^2\,r\,x_4\,x_1$
\item $x_2\,x_1 + \zeta^2\,r\,p_2/p_1\,x_3\,x_4 + p_2/p_1\,x_4\,x_3$
\item $x_2\,x_3 - \zeta\,r\,x_3\,x_2 + \zeta^2\,r\,p_3/p_2\,x_4\,x_1$
\end{enumerate}
\paragraph{$F_{71}$ (\texttt{st103\_2022\_1})} stratum 103, $\eta=(\zeta_{8}^{3},\zeta_{8}^{5},\zeta_{8}^{7},\zeta_{8})$, combination $(2,0,2,2)$, certificate: none.
Here: normal form, rigid (no coordinates).
\begin{enumerate}[label=(\roman*),nosep]
\item $x_1^2 + x_3^2 - \zeta\,x_4\,x_2$
\item $x_1\,x_3 - \zeta\,x_3\,x_1 + x_4^2$
\item $x_1\,x_4 + x_3\,x_2$
\item $x_2^2 + (\zeta^3 + \zeta)\,x_3\,x_1 - \zeta^2\,x_4^2$
\item $x_2\,x_3 + x_4\,x_1$
\item $x_2\,x_4 + (-\zeta^2 + 1)\,x_3^2 + \zeta^3\,x_4\,x_2$
\end{enumerate}
\paragraph{$F_{72}$ (\texttt{st103\_2220\_15})} stratum 103, $\eta=(\zeta_{8}^{3},\zeta_{8}^{5},\zeta_{8}^{7},\zeta_{8})$, combination $(2,2,2,0)$, certificate: none.
Here: normal form, rigid (no coordinates).
\begin{enumerate}[label=(\roman*),nosep]
\item $x_1^2 - x_3^2 + \zeta^2\,x_4\,x_2$
\item $x_1\,x_2 + x_3\,x_4$
\item $x_1\,x_3 - \zeta^3\,x_3\,x_1 + x_4^2$
\item $x_2\,x_1 - x_4\,x_3$
\item $x_2^2 + (-\zeta^3 + \zeta)\,x_3\,x_1 + x_4^2$
\item $x_2\,x_4 + (\zeta^3 + \zeta)\,x_3^2 + \zeta\,x_4\,x_2$
\end{enumerate}
\paragraph{$F_{73}$ (\texttt{st105\_2211\_2})} stratum 105, $\eta=(\zeta_{4},\zeta_{4}^{2},\zeta_{4}^{2},1)$, combination $(2,2,1,1)$, certificate: known.
\begin{enumerate}[label=(\roman*),nosep]
\item $x_1^2 + p_2/p_6\,x_3\,x_4 - p_2/p_6\,x_4\,x_3$
\item $x_1\,x_2 + p_5/p_6\,x_1\,x_3 - x_2\,x_1 - p_5/p_6\,x_3\,x_1$
\item $x_1\,x_4 + \zeta\,x_4\,x_1$
\item $x_2^2 + p_1/p_4\,x_3\,x_2 + p_3/p_4\,x_3^2 + p_2/p_4\,x_4^2$
\item $x_2\,x_3 - x_3\,x_2$
\item $x_2\,x_4 + p_5/p_6\,x_3\,x_4 - x_4\,x_2 - p_5/p_6\,x_4\,x_3$
\end{enumerate}
\paragraph{$F_{74}$ (\texttt{st105\_2211\_3})} stratum 105, $\eta=(\zeta_{4},\zeta_{4}^{2},\zeta_{4}^{2},1)$, combination $(2,2,1,1)$, certificate: normal.
\begin{enumerate}[label=(\roman*),nosep]
\item $x_1^2 + p_2/p_6\,x_3\,x_4 - p_2/p_6\,x_4\,x_3$
\item $x_1\,x_2 + p_5/p_6\,x_1\,x_3 + x_2\,x_1 + p_5/p_6\,x_3\,x_1$
\item $x_1\,x_4 - \zeta\,x_4\,x_1$
\item $x_2^2 + p_1/p_4\,x_3\,x_2 + p_3/p_4\,x_3^2 + p_2/p_4\,x_4^2$
\item $x_2\,x_3 - x_3\,x_2$
\item $x_2\,x_4 + p_5/p_6\,x_3\,x_4 - x_4\,x_2 - p_5/p_6\,x_4\,x_3$
\end{enumerate}
\paragraph{$F_{75}$ (\texttt{st105\_2211\_4})} stratum 105, $\eta=(\zeta_{4},\zeta_{4}^{2},\zeta_{4}^{2},1)$, combination $(2,2,1,1)$, certificate: normal.
\begin{enumerate}[label=(\roman*),nosep]
\item $x_1^2 - p_2/p_6\,x_3\,x_4 - p_2/p_6\,x_4\,x_3$
\item $x_1\,x_2 + p_5/p_6\,x_1\,x_3 + \zeta\,x_2\,x_1 + \zeta\,p_5/p_6\,x_3\,x_1$
\item $x_1\,x_4 - x_4\,x_1$
\item $x_2^2 + p_1/p_4\,x_3\,x_2 + p_3/p_4\,x_3^2 + p_2/p_4\,x_4^2$
\item $x_2\,x_3 - x_3\,x_2$
\item $x_2\,x_4 + p_5/p_6\,x_3\,x_4 + x_4\,x_2 + p_5/p_6\,x_4\,x_3$
\end{enumerate}
\paragraph{$F_{76}$ (\texttt{st105\_2211\_5})} stratum 105, $\eta=(\zeta_{4},\zeta_{4}^{2},\zeta_{4}^{2},1)$, combination $(2,2,1,1)$, certificate: normal.
\begin{enumerate}[label=(\roman*),nosep]
\item $x_1^2 - p_2/p_6\,x_3\,x_4 - p_2/p_6\,x_4\,x_3$
\item $x_1\,x_2 + p_5/p_6\,x_1\,x_3 - \zeta\,x_2\,x_1 - \zeta\,p_5/p_6\,x_3\,x_1$
\item $x_1\,x_4 + x_4\,x_1$
\item $x_2^2 + p_1/p_4\,x_3\,x_2 + p_3/p_4\,x_3^2 + p_2/p_4\,x_4^2$
\item $x_2\,x_3 - x_3\,x_2$
\item $x_2\,x_4 + p_5/p_6\,x_3\,x_4 + x_4\,x_2 + p_5/p_6\,x_4\,x_3$
\end{enumerate}
\paragraph{$F_{77}$ (\texttt{st108\_2211\_2})} stratum 108, $\eta=(\zeta_{4},\zeta_{4}^{2},1,1)$, combination $(2,2,1,1)$, certificate: normal.
Here: normal form, rigid (no coordinates).
\begin{enumerate}[label=(\roman*),nosep]
\item $x_1^2 + x_2\,x_3 + x_3\,x_2$
\item $x_1\,x_2 - x_2\,x_1$
\item $x_1\,x_4 + \zeta\,x_4\,x_1$
\item $x_2^2 + x_3^2 + x_4^2$
\item $x_2\,x_4 - x_4\,x_2$
\item $x_3\,x_4 + x_4\,x_3$
\end{enumerate}
\paragraph{$F_{78}$ (\texttt{st108\_2211\_3})} stratum 108, $\eta=(\zeta_{4},\zeta_{4}^{2},1,1)$, combination $(2,2,1,1)$, certificate: normal.
Here: normal form, rigid (no coordinates).
\begin{enumerate}[label=(\roman*),nosep]
\item $x_1^2 + x_2\,x_3 + x_3\,x_2$
\item $x_1\,x_2 + x_2\,x_1$
\item $x_1\,x_4 - \zeta\,x_4\,x_1$
\item $x_2^2 + x_3^2 + x_4^2$
\item $x_2\,x_4 - x_4\,x_2$
\item $x_3\,x_4 + x_4\,x_3$
\end{enumerate}
\paragraph{$F_{79}$ (\texttt{st108\_2211\_4})} stratum 108, $\eta=(\zeta_{4},\zeta_{4}^{2},1,1)$, combination $(2,2,1,1)$, certificate: normal.
Here: normal form, rigid (no coordinates).
\begin{enumerate}[label=(\roman*),nosep]
\item $x_1^2 - x_2\,x_4 + x_4\,x_2$
\item $x_1\,x_2 - \zeta\,x_2\,x_1$
\item $x_1\,x_3 + x_3\,x_1$
\item $x_2^2 + x_3^2 + x_4^2$
\item $x_2\,x_3 + x_3\,x_2$
\item $x_3\,x_4 + x_4\,x_3$
\end{enumerate}
\paragraph{$F_{80}$ (\texttt{st108\_2211\_5})} stratum 108, $\eta=(\zeta_{4},\zeta_{4}^{2},1,1)$, combination $(2,2,1,1)$, certificate: normal.
Here: normal form, rigid (no coordinates).
\begin{enumerate}[label=(\roman*),nosep]
\item $x_1^2 - x_2\,x_4 + x_4\,x_2$
\item $x_1\,x_2 + \zeta\,x_2\,x_1$
\item $x_1\,x_3 - x_3\,x_1$
\item $x_2^2 + x_3^2 + x_4^2$
\item $x_2\,x_3 + x_3\,x_2$
\item $x_3\,x_4 + x_4\,x_3$
\end{enumerate}
\paragraph{$F_{81}$ (\texttt{st112\_222\_1})} stratum 112, $\eta=(s_1,s_1^{-1},\zeta_{2},\zeta_{2})$, combination $(2,2,2)$, certificate: QGB.
Here: normal form in the coordinates $s_1, \lambda, \alpha, \beta$ (branch $s_1$; moduli $\lambda, \alpha, \beta$).
\begin{enumerate}[label=(\roman*),nosep]
\item $x_1\,x_2 + 1/(s_1\,\lambda\,\beta)\,x_2\,x_1 + \alpha\,x_3^2 + x_4\,x_3 + x_4^2$
\item $x_1\,x_3 + \lambda\,x_3\,x_1$
\item $x_1\,x_4 + \beta\,x_4\,x_1$
\item $x_2\,x_3 + 1/\lambda\,x_3\,x_2$
\item $x_2\,x_4 + 1/\beta\,x_4\,x_2$
\item $x_3\,x_4 - x_4\,x_3$
\end{enumerate}
\paragraph{$F_{82}$ (\texttt{st112\_222\_6})} stratum 112, $\eta=(s_1,s_1^{-1},\zeta_{2},\zeta_{2})$, combination $(2,2,2)$, certificate: Ore.
Here: normal form in the coordinates $s_1, \lambda$ (branch $s_1$; modulus $\lambda$).
\begin{enumerate}[label=(\roman*),nosep]
\item $x_1\,x_2 + 1/(s_1\,\lambda^2)\,x_2\,x_1 + x_3\,x_4 - x_4\,x_3$
\item $x_1\,x_3 + \lambda\,x_3\,x_1$
\item $x_1\,x_4 - \lambda\,x_4\,x_1$
\item $x_2\,x_3 - 1/\lambda\,x_3\,x_2$
\item $x_2\,x_4 + 1/\lambda\,x_4\,x_2$
\item $x_3^2 + x_4^2$
\end{enumerate}
\paragraph{$F_{83}$ (\texttt{st112\_222\_8g1})} stratum 112, $\eta=(-\lambda^{-4},-\lambda^{4},\zeta_{2},\zeta_{2})$, combination $(2,2,2)$, certificate: Koszul complex.
Here $s_1 = -1/\lambda^4$; normal form in the coordinates $\lambda, \alpha$ (branch $\lambda$; modulus $\alpha$).
\begin{enumerate}[label=(\roman*),nosep]
\item $x_1\,x_2 - \lambda^3/(\lambda\,\alpha - 1)\,x_3^2 + \lambda^2\,x_3\,x_4 - \lambda^2\,x_4\,x_3 + (\lambda^2\,\alpha + \lambda)\,x_4^2$
\item $x_1\,x_3 + \lambda\,x_3\,x_1$
\item $x_1\,x_4 - \lambda\,x_4\,x_1$
\item $x_2\,x_1 - \lambda/(\lambda\,\alpha - 1)\,x_3^2 - x_3\,x_4 + x_4\,x_3 + (\lambda\,\alpha + 1)/\lambda\,x_4^2$
\item $x_2\,x_3 - \alpha\,x_3\,x_2 + (-\lambda^2\,\alpha^2 + 1)/\lambda^2\,x_4\,x_2$
\item $x_2\,x_4 + x_3\,x_2 + \alpha\,x_4\,x_2$
\end{enumerate}
\paragraph{$F_{84}$ (\texttt{st114\_222\_5})} stratum 114, $\eta=(s_1,s_1^{-1},1,1)$, combination $(2,2,2)$, certificate: Ore.
Here: normal form in the coordinates $s_1, \lambda, \alpha$ (branch $s_1$; moduli $\lambda, \alpha$).
\begin{enumerate}[label=(\roman*),nosep]
\item $x_1\,x_2 + \alpha\,x_2\,x_1 + x_3^2 + x_4^2$
\item $x_1\,x_3 + \lambda\,x_3\,x_1$
\item $x_1\,x_4 + 1/(s_1\,\lambda\,\alpha)\,x_4\,x_1$
\item $x_2\,x_3 + 1/\lambda\,x_3\,x_2$
\item $x_2\,x_4 + s_1\,\lambda\,\alpha\,x_4\,x_2$
\item $x_3\,x_4 + x_4\,x_3$
\end{enumerate}
\paragraph{$F_{85}$ (\texttt{st120\_222\_1})} stratum 120, $\eta=(\zeta_{6}^{5},\zeta_{6},\zeta_{6}^{3},\zeta_{6}^{3})$, combination $(2,2,2)$, certificate: normal.
Here: normal form in the coordinates $\alpha, \beta, \gamma$ (moduli $\alpha, \beta, \gamma$).
\begin{enumerate}[label=(\roman*),nosep]
\item $x_1^2 + x_2\,x_4 + \alpha\,x_4\,x_2$
\item $x_1\,x_2 + \alpha\,x_2\,x_1 + \beta\,x_3^2 + x_4\,x_3 + \gamma\,x_4^2$
\item $x_1\,x_3 + \zeta\,x_3\,x_1$
\item $x_1\,x_4 + x_2^2 + 1/\alpha\,x_4\,x_1$
\item $x_2\,x_3 - \zeta^2\,x_3\,x_2$
\item $x_3\,x_4 - x_4\,x_3$
\end{enumerate}
\paragraph{$F_{86}$ (\texttt{st120\_222\_3})} stratum 120, $\eta=(\zeta_{6}^{5},\zeta_{6},\zeta_{6}^{3},\zeta_{6}^{3})$, combination $(2,2,2)$, certificate: Koszul complex.
Here: normal form in the coordinates $\alpha, \beta$ (moduli $\alpha, \beta$).
\begin{enumerate}[label=(\roman*),nosep]
\item $(\alpha + 1)\,x_1^2 + (\zeta\,\alpha - \zeta)\,x_2\,x_4 + 2\,\zeta\,\alpha\,x_3\,x_2 + (\alpha + 1)\,x_4\,x_2$
\item $x_1\,x_2 + \zeta\,\alpha\,x_3^2 - x_3\,x_4 + x_4\,x_3 + \zeta^2\,x_4^2$
\item $x_1\,x_3 + \zeta\,x_3\,x_1$
\item $x_1\,x_4 + \beta\,x_2^2 - \zeta\,x_4\,x_1$
\item $x_2\,x_1 - \zeta^2\,\alpha\,x_3^2 - \zeta\,x_3\,x_4 + \zeta\,x_4\,x_3 + x_4^2$
\item $x_2\,x_3 - \zeta^2\,x_2\,x_4 - \zeta^2\,x_3\,x_2 - \zeta\,x_4\,x_2$
\end{enumerate}
\paragraph{$F_{87}$ (\texttt{st120\_222\_4})} stratum 120, $\eta=(\zeta_{6}^{5},\zeta_{6},\zeta_{6}^{3},\zeta_{6}^{3})$, combination $(2,2,2)$, certificate: normal.
Here: normal form in the coordinate $\lambda$ (modulus $\lambda$).
\begin{enumerate}[label=(\roman*),nosep]
\item $x_1\,x_2 + 1/\lambda\,x_3\,x_4 + \zeta^2\,x_4\,x_3$
\item $x_1\,x_3 + x_2^2 + \lambda\,x_3\,x_1$
\item $x_1\,x_4 + x_2^2 + \zeta^2/\lambda\,x_4\,x_1$
\item $x_2\,x_1 - \zeta/\lambda\,x_3\,x_4 + x_4\,x_3$
\item $x_2\,x_3 - \zeta^2\,x_3\,x_2$
\item $x_2\,x_4 - \zeta^2\,x_4\,x_2$
\end{enumerate}
\paragraph{$F_{88}$ (\texttt{st120\_222\_5})} stratum 120, $\eta=(\zeta_{6}^{5},\zeta_{6},\zeta_{6}^{3},\zeta_{6}^{3})$, combination $(2,2,2)$, certificate: normal.
Here: normal form in the coordinate $\lambda$ (modulus $\lambda$).
\begin{enumerate}[label=(\roman*),nosep]
\item $x_1^2 + x_2\,x_4 - \zeta/\lambda\,x_4\,x_2$
\item $x_1\,x_2 + \zeta^2/\lambda\,x_3\,x_4 + x_4\,x_3$
\item $x_1\,x_3 + \zeta\,x_3\,x_1$
\item $x_1\,x_4 + \zeta\,x_4\,x_1$
\item $x_2\,x_1 + 1/\lambda\,x_3\,x_4 - \zeta\,x_4\,x_3$
\item $x_2\,x_3 + \zeta^2\,\lambda\,x_2\,x_4 + \lambda\,x_3\,x_2 + x_4\,x_2$
\end{enumerate}
\paragraph{$F_{89}$ (\texttt{st120\_222\_12})} stratum 120, $\eta=(\zeta_{6}^{5},\zeta_{6},\zeta_{6}^{3},\zeta_{6}^{3})$, combination $(2,2,2)$, certificate: Ore.
\begin{enumerate}[label=(\roman*),nosep]
\item $x_1\,x_2 + (-\zeta + 1)\,x_2\,x_1 + p_2/p_6\,x_3\,x_4 - p_2/p_6\,x_4\,x_3$
\item $x_1\,x_3 + (2\,\zeta\,p_1\,p_2\,p_4 - 4\,\zeta\,p_2^2\,p_5)/(p_1^2\,p_6 - 4\,p_2\,p_3\,p_6)\,x_2^2 - \zeta\,x_3\,x_1$
\item $x_1\,x_4 + (2\,\zeta\,p_1\,p_2\,p_5 - 4\,\zeta\,p_2\,p_3\,p_4)/(p_1^2\,p_6 - 4\,p_2\,p_3\,p_6)\,x_2^2 - \zeta\,x_4\,x_1$
\item $x_2\,x_3 + (-\zeta + 1)\,x_3\,x_2$
\item $x_2\,x_4 + (-\zeta + 1)\,x_4\,x_2$
\item $x_3^2 + 1/2\,p_1/p_3\,x_3\,x_4 + 1/2\,p_1/p_3\,x_4\,x_3 + p_2/p_3\,x_4^2$
\end{enumerate}
\paragraph{$F_{90}$ (\texttt{st120\_222\_13})} stratum 120, $\eta=(\zeta_{6}^{5},\zeta_{6},\zeta_{6}^{3},\zeta_{6}^{3})$, combination $(2,2,2)$, certificate: Ore.
\begin{enumerate}[label=(\roman*),nosep]
\item $x_1^2 + (1/2\,p_1^2\,p_4 - 2\,p_2\,p_3\,p_4)/(p_1\,p_2\,p_6 - 2\,p_2\,p_3\,p_5)\,x_2\,x_4 + (1/2\,(\zeta - 1)\,p_1^2\,p_4 + (-2\,\zeta + 2)\,p_2\,p_3\,p_4)/(p_1\,p_2\,p_6 - 2\,p_2\,p_3\,p_5)\,x_4\,x_2$
\item $x_1\,x_2 + (-\zeta + 1)\,x_2\,x_1 + p_2/p_4\,x_3\,x_4 - p_2/p_4\,x_4\,x_3$
\item $x_1\,x_3 + \zeta\,x_3\,x_1$
\item $x_1\,x_4 + \zeta\,x_4\,x_1$
\item $x_2\,x_3 + (-p_1\,p_5 + 2\,p_2\,p_6)/(p_1\,p_6 - 2\,p_3\,p_5)\,x_2\,x_4 + (\zeta - 1)\,x_3\,x_2 + ((-\zeta + 1)\,p_1\,p_5 + (2\,\zeta - 2)\,p_2\,p_6)/(p_1\,p_6 - 2\,p_3\,p_5)\,x_4\,x_2$
\item $x_3^2 + 1/2\,p_1/p_3\,x_3\,x_4 + 1/2\,p_1/p_3\,x_4\,x_3 + p_2/p_3\,x_4^2$
\end{enumerate}
\paragraph{$F_{91}$ (\texttt{st117\_222\_2})} stratum 117, $\eta=(\zeta_{12}^{5},\zeta_{12},\zeta_{12}^{9},\zeta_{12}^{9})$, combination $(2,2,2)$, certificate: Ore.
Here: normal form in the coordinate $\mu$ (modulus $\mu$).
\begin{enumerate}[label=(\roman*),nosep]
\item $x_1^2 + (\mu^2 - \zeta^3\,\mu)\,x_2\,x_4 + (\zeta^5\,\mu + \zeta^2)\,x_4\,x_2$
\item $x_1\,x_2 - \zeta\,x_3\,x_4 + \zeta^4\,x_4\,x_3 - \zeta\,x_4^2$
\item $x_1\,x_3 + (\mu - \zeta^3)\,x_2^2 - \zeta\,x_3\,x_1$
\item $x_1\,x_4 + (\zeta^3\,\mu + \zeta^3)\,x_2^2 - \zeta\,\mu\,x_4\,x_1$
\item $x_2\,x_1 - \zeta\,\mu\,x_1\,x_2 + (-\zeta^2\,\mu^2 + \zeta^2\,\mu)\,x_4^2$
\item $x_2\,x_3 + \mu\,x_2\,x_4 - \zeta^5\,x_3\,x_2 + \zeta^2\,x_4\,x_2$
\end{enumerate}


\end{document}